\documentclass[11pt,reqno]{amsart}
\usepackage[T1]{fontenc}
\usepackage{lmodern,amssymb,mathtools}
\usepackage[letterpaper,textwidth=6.1in,textheight=8.97in,centering]{geometry}
\usepackage[expansion=false]{microtype}
\usepackage{booktabs,array}
\usepackage{tikz}
\usetikzlibrary{arrows.meta}
\usepackage[hidelinks]{hyperref}
\hypersetup{
  pdftitle={The quantitative structure of approximate groups},
  pdfauthor={Anish Gupta},
  pdfkeywords={Approximate groups, coset nilprogressions, growth of groups, Gromov's theorem}
}

\newtheorem{theorem}{Theorem}[section]
\newtheorem{lemma}[theorem]{Lemma}
\newtheorem{proposition}[theorem]{Proposition}
\newtheorem{corollary}[theorem]{Corollary}
\theoremstyle{definition}
\newtheorem{definition}[theorem]{Definition}
\theoremstyle{remark}
\newtheorem{remark}[theorem]{Remark}
\numberwithin{equation}{section}
\newcommand{\norm}[1]{\lVert #1\rVert}
\newcommand{\eps}{\varepsilon}
\newcommand{\one}{\mathbf{1}}
\newcommand{\R}{\mathbb R}
\newcommand{\Z}{\mathbb Z}
\newcommand{\Ex}{\mathbb E}
\newcommand{\Hs}{\mathrm{HS}}
\newcommand{\rad}{q_*}
\newcommand{\Ball}{\mathcal B}
\DeclareMathOperator{\supp}{supp}
\DeclareMathOperator{\ran}{ran}
\DeclareMathOperator{\dist}{dist}
\title[The quantitative structure of approximate groups]{The quantitative structure\\ of approximate groups}
\author{Anish Gupta}
\date{December 15, 2026}

\begin{document}
\begin{abstract}
We give an elementary, finitary proof of the local structure theorem
of Breuillard, Green and Tao with quasipolynomial bounds. If $A$ is a $K$-approximate group,
then $A^4$ contains a coset nilprogression $P$ of polylogarithmic
rank and logarithmic step. Quasipolynomially many left translates
of $P$ cover $A$. More precisely, with $k=\max(2,\lceil K\rceil)$,
we obtain step $s$ satisfying $2^s\le 4k^7$ and normal form
constant $4^r$, where $r$ is the rank of $P$.
A variational argument
at two speeds produces a set $X\subseteq A$ for which
$(X^{-1}X)^N\subseteq A^4$ at any prescribed positive integer
length $N$, with $|A|/|X|$ quasipolynomial in $kN$.
Polynomial covering bounds are impossible. For every positive
integer $n$ there is a $(2^n+1)$-approximate group meeting at least
$n!$ cosets of every finite-by-nilpotent subgroup.
The main results are formalized in Lean~4.
\end{abstract}
\maketitle

\section{Introduction}
\subsection{The local theorem}
A nonempty finite subset $A$ of a group is a subgroup precisely when
$A^2=A$. A natural relaxation of this condition is to ask that $A^2$
be covered by a bounded number of translates of $A$. The structure
theorem of Breuillard, Green and Tao \cite{BGT} describes the
resulting sets in terms of two familiar examples, finite subgroups
and boxes of powers in nilpotent groups. In this paper we prove the
local form of their theorem with quasipolynomial bounds. We also
give examples that rule out polynomial bounds.

Let $K\ge1$. A $K$-approximate group is a finite symmetric set $A$
containing the identity, such that
\[
 A^2\subseteq XA\qquad\text{for some}\quad
 1\in X=X^{-1}\subseteq A^3,\quad |X|\le K.
\]
The ambient group may be a symmetric local group, in which case
we require every word of length $200$ in $A$ to be defined.
We recall the precise conventions in Section~\ref{sec:pre}.
Throughout the paper we put
\[
 k=\max(2,\lceil K\rceil),\qquad u=\max(2^{32},\lceil\log_2k\rceil),
\]
and we say that an estimate costs at most $\beta$ \emph{bits} if it
holds up to a multiplicative factor $2^\beta$.

\begin{theorem}[Quasipolynomial local structure]\label{thm:main}
Let $A$ be a $K$-approximate group. Then $A^4$ contains a nonempty
coset nilprogression $P$ with either of the following two sets of
parameters.
\begin{enumerate}
\item\label{main:basic} \textup{(Basic form.)} $P$ has rank $r$ and
step $s$ in $C$-normal form, where
\[
 r,s\le u^{11\,560\,000},\qquad C\le2^{u^{11\,560\,000}},
\]
and there is a set $X\subseteq A$ with
\[
 |A|\le2^{u^{23\,120\,000}}|P|,\qquad
 |X|\le2^{u^{23\,120\,000}},\qquad A\subseteq XP .
\]
\item\label{main:step} \textup{(Logarithmic step.)} $P$ is in
$4^r$-normal form of rank $r\le u^{11\,560\,000}$ and step $s\le r$
with
\[
 2^s\le4k^7,\qquad\text{so that}\quad s\le7\log_2k+2,
\]
and there is a set $X\subseteq A$ with
\[
 |A|\le2^{u^{69\,360\,001}}|P|,\qquad
 |X|\le2^{u^{69\,360\,001}},\qquad A\subseteq XP .
\]
\end{enumerate}
\end{theorem}

In terms of $K$ alone, the rank and step in \eqref{main:basic} are
polylogarithmic and the size and covering losses are quasipolynomial,
of the shape $\exp((\log K)^{O(1)})$. When $K\le2^{2^{32}}$ one has
$u=2^{32}$, and all the bounds are then absolute constants. The \href{https://arxiv.org/abs/2612.19666v1}{first version} of this paper proved \eqref{main:basic} with the singly
exponential bounds $k^{97\,000}$ for the rank and step and
$2^{k^{291\,011}}$ for the normal form constant and the losses. The
present argument supersedes those bounds and remains finitary and
elementary. We use finite-dimensional real analysis, including
compactness to pass from a finite grid to an exact fixed point.
In particular it again avoids ultraproducts and the use
of the Gleason--Yamabe theorem in the solution of Hilbert's fifth
problem. We have made no effort to optimize the absolute exponents,
which record the bookkeeping of the formal proof. What matters is that
the exponent of $u$ is absolute. Theorem~\ref{thm:obstruction} below
shows that the losses cannot be polynomial in $K$. Indeed, at $K=2^n+1$ the
number of cosets of a finite-by-nilpotent subgroup met by $A$ can be
exactly $n!$, which is $\exp(\Omega(\log K\log\log K))$. A gap
remains between this lower bound and the quasipolynomial upper bound.

Here the progression $P$ includes the full fibres of its finite
subgroup, in accordance with the definition recalled in
Section~\ref{sec:pre}, and the normal form constant in
\eqref{main:step} is exactly $4^r$. The distinction between a normal
form constant and an upper bound for it matters in the local setting.
Normal form requires that \emph{every} word in certain auxiliary
boxes be defined, and enlarging a box may take a word outside the
domain of multiplication.

\subsection{Global consequences}\label{sec:globalintro}
In a global group the progression generates a subgroup, and the step
and rank estimates descend to it. Parts \eqref{glob:tf} and
\eqref{glob:central} below concern the \emph{subgroup rank}, that is, the
number of generators needed for every subgroup. This quantity is distinct
from the number of ordered directions of a progression. For these
two parts the covering sets in the definition of an approximate group
may consist of arbitrary centres, not necessarily in $A^3$.

\begin{corollary}[Global subgroup structure]\label{cor:global}
Let $A$ be a $K$-approximate group in a global group $G$.
\begin{enumerate}
\item\label{glob:basic} There are a subgroup $G_0\le G$, a finite
normal subgroup $I$ of $G_0$ and a finite set $P$ with
\[
 I\subseteq P\subseteq A^4,\qquad \langle P\rangle=G_0,
\]
such that $G_0$ has a nilpotent subgroup of finite index, the
quotient $G_0/I$ is nilpotent of class at most $u^{11\,560\,000}$
and generated by at most $u^{11\,560\,000}$ elements, and
\[
 |A|\le2^{u^{23\,120\,000}}|P|,\qquad A\subseteq XP
\]
for some $X\subseteq A$ with $|X|\le2^{u^{23\,120\,000}}$; moreover
$A$ meets at most $2^{u^{23\,120\,000}}$ left cosets of $G_0$.
\item\label{glob:step} The same holds with every occurrence of
$2^{u^{23\,120\,000}}$ replaced by $2^{u^{69\,360\,001}}$ and with
the class $c$ of $G_0/I$ satisfying $2^c\le4k^7$.
\item\label{glob:tf} Allow arbitrary covering centres. There are a
symmetric set $T\ni1$, closed under taking commutators, with
$T^{7u+1}\subseteq A^4$, and an integer $r$ with $2^r\le k^7$, such
that, writing $V=\langle T\rangle$,
\[
 |A|\le2^{u^{11\,559\,902}}|T|,\qquad A\subseteq XT
\]
for some $X\subseteq A$ with $|X|\le2^{u^{11\,559\,902}}$, the set
$A$ meets at most $2^{u^{11\,559\,902}}$ left cosets of $V$, and:
if $G$ is torsion-free, then $V$ is nilpotent of class at most $r$
and every subgroup of $V$ is generated by at most $r$ elements. In a
general group $G$ the same class and rank bounds hold for $V/J$,
where $J$ is the subgroup of all elements of finite order of $V$,
which is finite; there is then also a finite normal subgroup
$I\le J$ of $V$ with $I\subseteq T$ such that $V/I$ is nilpotent,
and $V$ has a nilpotent subgroup of finite index.
\item\label{glob:central} Allow arbitrary covering centres. In a
general group $G$ one may take a single $V=\langle T\rangle$ as in
\eqref{glob:tf}, with all three losses $2^{u^{69\,360\,001}}$,
together with finite normal subgroups $I\le L\le J$ of $V$ such that
$I\subseteq T$ and, writing $Q=V/I$: the quotient $Q$ is nilpotent
of class at most $r+1$, where $2^r\le2k^7$, and every subgroup of
$Q/Z(Q)$ is generated by at most $r$ elements; $J$ consists of all
elements of finite order of $V$, every subgroup of $V/J$ is
generated by at most $d$ elements and $V/J$ has class at most $d$,
where $2^d\le k^7$; and $L/I$ consists of the elements of finite
order of the centre $Z(Q)$, with every subgroup of $V/L$ generated
by at most $r+d$ elements, where $2^{r+d}\le2k^{14}$.
\end{enumerate}
\end{corollary}

Thus the only obstacle to a logarithmic subgroup rank in a general
group is finite \emph{central} torsion in the nilpotent quotient
$Q$. Whether the rank can be made logarithmic without excluding this
torsion, with a kernel still contained in $A^4$, remains open; parts
\eqref{glob:basic} and \eqref{glob:step} give polylogarithmic bounds
there.

\subsection{Long roots}
The first step towards Theorem~\ref{thm:main} is to find a large
subset $X$ of $A$ whose differences can be multiplied many times
without leaving $A^4$. We call $B=X^{-1}X$ a long root of $A^4$.
The density estimate concerns $X$ in $A$, while $B$ lies in $A^2$.
In a local group the existence of the products is itself part of
the conclusion (see Section~\ref{sec:pre}).

\begin{theorem}[Quasipolynomial long roots]\label{thm:roots}
Let $A$ be a $K$-approximate group, let $N\ge1$ be an integer, and
put $u=\max(2^{32},\lceil\log_2k\rceil,\lceil\log_2N\rceil)$. There
is a nonempty set $X\subseteq A$ with
\[
 |A|\le2^{u^{3501}}|X|
\]
such that all the differences $x^{-1}y$ with $x,y\in X$ exist, the
symmetric set $B=X^{-1}X$ satisfies $|X|\le|B|$, and for every
$n\le N$ every word of length $n$ in $B$ is defined together with
all of its interval values, and $B^n\subseteq A^4$. In a global
group the same conclusion holds when the covering sets are allowed
arbitrary centres in $A^3$.
\end{theorem}

The joint dependence on $K$ and $N$ must be superpolynomial.
Indeed, Theorem~\ref{thm:obstruction}\,\eqref{obs:box} exhibits, already in
abelian groups, a loss of at least $mn$ bits at $K=2^n+1$ and
$N=2^{m+3}$, which is quadratic in $u$ on the diagonal.

\subsection{Obstructions to polynomial structure}
The following theorem refutes polynomial forms of the structure
theorem in three ways. It does so for the number of cosets of a
finite-by-nilpotent subgroup, for the relative size of a normal form
progression at \emph{every} fixed power of $A$, and for the density
loss of long roots.

\begin{theorem}[Sharp factorial obstructions]\label{thm:obstruction}
\leavevmode
\begin{enumerate}
\item\label{obs:cover} For every $n\ge1$ there are a global group
$G$ and a $(2^n+1)$-approximate group $A\subseteq G$, with an inverse-closed
set $X\subseteq A$ such that $|X|\le2^n$ and $A^2\subseteq XA$. For
every subgroup $H\le G$ and every finite normal subgroup $I$ of $H$
with $H/I$ nilpotent, the set $A$ meets at least $n!$ left cosets of
$H$; and some abelian subgroup $U\le G$ has $A$ meeting at most $n!$
left cosets of $U$. Consequently, for all $c$ and $M$ there are
$k\ge\max(M,2)$ and a $k$-approximate group, with a symmetric
covering set containing $1$ inside $A$, meeting more than $k^c$ left
cosets of every such subgroup $H$.
\item\label{obs:prog} For all $n\ge1$ and $R\ge n!$ there is a
$(2^n{+}1)$-approximate group $A$ in a $200$-local group, with
$|A|=n!\,(2R+1)^n$, such that for every $d\ge1$ and every coset
nilprogression $P\subseteq A^d$ in $C$-normal form, with no
restriction on the rank, the step or the constant $C$,
\[
 |P|\le(2dR+1)^n,\qquad\text{and hence}\qquad n!\,|P|\le d^n|A| .
\]
Consequently, for all $c$ and $d\ge1$ there are arbitrarily large
$k$ and $k$-approximate groups $A$ with $k^c|P|<|A|$ for every such
$P\subseteq A^d$.
\item\label{obs:box} For all $n$ and $m$ there is a
$(2^n+1)$-approximate group $A$ in an abelian group, with an inverse-closed
set $Z\subseteq A$ such that $|Z|\le2^n$ and $A^2\subseteq ZA$. Every
finite set $D$ with $D^{2^{m+3}}\subseteq A^4$ satisfies
$2^{mn}|D|\le|A|$. More precisely, for integers $N\ge1$ and $d\ge0$, take $A=[-N,N]^n\cap\Z^n$. If $D^N\subseteq A^d$ then $|D|\le(2d+1)^n$, and if
$(X^{-1}X)^N\subseteq A^d$ then $|X|\le(d+1)^n$; both bounds are
attained.
\end{enumerate}
\end{theorem}

The group in \eqref{obs:cover} and \eqref{obs:prog} is
$\Z^n\rtimes S_n$, which is virtually abelian. The hypothesis on the
quotient $H/I$ is therefore essential, and the factorial loss is
exactly attained. Note that \eqref{obs:cover} bounds a
covering number, whereas \eqref{obs:prog} bounds the reciprocal relative
size $|A|/|P|$. These are different quantities. Moreover
\eqref{obs:prog} applies at every fixed power $d$, not only at the
fourth.

\subsection{Growth at one scale}
The dependence on $K$ in Corollary~\ref{cor:global} converts into a
growth gap at a single radius, with growth measured relative to the
first ball. Here and in the rest of the paper $\log$ denotes the
natural logarithm, except where the base is displayed.

\begin{corollary}[Growth gap at one scale]\label{cor:growth}
Let $S=S^{-1}$ be a finite generating set of a group $G$, with
$1\in S$. If for some integer $R\ge16$ one has
\[
 |S^R|\le R^{(\log R)^{1/11\,560\,000}/2^{36}}\,|S|,
\]
then $G$ is virtually nilpotent. The same conclusion follows from
the weaker exponent
\[
 (\log R)^{1/23\,120\,000}/2^{36}
\]
using only Corollary~\textup{\ref{cor:global}\,\eqref{glob:basic}};
the stronger exponent uses the chart constructed in the proof,
before the extraction of a progression.
\end{corollary}

Shalom and Tao \cite[Corollary~1.10]{ST} proved a gap of the shape
$R^{c(\log\log R)^c}$ for one word ball; see Ozawa \cite{Ozawa} for
a functional-analytic proof of Gromov's theorem. For each fixed
$c>0$, the exponent $(\log R)^{1/11\,560\,000}/2^{36}$ eventually
exceeds $c\log\log R$. The first version gave the exponent
$10^{-8}\log\log R$, which can be larger at finite radii.
A companion development, available at
\url{https://doi.org/10.5281/zenodo.25223354}, obtains by a
direct random walk argument a sharper gap of the shape
$\exp(c(\log R)^2)$ for the total growth; the corollary above is
recorded because it follows directly from the structure theorem.

\subsection{Relation to earlier work}
Breuillard, Green and Tao pass from an ultraproduct of approximate
groups to a locally compact model, and thence to a Lie model
\cite[\S\S7--9]{BGT}; see also Hrushovski \cite{Hrushovski}, whose
model-theoretic stabilizer theorem initiated this line, Breuillard
\cite[\S3]{Breuillard} and Tao \cite[\S1.9]{TaoHilbert}. These
arguments give no explicit bounds. In a global group, allowing the
larger ambient power $A^{12}$, Breuillard, Green and Tao obtain rank
and step $O(K^2\log K)$ \cite[Theorem~2.12]{BGT}; our
Theorem~\ref{thm:main}\,\eqref{main:step} keeps the local hypothesis
and the fourth power while making the step logarithmic and the rank
polylogarithmic. Tointon \cite[\S7.1]{Tointon} deduces a global
covering theorem from the subgroup structure theorem; for properness
of nilprogressions see Tessera and Tointon \cite{TT}.

In the abelian case, quantitative Freiman theorems go back to
Green and Ruzsa \cite{GR}, and the best general bounds, which are
quasipolynomial of the same shape as ours, come from the
Bogolyubov--Ruzsa lemma of Sanders \cite{SandersBR}, building on the
almost-periodicity method of Croot and Sisask \cite{CS}. The
polynomial Freiman--Ruzsa conjecture of Marton was proved for
bounded-torsion abelian groups by Gowers, Green, Manners and Tao
\cite{GGMT,GGMTtorsion}; Theorem~\ref{thm:obstruction} shows that no
such polynomial statement extends to coset covers or normal-form
progressions over general groups. In the nilpotent setting see
Breuillard and Green \cite{BGnil} and Tointon \cite{Tointon2014}.
Eberhard \cite[Theorem~1.4]{Eberhard} gave, for arbitrarily large
$K$, examples needing more than $K^{\log\log K}$ cosets of any
finite-by-solvable subgroup; part \eqref{obs:cover} of
Theorem~\ref{thm:obstruction} sharpens the count to an exact
factorial minimum for finite-by-nilpotent subgroups, attained by an
abelian subgroup, and keeps the covering set symmetric and inside
$A$.

For the spectral toolkit we remain indebted to Sanders
\cite{Sanders}, who used regular spectral cuts, projected
translations and packing for multiplicative pairs in finite groups.
Related stability and almost-periodicity appear in Gowers and Hatami
\cite{GH}; for regularity under additional hypotheses see
\cite{CPT,CP}, and for small elements and their centralizers in the
unitary case see \cite[\S\S2--3]{BG}. Tao's product set estimates
\cite{TaoProduct} enter the growth argument. The two-speed
variational argument of Section~\ref{sec:var}, the long roots of
Theorem~\ref{thm:roots} and the entropy packing of
Section~\ref{sec:box} appear to be new.

\subsection*{Formalization}
The \href{https://doi.org/10.5281/zenodo.25217882}{archived Lean formalization}
(DOI \nolinkurl{10.5281/zenodo.25217882}) uses Lean~4.28.0 and Mathlib.
The \href{https://github.com/agupta/math/tree/2e68fdef246ac4b50fc6c8b9e72a158409d532f5/effective-approximate-groups/lean}{Lean~4.36.0 port}
uses \texttt{lean/EffectiveBGT/}.
The development contains no \texttt{sorry}. The audit in
\texttt{Checks.lean} checks the axiom dependencies of the
project theorems and the principal statements, allowing only
\texttt{propext}, \texttt{Classical.choice} and \texttt{Quot.sound}.
The principal statements and proofs are listed below. All names
belong to the namespace \texttt{BGT}, file names are relative to
the archived \texttt{lean/} directory, and the extension \texttt{.lean} is omitted.
\begin{center}
\footnotesize
\begin{tabular}{@{}lll@{}}
\toprule
Result & Statements & Proof file\\
\midrule
\ref{thm:main}\,\eqref{main:basic} & \texttt{Theorem11Quasipoly} & \texttt{QuasipolyBGT}\\
\ref{thm:main}\,\eqref{main:step} & \texttt{Theorem11LogStep} & \texttt{StepQuasipoly}\\
\ref{cor:global}\,\eqref{glob:basic} & \texttt{Corollary12Quasipoly} & \texttt{QuasipolyBGT}\\
\ref{cor:global}\,\eqref{glob:step} & \texttt{Corollary12LogStep} & \texttt{StepQuasipoly}\\
\ref{cor:global}\,\eqref{glob:tf} & \texttt{Corollary12TorsionFree} & \texttt{QuasiRank}\\
 & \texttt{Corollary12ModuloTorsion} & \\
\ref{cor:global}\,\eqref{glob:central} & \texttt{Corollary12CentralRank} & \texttt{CentralRank}\\
\ref{thm:roots} & \texttt{LongRoot}, \texttt{GlobalLongRoot} & \texttt{LongRoot}\\
\ref{thm:obstruction}\,\eqref{obs:cover} & \texttt{FactorialObstruction} & \texttt{LatticeObstruction}\\
 & \texttt{NoPolynomialCover} & \\
\ref{thm:obstruction}\,\eqref{obs:prog} & \texttt{FactorialProgressionObstruction} & \texttt{ProgressionObstruction}\\
 & \texttt{NoPolynomialProgression} & \\
\ref{thm:obstruction}\,\eqref{obs:box} & \texttt{BoxRootObstruction} & \texttt{BoxRoot}\\
 & \texttt{QuadraticRootObstruction} & \\
\ref{cor:growth} & \texttt{Corollary14Chart} & \texttt{QuasipolyGrowth}\\
 & \texttt{Corollary14Quasipoly} & \\
\bottomrule
\end{tabular}
\end{center}
The proof names are obtained from the statement names by lowering
the initial letter. Each statement in the table is stated in the
file obtained by appending \texttt{Statement} to the name of its
proof file, with three exceptions:
\begin{center}
\footnotesize
\begin{tabular}{@{}ll@{}}
\texttt{Corollary12Quasipoly} & \texttt{QuasipolyGlobalStatement}\\
\texttt{Corollary12LogStep} & \texttt{StepQuasipolyGlobalStatement}\\
\texttt{GlobalLongRoot} & \texttt{GlobalLongRootStatement}\\
\end{tabular}
\end{center}
These three statement files import only Mathlib.
The development also retains the
statements and proofs of the first version, including the singly
exponential local theorem and its global corollaries, and records
further results not discussed here: a fixed-height logarithmic rank
theorem in a power $A^{m(K)}$, explicit forms of the geometric
corollaries of \cite[\S11]{BGT}, the embedding theorem
\cite[Theorem~2.13]{BGT}, and bounded-torsion variants.

\subsection{Outline of the proof}\label{sec:outline}
Before describing the proof we examine the statement of
Theorem~\ref{thm:roots} in the simplest case. In additive notation,
let $m\ge1$ be an integer and let $A=\{-m,\dots,m\}$ be an interval
of integers. The sumset $A+A=\{-2m,\dots,2m\}$ is covered by the two
translates $A-m$ and $A+m$, so adjoining the centre $0$ gives a
$3$-approximate group in our convention. Fix
an integer $N\ge4$ and try $X=\{0,1,\dots,r\}$ with $0\le r\le m$.
Writing $nB$ for the set of sums of $n$ elements of $B$, which plays
the role of $B^n$, we find
\[
 B=X-X=\{-r,\dots,r\},\qquad
 nB=\{-nr,\dots,nr\},\qquad
 4A=\{-4m,\dots,4m\}.
\]
Hence $nB\subseteq4A$ for every $n\le N$ exactly when $Nr\le4m$.
The largest admissible choice is $r=\lfloor4m/N\rfloor$, which
satisfies $r\le m$ because $N\ge4$, and for this choice
\[
 |X|=r+1>\frac{4m}N,\qquad |A|=2m+1\le4m<N|X|.
\]
Thus a subset of $A$ of relative density greater than $1/N$ has a
difference set whose elements may be added together $N$ at a time
without leaving $4A$. This is the picture behind the name of the
theorem. The dependence on $N$ is necessary even here. If $X$ is any
nonempty subset of $A$ with $N(X-X)\subseteq4A$, and $d$ is the difference
between its largest and smallest elements, then $Nd$ lies in $4A$,
so $d\le4m/N$ and $|X|\le4m/N+1$. In a general approximate group
there is no ordering to suggest a choice of $X$, and the theorem
replaces the factor $N$ of the example by $2^{u^{3501}}$.

\begin{figure}[ht]
\centering
\begin{tikzpicture}[x=1cm,y=1cm,
  stage/.style={inner sep=2pt,font=\small},
  transition/.style={-{Stealth[length=3.6pt,width=3.2pt]},draw=black!75,line width=.42pt},
  labeltext/.style={font=\footnotesize,inner sep=2pt,text=black!85}]
\node[stage] (v) at (0,0) {scores};
\node[stage] (m) at (2.6,0) {mixed words};
\node[stage] (r) at (5.5,0) {$B^N\subseteq A^4$};
\node[stage] (d) at (8.3,0) {slab $D$};
\node[stage] (c) at (10.7,0) {chart};
\node[stage] (q) at (13.2,0) {$P\subseteq A^4$};
\draw[transition] (v) -- node[labeltext,above]{balance} (m);
\draw[transition] (m) -- node[labeltext,above]{sampling} (r);
\draw[transition] (r) -- node[labeltext,above]{increments} (d);
\draw[transition] (d) -- node[labeltext,above]{probe} (c);
\draw[transition] (c) -- node[labeltext,above]{packing} (q);
\end{tikzpicture}
\caption{From the two-speed scores to the normal box. The
logarithmic step and the subgroup rank are both read off from the
chart, by counting labels of conjugation actions measured in the
original window.}
\label{fig:scheme}
\end{figure}
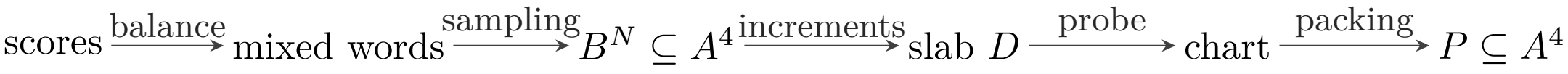

In the integers every sum exists, and the only question is where it
lies. In a local group a word of length $n$ in $B$ need not be
defined at all, and Theorem~\ref{thm:roots} asserts its existence as
part of the conclusion. We therefore cannot argue with long products
of group elements before the theorem is proved. Instead, each
element of $A$ acts by a fixed permutation of the finite window
$\Omega=A^{72}$, and this permutation agrees with left
multiplication near the identity. In the example the window is
$\{-72m,\dots,72m\}$, and translation by an element $x$ of $A$ does
not preserve it. One may use instead the cyclic shift by $x$ modulo
$144m+1$, which agrees with translation at every point $y$ of the
window for which $y+x$ is again in the window. Products of many such
permutations exist even where products of many group elements do
not, and the whole construction takes place in this finite
permutation space. The price is that a statement about a product of
permutations is not yet a statement about a product of group
elements, and the return to the group requires a separate argument,
which is sketched below. The main steps are shown in
Figure~\ref{fig:scheme}.

\subsubsection*{Why the first argument was exponential}
It is convenient to measure losses in bits. Passing from a finite
set to a subset of relative density $2^{-\ell}$ costs $\ell$ bits,
and the costs of successive steps add.
Theorem~\ref{thm:roots} allows $u^{3501}$ bits in total, a
quantity polynomial in $u$.

The construction of the first version controlled escape from a
neighbourhood by a weighted averaging matrix, and estimated the size
of the resulting ball by partitioning $A$ according to the entries
of compressed translates of that matrix. The number of cells of the
partition is exponential in the resolution, and the resolution is
polynomial in $K$. Thus the first counting step alone costs a factor
$2^{K^{O(1)}}$, which is $K^{O(1)}$ bits and far exceeds the
allowance. To obtain a quasipolynomial bound we must instead retain
at least a $2^{-u^{O(1)}}$ fraction at each step and control the sum
of the losses in bits.

\subsubsection*{The two-speed score}
The replacement rests on an elementary estimate. For a permutation
$\pi$ of $\Omega$ write $U_\pi$ for the orthogonal operator which it
induces on $\R^\Omega$. If $\pi_1,\dots,\pi_n$ are permutations and
$f$ is a vector, then
\[
 U_{\pi_1}\cdots U_{\pi_n}f-f
 =\sum_{i=1}^n U_{\pi_1}\cdots U_{\pi_{i-1}}\bigl(U_{\pi_i}f-f\bigr),
 \]
by telescoping. In particular,
\[
 \norm{U_{\pi_1}\cdots U_{\pi_n}f-f}
 \le\sum_{i=1}^n\norm{U_{\pi_i}f-f},
\]
since each operator is an isometry. A
vector which every letter moves by at most $\varepsilon/n$ is
therefore moved by at most $\varepsilon$ under every word of length
$n$, and under every prefix of such a word. Control of long words is
in this way reduced to control of single letters, provided that the
displacement under a letter is inversely proportional to the number
of times the letter may occur.

A reference unit vector $v$ on $\Omega$, produced by sampling in
Section~\ref{sec:sampling}, is nearly invariant under a family of
permutations. We seek a vector $f$ near $v$ which is much more
invariant, so invariant that products of $2^u$ permutations still
move it little. By the telescoping estimate it suffices that each of
these permutations moves $f$ by a small multiple of $2^{-u}$.

The letters are of two kinds, and this is the reason for two speeds.
The active letters are the ratios whose long products we wish to
control, and a word may contain $2^u$ of them. The conjugators enter
because the ratios must remain controlled after conjugation, and a
word contains comparatively few of them. It would be wasteful to ask
the same invariance of both kinds. We therefore work with a fast
alphabet of active letters at speed $a$ and a slow alphabet of
conjugators at speed $b$. The squared displacement of a vector under
a letter is weighted by the square of the speed of that letter, so
that a bounded weighted cost at speed $a$ corresponds to a
displacement of order at most $1/a$.

It would be natural to choose $f$ by minimising the squared distance
to $v$ plus the average weighted cost of the letters. Such a
minimiser is invariant on average, whereas a word may consist of the
worst letters, and averages do not suffice. The variational argument
which we use is more elaborate. The vector $f$ is one coordinate of
a fixed point of a system of equations. The other coordinates are a
matrix $Q$, which is a regularized covariance of the increments of
$f$, and probability laws on the two alphabets. Each letter is
assigned a score. For an active letter the score combines its
squared cost, a reward read from $Q$, and a penalty for not
commuting with $Q$, and for a conjugator there is no reward. The
laws balance the scores, so that the mean score of any inverse pair
is at most the overall mean plus a small error.

The argument then divides according to the size of the pairing
$h=\langle C,Q\rangle$, where $C$ is the covariance of the active
increments of $f$. When $h$ is small, a maximum principle for a
drift functional along the reachable positions converts stationarity
into the desired uniform invariance. When $h$ is large, a spectral
cut of $Q$ colours the active letters by compressed matrix entries.
Ratios within one colour class have small reward, so passing to a
largest class strictly decreases the balanced objective, and this
can happen only boundedly often. Each such passage costs a number of
bits which is polynomial in $u$, in contrast with the partition of
the first version.

Iterating over doubling speeds gives the uniform mixed-word theorem,
Theorem~\ref{thm:mixed}. It provides a subset $Y$ of the active
indices, of relative density at least $2^{-u^{1650}}$, whose ratios,
even conjugated by the slow alphabet, move $f$ by at most
$u^{-1700}2^{-u}$ each, while each conjugator moves $f$ by at most
$u^{-1700}$. By the telescoping
estimate, a word with at most $2^u$ active letters and at most
$u^{100}$ conjugators moves $f$ by at most
\[
 2^u\cdot u^{-1700}2^{-u}+u^{100}\cdot u^{-1700}
 =u^{-1700}+u^{-1600},
\]
and the same bound holds for each of its prefixes. Since $f$ is
close to $v$, the reference vector $v$ is itself moved only slightly
by all such words.

\subsubsection*{Long roots and the prefix induction}
Applied to the translation action of $A$ itself, the mixed-word
theorem controls products of up to $2^u$ permutation ratios on the
vector $v$. A separate induction on the prefixes of a word converts this control into
membership in $A^4$. Since each prefix moves $v$ only slightly, its inverse must carry one support point
of $v$ to another. The difference condition built into the sampled
vector then supplies a local translator in $A^4$ between the two points, and local right
division identifies the prefix with that translator. The key point
is that the radius of the identification never shrinks along the
induction. This proves Theorem~\ref{thm:roots}.

\subsubsection*{A slab with a thin boundary, and the chart}
Theorem~\ref{thm:roots} is applied at the enormous length
$N=u^{30\,000\,000}$, and the mixed-word theorem is applied a second
time, at a higher scale, to the ratios of the resulting root,
conjugated by medium-length words. Orbit growth arguments then
produce a symmetric slab $D$ with $D^{200}\subseteq A^4$,
$|D^{200}|\le k'|D|$ for $k'=2^{u^{3502}}$, and a boundary smaller
than $D$ by the factor $k'^{1200}$. Along the powers of the test
ratios, the rows of the averaging kernel of $D$ consequently move
extremely slowly. The two spectral cuts of Appendix~\ref{app:slab}
convert this information into a vector chart with
nearly additive coordinates whose ball of radius $1/1000$ contains
the whole test set $F$, with $|\Omega|\le2^E|F|$ for
$E=u^{3502}+u^{11\,559\,900}$.

\subsubsection*{Entropy packing}
In the first version, packing in the chart was estimated through the
cell partition. Here the test set itself is the measuring stick.
A separated family in any ball of the chart is amplified by powers
to a fixed scale, and the left translates of $F$ by the amplified
points are disjoint subsets of $\Omega$. Since $|\Omega|\le2^E|F|$, every scale packs
with the single coefficient $2^E$, uniformly. The tower of central
directions of the first version then has length at most $2E$, the
box it produces is in $2^{4E}$-normal form inside $A^4$, and
$j=162(2E+1)$ halvings of the radius connect the ball containing $F$
to the box, giving Theorem~\ref{thm:main}\,\eqref{main:basic} with
losses of $E(j+1)$ bits.

\subsubsection*{Counting in the original window}
The logarithmic step and the subgroup rank come from counting
\emph{labels of conjugation actions}. A discretized patch of the
chart generates a nilpotent group $W$. We count the actions on
a small test set that can be realized by short ambient words. The number of labels
realized by elements of $A^d$ is controlled from both sides. The covering
property bounds it above, with a loss of only $k^{d-1}$. A weighted
local Kemperman inequality gives a doubling at each strict layer
of the commutator tests on the ball. With $t$ such layers the class
is at most $s=1+t$ and $2^s\le4k^7$, the logarithmic
step. For the rank, the same counting is performed against a flag of
isolated cyclic subgroups in a torsion-free quotient of $W$. Each
cyclic factor supplies both one generator and one doubling, which gives
$2^r\le k^7$ for the subgroup rank in the torsion-free case, and the
corresponding statements modulo torsion and modulo central torsion
in general.

\subsubsection*{Obstructions}
The examples are boxes in $\Z^n$ crossed with the symmetric group
$S_n$ acting by coordinate permutations. The point is that an element of a
finite-by-nilpotent subgroup must fix, under conjugation, every pure
translation of the subgroup. Indeed, iterated commutators of the element with such a translation descend to the
finite kernel, and since the lattice is torsion-free this forces the translation to be fixed. This yields $n!$ distinct cosets, met exactly by the
translation lattice, and the volume count $|P|\le(2dR+1)^n$ for
every normal-form progression in $A^d$.

\subsection*{Note on AI assistance}
The proof strategy, the manuscript and the accompanying Lean~4
formalization were largely generated by large language models, under
the author's problem selection, direction and verification workflow.
The Lean development verifies the principal results in the precise
forms recorded in the statement files in the table above, over
Mathlib alone, with no \texttt{sorry} and no axioms beyond
\texttt{propext}, \texttt{Classical.choice} and \texttt{Quot.sound}.
The prose
exposition sometimes retains more of the numerical slack of the
formal proofs, and the intermediate lemmas may differ in presentation from their
formal counterparts. Appendix~\ref{app:guide} lists the relevant
modules and results. Independent scrutiny of the
manuscript and of the Lean statements is welcome.

\section{Preliminaries}\label{sec:pre}
In this section we recall the conventions for local groups and for
normal form, record the window estimate, and prove the spectral cut
used in Section~\ref{sec:mixed}.

\subsection{Products and restrictions}\label{sec:conventions}
We recall the conventions of \cite[Definitions 1.1--1.2 and
Appendix B, B.1--B.12]{BGT}. A symmetric local group $G$ is a
topological space with an identity $1$, a continuous inversion defined
everywhere, and a continuous multiplication defined on an open subset of
$G^2$ which contains both identity axes together with the pairs
$(x,x^{-1})$ and $(x^{-1},x)$. The identity and inverse laws are assumed to
hold, and $(xy)z=x(yz)$ whenever both sides exist. When the domain of
multiplication is all of $G^2$ the group is global. Throughout the
local arguments we use the discrete topology, as in B.3, including
for the windows and quotients. The restriction of $G$ to a symmetric
open identity neighbourhood keeps precisely those products whose
inputs and output lie in the neighbourhood.

A word $x_1\cdots x_m$ is said to be defined if every nonempty interval
of it has a value $x_{[i,j]}$, with $x_{[i,i]}=x_i$, in such a way that
\[
 x_{[i,h]}x_{[h+1,j]}=x_{[i,j]}\qquad(i\le h<j)
\]
is a defined product at every split. The values are then unique, by
induction on the length of the interval, and the empty word is given
the value $1$. As emphasized in B.5, it does not suffice to consider
the two extreme associations alone. A product of sets is defined when
this condition holds for every choice of letters, and it then consists
of all the resulting values. We write $A^0=\{1\}$. A multiplicative
set is a finite nonempty set $A$ for which $(A\cup A^{-1})^{200}$ is
defined, and for an approximate group we require in addition the
symmetry, identity and covering properties stated in the
introduction.

A restriction is cancellative if both cancellation laws hold and
$(xy)^{-1}=y^{-1}x^{-1}$ whenever both products exist. If $U$ is a
symmetric open identity neighbourhood for which $U^6$ is defined, then
the restriction to $U$ has this property (B.7--B.8). The
cancellation laws follow on evaluating $x^{-1}xy$ and $yxx^{-1}$ in the
ambient group, and any right inverse $z$ of $x$ equals $x^{-1}$, as one
sees by comparing $x^{-1}(xz)$ with $(x^{-1}x)z$. Thus inversion is
involutive, and by concatenation the inverse of a word in $A$ of
length at most $100$ is the reversed word of inverses. Cancellation
of a block within a word is valid whenever the corresponding back
multiplication is available.

A sub-local group is a symmetric identity restriction together with an
associated open neighbourhood $V$ of it, such that products of its
elements remain in it whenever they are defined in $V$. It is a subgroup
if its multiplication is globally defined there. Given a normal
sub-local group $I$ of a cancellative local group and a symmetric open
identity neighbourhood $\mathcal W$ with $\mathcal W^6\subseteq V$,
the constructions of B.11--B.12 provide a cancellative quotient
$\mathcal W/I$: two elements define the same class when $xy^{-1}\in I$,
classes are inverted through their representatives, and are multiplied
whenever some product of representatives lies in $\mathcal W$. The
projection preserves the identity, inversion and every defined
product. The first version of this paper carries out the case needed
here in detail.

\begin{lemma}[Short blocks]\label{lem:blocks}
Let $A$ be a $K$-approximate group and $n=|A|$. Then
$|A^i|\le K^{i-1}n$ for $1\le i\le72$. Suppose every proper nonempty
interval of a word of length at least two has a compatible value in
$A^{12}$. Then the whole word is defined, and its value can be found
at any split.
\end{lemma}
\begin{proof}
For the first assertion we use the inclusion
$A^i\subseteq XA^{i-1}$ for $2\le i\le72$, which is obtained by replacing the
first two letters of a word by means of the covering property and
reassociating at most $i+2$ letters; the bound then follows by
induction on $i$. For the second assertion, the point is that the word may be long while its pieces are short. At any split the two blocks are proper intervals, so their values lie in $A^{12}$ and their product exists. It remains to see that this product is the same at every split. Any two splits cut the word into three blocks, each with a value in $A^{12}$, and hence of total
expanded length at most $36$. The two associations of these three
blocks therefore agree, and by compatibility they are the products at the two splits. Thus the value of the word does not depend on the
split. Applying this argument successively, by induction on the length
of the interval, one may treat words with arbitrarily many letters,
provided that the interval values keep returning to $A^{12}$.
\end{proof}

\subsection{Normal form}\label{sec:normalform}
We follow the terminology of \cite[2.3--2.9]{BGT}. Given $r$ formal
generators $u_i$ and positive reals $N_i$, the progression
$Q=P(u_1,\ldots,u_r;N_1,\ldots,N_r)$ consists of the values of all words
in which the index $i$ occurs at most $N_i$ times, both signs being
counted together; all of these words are required to exist. Formal
generators which happen to have equal values do not merge their counts.
We put $x^y=y^{-1}xy$ and $[x,y]=x^{-1}y^{-1}xy$. Signed letters have
degree one, and brackets add degrees. A nilprogression of step
$s\ge0$ is a progression in which every bracket tree of degree $s+1$
is defined and trivial. Here we expand each bracket as a word,
reversing the order and switching all signs for the inverse of a word.

For $C\ge1$, we say that $Q$ is in $C$-normal form if the following
three conditions hold.
\begin{enumerate}
\item For $i<j$ and both signs independently,
\begin{equation}\label{eq:upper}
 [u_i^{\pm1},u_j^{\pm1}]\in
 P\left(u_{j+1},\ldots,u_r;\frac{C N_{j+1}}{N_i N_j},\ldots,
 \frac{C N_r}{N_i N_j}\right).
\end{equation}
\item The ordered products $u_1^{a_1}\cdots u_r^{a_r}$ with integral
$|a_i|\le N_i/C$ are distinct.
\item For $V_N=\prod_i(2\lfloor N_i\rfloor+1)$ one has
$V_N/C\le |Q|\le C V_N$.
\end{enumerate}
In a global group the first condition supplies a central series for
the group generated by the letters, so the step is at most $r$. In
the local setting the word domains require proof.

In the global case, a coset nilprogression is the full inverse image of
$Q$ under a quotient map $G_0\to G_0/I$, where $G_0$ is a subgroup and
$I$ is a finite normal subgroup of it. In the local case one uses
instead the projection $\mathcal W\to\mathcal W/I$, where $I$ is a
finite genuine subgroup, $G_0$ is a symmetric cancellative
normalizing neighbourhood, and $\mathcal W$ is a symmetric
neighbourhood of $I$ with $\mathcal W^6$ defined,
$\mathcal W^6\subseteq G_0$ and
$\mathcal W I=I\mathcal W=\mathcal W$. In either case the rank, step
and normal form are those of $Q$. An empty list of generators gives
$Q=\{1\}$, so that rank and step zero are permitted.

\subsection{Spectral estimates}\label{sec:spectral}
All spaces carry counting measure. We write $\norm{M}$ for the Euclidean
operator norm of a matrix $M$ and $\norm{M}_{\Hs}$ for its
Hilbert--Schmidt norm. Thus $\norm M\le\norm M_{\Hs}$, and the
Hilbert--Schmidt norm is invariant under orthogonal changes of basis
on either side.

\begin{lemma}[Spectral cut]\label{lem:gap}
Let $Q$ be a real symmetric matrix with $\norm Q_{\Hs}\le1$ and let
$D\ge1$. One can choose a threshold in $[1/D,2/D]$ so that the
orthogonal projection $\Pi$ onto the eigenspaces of the eigenvalues
of modulus above the threshold satisfies
\[
 \operatorname{rank}\Pi\le D^2,\qquad
 \norm{Q(1-\Pi)}\le 2/D,
\]
the moduli of eigenvalues on the two sides of the threshold differ
by at least $1/(2D^3)$, and for every orthogonal $U$,
\[
 \norm{(1-\Pi)U\Pi}\le 2D^3\norm{UQ-QU}_{\Hs},\qquad
 \norm{\Pi U(1-\Pi)}\le 2D^3\norm{UQ-QU}_{\Hs}.
\]
\end{lemma}
\begin{proof}
By the spectral theorem, $Q$ admits an orthonormal eigenbasis, and
the squares of the eigenvalues sum to $\norm Q_{\Hs}^2\le1$, so that
at most $D^2$ of them have modulus at least $1/D$. Suppose that $m\le
D^2$ of the absolute eigenvalues, counted with multiplicity, lie in
$[1/D,2/D]$. We arrange these in increasing order and adjoin the two
endpoints of the interval. The resulting $m+1$ gaps, some of which
may be zero, have lengths summing to $1/D$, and so one of them has
length at least
\[
 \frac{1/D}{m+1}\ge\frac{1}{D(D^2+1)}\ge\frac1{2D^3}.
\]
We cut immediately above the left endpoint of such a gap, retaining
only eigenvalues of strictly larger modulus. The rank and norm bounds
are then immediate. Two eigenvalues on opposite sides of
the cut differ by at least the full length of the gap, even when they
have opposite signs. In the eigenbasis, the entries of the commutator
$UQ-QU$ are $(\lambda_j-\lambda_i)U_{ij}$. Dividing by
$\lambda_j-\lambda_i$ for those pairs of indices that lie across the
cut, and summing the squares, we obtain the two commutator bounds.
\end{proof}

\section{A two-speed variational argument}\label{sec:var}
Our aim is to control the displacement of a single vector under
long products of permutations. Permutations act on vectors by
isometries, so the displacement under a word is at most the sum of
the displacements under its letters, as in the telescoping estimate
of Section~\ref{sec:outline}. It is therefore enough to control each
letter separately, with a bound inversely proportional to the number
of times that the letter may occur in a word.

The difficulty is to obtain such bounds simultaneously. An average
over letters may conceal a single large displacement. We shall let
the averaging measure depend on the vector, giving more weight to
letters with high scores. The two speeds remain fixed throughout
this section. Section~\ref{sec:mixed} explains how to increase one
speed while keeping the other fixed.

Fix a finite set $\Omega$. For a permutation $\pi$ of $\Omega$ write
$U_\pi$ for the operator $U_\pi f(z)=f(\pi^{-1}z)$ on $\R^\Omega$ and
$D_\pi=U_\pi-1$. An \emph{alphabet} is a finite nonempty index set
equipped with a map to the permutations of $\Omega$ and an involution
$\sigma\mapsto\sigma^{-1}$ which the map carries to inversion of permutations. Each orbit of the involution, including a singleton, is an \emph{inverse pair}. The
map to permutations need not be injective, and no composition law on
the indices is assumed. The formal proof uses sets of permutations,
so repeated labels are removed before choosing the laws there. We fix an \emph{active} alphabet $H$ at speed
$a$ and a \emph{fixed} alphabet $T$ at speed $b$, where $0<b\le a$,
each containing an index acting by the identity, and a unit vector
$v\in\R^\Omega$. A \emph{law} on an alphabet is a probability
distribution invariant under the involution.

Given laws $R$ on $H$ and $S$ on $T$, set for a vector $m$
\[
 E(m)=a^2\,\Ex_{s\sim R}\norm{D_sm}_2^2,\qquad
 F(m)=b^2\,\Ex_{t\sim S}\norm{D_tm}_2^2,\qquad
 J(m)=\norm{m-v}_2^2+E(m)+F(m),
\]
and write $E,F,J$ without an argument for the values at the vector
$f$ below. We shall also need a real symmetric matrix $Q$ and a parameter
$\tau>0$. The matrix is meant to record the directions in which the
active increments of $f$ concentrate, and $\tau$ weights the cost
incurred when a letter fails to commute with $Q$. Given these, put
\[
 C=a^2\,\Ex_R\,(D_sf)(D_sf)^*,\qquad
 e_\sigma=\norm{U_\sigma Q-QU_\sigma}_{\Hs},\qquad
 h=\langle C,Q\rangle_{\Hs},
\]
and define the \emph{scores}
\[
 A_s=a^2\Bigl(\norm{D_sf}^2-\frac{\langle D_sf,QD_sf\rangle}4
 +\frac{\tau e_s^2}{16}\Bigr)\quad(s\in H),\qquad
 B_t=b^2\Bigl(\norm{D_tf}^2+\frac{\tau e_t^2}{16}\Bigr)\quad(t\in T).
\]
For an alphabet of size $n$ with scores $L_\sigma$, write $\bar
L_\sigma$ for the average of $L$ over the inverse pair of $\sigma$.
The \emph{balanced law} of the scores, at precision $\eps>0$, gives
$\sigma$ a weight proportional to
$(\eps/n+\max\bar L-\bar L_\sigma)^{-1}$. These weights are constant
on inverse pairs, so the result is a law. The weight is largest on the
letters whose scores are closest to the maximum, and
Lemma~\ref{lem:fixed} shows that this keeps every pair score within
$\eps$ of the mean.

\subsection{A finite grid argument}\label{sec:grid}
The two averages below must be chosen simultaneously. We give the
elementary fixed point argument we shall use, since it separates a
finite counting problem from a single passage to the limit.

Subdivide $[0,1]^d$ into cubes of side $1/n$. At each grid vertex
write $d$ bits $b_1,\ldots,b_d$, subject only to the rule that
$b_i=0$ on $x_i=0$ and $b_i=1$ on $x_i=1$.
We claim that some small cube sees both values of every bit.
The pair of vertices witnessing the change may depend on $i$.

Here is a parity proof. All sums in the next two paragraphs are
modulo two. If $A$ assigns a bit to each small $j$-face, let
$\partial^* A$ assign to a small $(j+1)$-face the sum of $A$ over
its facets. Then $(\partial^*)^2=0$, since every face of codimension
two is counted twice. Likewise, summing $\partial^* A$ over a tiled
coordinate face leaves just the sum of $A$ on its boundary.

Put $A_0=1$ at every vertex and recursively define
\[
 A_j=\partial^*(b_j A_{j-1}),\qquad 1\le j\le d,
\]
where the bit multiplying $A_{j-1}$ on a face is read at its
coordinatewise least vertex. We check two assertions by induction.
First, $A_j$ vanishes on a face if any of the first $j$ bits is
constant on its vertices. For an earlier bit this follows on each
facet separately. For the last bit it follows by pulling the common
value out of the sum and using $\partial^* A_{j-1}=0$, which holds
also for $A_0$. Second, on every full coordinate face with the first
$j$ coordinates free and the remaining coordinates fixed at grid
values, the sum of $A_j$ is one. This holds for $j=0$. In the
boundary sum for the induction step the sides $x_i=0,1$ with $i<j$
contribute zero by the first assertion for $A_{j-1}$. The side
$x_j=0$ contributes zero by its multiplier. On $x_j=1$ we recover
the preceding sum, which is one. Taking $j=d$ proves the claim.

Now let $P$ be a continuous map from the cube into itself and put
$g(x)=P(x)-x$. Use bit zero for $g_i(x)>0$ and bit one for
$g_i(x)<0$, breaking ties to obey the boundary rule. This is
possible since $P$ takes values in the cube. At any vertex $z$ of
the cube just found,
\[
 \norm{P(z)-z}_\infty\le
 \sup_{\norm{x-y}_\infty\le 1/n}\norm{g(x)-g(y)}_\infty .
\]
Indeed each coordinate sees the opposite weak sign somewhere in
that cube. In particular, for $L$-Lipschitz $P$ the error is at
most $(L+1)/n$. For a continuous map the error tends to zero by
uniform continuity. A convergent subsequence of these vertices
therefore yields an exact fixed point. Rescaling the coordinates
gives the same conclusion for any finite product of closed bounded
intervals, with singleton coordinates omitted.

\subsection{Simultaneous equations}
The vector $f$, the matrix $Q$ and the two laws depend on one another.
The laws are balanced for scores computed from $f$ and $Q$, while $f$
and $Q$ solve linear equations whose coefficients are the laws. We
therefore produce all four objects at once by a fixed point argument.

\begin{lemma}[Balanced fixed point]\label{lem:fixed}
Let $0<\tau\le1$ and $\eps>0$. There exist a vector $f$ with
coordinates in $[-1,1]$, a real symmetric matrix $Q$ with entries in
$[-4a^2,4a^2]$, and laws $R$ on $H$ and $S$ on $T$, each the balanced
law of its scores at $(f,Q)$, such that
\begin{equation}\label{eq:stationary}
 f-v=2\bigl(a^2\,\Ex_RD_sf+b^2\,\Ex_SD_tf\bigr),
\end{equation}
\begin{equation}\label{eq:matrix}
 Q=C+\tau\bigl(a^2\,\Ex_R(U_sQU_s^*-Q)+b^2\,\Ex_S(U_tQU_t^*-Q)\bigr).
\end{equation}
Under any balanced law, every inverse-pair average score exceeds the
mean score of its alphabet by at most $\eps$.
\end{lemma}
\begin{proof}
Rearranging \eqref{eq:stationary} and \eqref{eq:matrix} as averages
gives
\[
 f=\frac{v+2a^2\,\Ex_RU_sf+2b^2\,\Ex_SU_tf}{1+2a^2+2b^2},\qquad
 Q=\frac{C+\tau a^2\,\Ex_RU_sQU_s^*+\tau b^2\,\Ex_SU_tQU_t^*}
   {1+\tau(a^2+b^2)} .
\]
Each coordinate of the first right-hand side is an average of numbers
of modulus at most one, and each entry of the second is an average of
entries of $C$ and of orthogonal conjugates of $Q$. Since $f$ has
coordinates in $[-1,1]$, the entries of $C$ are bounded by
$a^2\,\Ex_R\norm{D_sf}_\infty^2\le4a^2$. We now regard the two
right-hand sides as a map of the pair $(f,Q)$. The laws $R$ and $S$
are taken to be the balanced laws of the scores of the current pair,
and the matrix coordinate is symmetrized. The balanced weights depend
continuously on the scores, so this is a continuous self-map of a
product of compact convex coordinate boxes. Indeed a permutation conjugates $Q$ by permuting its entries,
and the upper triangular entries parametrize the symmetric matrices
in the box. Section~\ref{sec:grid} gives a fixed pair. The maps used
here are even Lipschitz on the box, since the score denominators
are bounded away from zero and the sums used for normalization
are positive continuous functions on a compact set. Thus the grid
argument gives arbitrarily accurate simultaneous solutions by a
finite search. We use the exact limit in the identities below.

For the balancing property, write $w_\sigma=c\,(\eps/n+\max\bar
L-\bar L_\sigma)^{-1}$ with $c$ the normalizing constant. Some
$\sigma$ attains $\max\bar L$, so the sum of the reciprocals is at
least $n/\eps$ and $c\le\eps/n$. Hence
\[
 \max\bar L-\Ex_w\bar L
 =\sum_\sigma c\,\frac{\max\bar L-\bar L_\sigma}
 {\eps/n+\max\bar L-\bar L_\sigma}\le cn\le\eps,
\]
and every $\bar L_\sigma\le\max\bar L\le\Ex_w\bar L+\eps$, where the
mean of $\bar L$ equals the mean score.
\end{proof}

\subsection{Energy and scores}
We next record the consequences of the fixed point equations and of balancing that are used below.
\begin{lemma}\label{lem:energy}
At a fixed point as in Lemma~\textup{\ref{lem:fixed}}:
\begin{enumerate}
\item\label{en:young} for every vector $m$ and every $p>0$,
\[
 J\le\norm{m-v}^2+(p-1)E+p^{-1}E(m)+F(m);
\]
in particular $f$ minimizes $J$;
\item\label{en:matrix} $h=\norm Q_{\Hs}^2
+\tfrac\tau2\bigl(a^2\,\Ex_Re_s^2+b^2\,\Ex_Se_t^2\bigr)$; in
particular $0\le\norm Q_{\Hs}^2\le h$ and $\norm Q_{\Hs}\le E$;
\item\label{en:mean} $\Ex_RA_s+\Ex_SB_t\le E+F-h/8$;
\item\label{en:paid} if $J\le1$, then
$A_s\ge a^2(\norm{D_sf}^2/2+\tau e_s^2/16)$ for every $s\in H$;
\item\label{en:restrict} if $H'\subseteq H$ is a nonempty
inverse-closed subalphabet, the value $J'$ of a fixed point at the
same speeds and precision on the alphabets $(H',T)$ satisfies
$J'\le J+E+3\eps$ when $J\le1$; and if moreover
$a^2\langle D_sf,QD_sf\rangle\le d$ for every $s\in H'$, then
$J'\le J-h/8+2\eps+d/4$.
\end{enumerate}
\end{lemma}
\begin{proof}
The first part rests on a single identity, obtained by testing the
stationary equation against an arbitrary vector. For a symmetric law
and any vectors $x,w$ one has
$\Ex\langle x,D_\sigma w\rangle=\Ex\langle D_\sigma x,w\rangle$,
because $D_\sigma^*=D_{\sigma^{-1}}$. Since
$D_\sigma^*D_\sigma=-D_\sigma-D_\sigma^*$, it follows that
$\Ex\langle D_\sigma x,D_\sigma w\rangle
=-2\,\Ex\langle D_\sigma x,w\rangle$. Pairing \eqref{eq:stationary}
with a vector $w$ therefore yields
\[
 \langle f-v,w\rangle
 =-a^2\,\Ex_R\langle D_sf,D_sw\rangle-b^2\,\Ex_S\langle D_tf,D_tw\rangle .
\]
Taking $w=f-m$ and applying the Cauchy--Schwarz and Young
inequalities, with parameter $p$ on the active energy and parameter
$1$ on the fixed energy,
\[
 \tfrac12\norm{f-v}^2-\tfrac12\norm{m-v}^2+E+F
 \le\tfrac p2E+\tfrac1{2p}E(m)+\tfrac12F+\tfrac12F(m),
\]
which rearranges to \eqref{en:young}.

For \eqref{en:matrix}, pair \eqref{eq:matrix} with $Q$ in the
Hilbert--Schmidt inner product. Since conjugation by an orthogonal
matrix preserves the Hilbert--Schmidt norm,
$\langle U_\sigma QU_\sigma^*-Q,Q\rangle
=-\tfrac12\norm{U_\sigma QU_\sigma^*-Q}_{\Hs}^2=-\tfrac12e_\sigma^2$,
and the identity follows. The matrix $C$ is a mean of rank-one
positive matrices, so $\norm C_{\Hs}\le\operatorname{tr}C=E$, whence
$\norm Q_{\Hs}^2\le h=\langle C,Q\rangle\le E\norm Q_{\Hs}$.

For \eqref{en:mean}, the mean of the reward terms is
$a^2\,\Ex_R\langle D_sf,QD_sf\rangle=\langle C,Q\rangle=h$, and by
\eqref{en:matrix} the mean of the penalty terms is
$\tfrac18(h-\norm Q_{\Hs}^2)$. Hence the mean score sum is
$E+F-h/4+\tfrac18(h-\norm Q_{\Hs}^2)\le E+F-h/8$.

For \eqref{en:paid}, $\langle D_sf,QD_sf\rangle\le\norm
Q\norm{D_sf}^2\le E\norm{D_sf}^2\le\norm{D_sf}^2$.

For \eqref{en:restrict}, let $(f',Q',R',S')$ be a fixed point on
$(H',T)$. By \eqref{en:young} at $p=1$ for the new problem,
$J'\le J'(f)=\norm{f-v}^2+E'(f)+F'(f)$, where $E'$ and $F'$ use the
laws $R'$ and $S'$. Both are bounded pair by pair: dropping the
nonnegative penalty, for each $s\in H'$,
\[
 a^2\norm{D_sf}^2\le A_s+\tfrac14a^2\langle D_sf,QD_sf\rangle ,
\]
and the balancing property of $R$ gives, for every inverse pair in
$H'$, $\bar A_s\le\Ex_RA+\eps$. Under the hypothesis of the second
bound the reward is at most $d/4$, so $E'(f)\le\Ex_RA+\eps+d/4$, and similarly $F'(f)\le\Ex_SB+\eps$. The second bound now follows
from \eqref{en:mean}. Without that hypothesis the reward is at most
$\tfrac14E\,a^2\norm{D_sf}^2$, which by \eqref{en:paid} is at most
$\tfrac12EA_s$. Averaging first over inverse pairs and then
against $R'$ therefore gives
\[
 E'(f)\le (1+E/2)(\Ex_R A+\eps).
\]
Here $\Ex_R A\le E+F\le J\le1$ by \eqref{en:mean} and
$B_t\ge0$. Thus $E'(f)\le\Ex_R A+E/2+3\eps/2$.
Adding $F'(f)\le\Ex_S B+\eps$ and using \eqref{en:mean} once
more proves the first bound.
\end{proof}

\subsection{The small-covariance implication}\label{sec:signal}
We now fix the scales. Let $u\ge10000$ be an integer and $r=1/u$, and take
\[
 b=u^{1700}\le a,\qquad \tau=r^{500},\qquad
 \theta=u^{125},\qquad \lambda=r^6 .
\]
The maximum principle below ranges over the positions that a word can reach without moving $v$ far, and it needs a finite list of test vectors that describes all of them. Call a permutation $g$ \emph{reachable} if it is a product, possibly
empty, of permutations of letters of $H\cup T$ every prefix of which
moves $v$ by at most $1/3$. A \emph{net} is a finite set $\mathcal N$
of vectors of the closed unit ball with
$\log|\mathcal N|\le u^{100}$ such that every reachable $g$ admits
$w\in\mathcal N$ with $\norm{U_gv-w}\le r^{20}$.

\begin{proposition}[Small covariance]\label{prop:signal}
Let $(f,Q,R,S)$ be a fixed point as in Lemma~\textup{\ref{lem:fixed}}
at the scales above, and suppose that a net exists. Assume
\[
 J\le8r^{10},\qquad h\le r^{310},\qquad
 \norm{D_\sigma f}\le\tfrac1{10}\ (\sigma\in H\cup T),\qquad
 \norm{D_sf}\le\tfrac1{2\theta}\ (s\in H).
\]
Then $E\le r^{14}$.
\end{proposition}
\begin{proof}
We follow a pair $(g,z)$, in which $g$ is the position reached by a
word and $z$ accumulates the active increments met along the way, and
we apply a maximum principle to a function of this pair. At a
reachable position $g$ and a vector $z$, write $y_s=U_gD_sf$,
and let $\Delta$ denote the expected increment operator which moves
$(g,z)$ to $(gs,z+y_s)$ and to $(g,z-y_s)$ with weight $a^2R(s)$
each, and to $(gt,z)$ with weight $b^2S(t)$. Consider the drift
\[
 V(g,z)=\langle z,U_gf\rangle-\tfrac18\norm z^2-\lambda\norm{D_gf}^2 .
\]
Since $U_{gs}f=U_gf+y_s$ and $D_{gs}f=D_gf+y_s$, the increments of
the three terms are computed exactly, and the stationary equation
\eqref{eq:stationary} collects the linear parts into $U_g(f-v)$:
\begin{equation}\label{eq:drift}
 \Delta V=\tfrac34E+\tfrac12\langle z,U_g(f-v)\rangle
 -\lambda\bigl(E+F+\langle D_gf,U_g(f-v)\rangle\bigr).
\end{equation}

Next the envelope. The drift $V$ alone need not have a useful maximum, so we shall subtract from it a soft maximum $L$ over the net, whose own expected increment is small. For a net point $w$ put
$q_w=\langle w,U_gQU_g^*w\rangle$,
\[
 L_w(g,z)=\theta\langle z,w\rangle+4\theta^2\tau q_w,\qquad
 L(g,z)=\theta^{-1}\log\sum_{w\in\mathcal N}e^{L_w(g,z)} .
\]
The two summands of $L_w$ play complementary roles. The increments of
$\langle z,w\rangle$ at the paired moves $(gs,z+y_s)$ and $(g,z-y_s)$
cancel to first order, so this term contributes only the quadratic
remainder $3\theta^2a^2\,\Ex_R\langle w,y_s\rangle^2$ of the
exponential. The term in $q_w$ is there to absorb this remainder. By
the matrix equation \eqref{eq:matrix}, the linear part of the drift of
$4\theta^2\tau q_w$ is
$4\theta^2(q_w-a^2\,\Ex_R\langle w,y_s\rangle^2)$, and its negative
covariance term dominates the remainder. Three further facts control
what is left. All the increments of $L_w$ have modulus at most one by
the jump hypotheses. The fluctuation of $q_w$ under one permutation is
controlled by $e_\sigma$. Finally, the energy identity of
Lemma~\ref{lem:energy}\,\eqref{en:matrix} bounds the resulting term
$32\theta^4\tau^2(a^2\,\Ex_Re_s^2+b^2\,\Ex_Se_t^2)$ by
$64\theta^4\tau h$. The tangent bound for $\log$ then gives
\begin{equation}\label{eq:envelope}
 \Delta L\le4\theta r^{155}+64\theta^3\tau\le r^{20} .
\end{equation}

Now maximize $V-L$ over the reachable positions and the closed unit
ball in $z$. The maximum is attained, because the set of positions is
finite and the ball is compact. Comparing the value at $(g,z)$ with the value at $(1,0)$,
and using the net to replace $U_gv$ by a net point in $L$, gives
\begin{equation}\label{eq:peak}
 \langle z,U_g(f-v)\rangle\ge\tfrac18\norm z^2+r^6\norm{D_gf}^2
 -r^{20}\norm z-r^{20} .
\end{equation}
Since $\norm{f-v}\le3r^5$, the left side is at most $3r^5\norm z$,
and \eqref{eq:peak} forces first $\norm z\le\tfrac1{10}$ and then
$\norm{D_gf}\le9r^2\le\tfrac1{10}$. Every tested successor therefore
remains admissible, both in the ball and in reachability, so the
maximality gives $\Delta V\le\Delta L$ at the maximizer. By \eqref{eq:drift}, \eqref{eq:envelope} and
\eqref{eq:peak},
\begin{align*}
 \tfrac34E&\le\Delta L-\tfrac12\langle z,U_g(f-v)\rangle
 +\lambda\bigl(E+F+\langle D_gf,U_g(f-v)\rangle\bigr)\\
 &\le r^{20}+\bigl(r^{20}-\tfrac{r^6}2\norm{D_gf}^2\bigr)
 +\lambda\bigl(13r^{10}+\tfrac12\norm{D_gf}^2\bigr),
\end{align*}
where we used
$E+F+\langle D_gf,U_g(f-v)\rangle\le13r^{10}+\tfrac12\norm{D_gf}^2$,
by $E+F\le J\le8r^{10}$ and the Cauchy--Schwarz inequality. The two
terms in $\norm{D_gf}^2$ cancel, and $E\le\tfrac43(2r^{20}+13r^{16})
\le r^{14}$.
\end{proof}

\section{The uniform mixed-word theorem}\label{sec:mixed}
We now pass from individual letters to words. At each doubling
of the speed we restrict the alphabet, keeping track of the total
loss in its size. Throughout
this section $X$ is a nonempty finite index set of permutations of
$\Omega$ and $T$ is an alphabet with $1\in T=T^{-1}$. The active letters will be the ratios $x^{-1}y$ of elements of $X$. Since these must remain controlled after conjugation by the slow letters, we build the conjugation into the alphabet itself. The
\emph{conjugated ratio alphabet} is
\[
 H(X)=\{\,t^{-1}x^{-1}yt:\ x,y\in X,\ t\in T\,\},
\]
understood as an index set of triples, with the involution
interchanging $x$ and $y$; it contains an identity index and is
carried to permutations by composition. The map from indices to
permutations is fixed throughout each application; it need not be
injective or multiplicative.

\begin{theorem}[Uniform two-speed theorem]\label{thm:mixed}
Let $u\ge10000$ be an integer, and let $v$ be a unit vector which admits a net, in
the sense of Section~\textup{\ref{sec:signal}}, for the alphabets
$(H(X),T)$. Assume
\[
 \norm{D_\sigma v}\le u^{-1710}\qquad(\sigma\in H(X)\cup T).
\]
Then there are a subset $Y\subseteq X$ with
$|X|\le2^{u^{1650}}|Y|$ and a vector $f$ with
$\norm{f-v}\le3u^{-5}$ such that
\[
 u^{1700}2^u\,\norm{D_sf}\le1\quad(s\in H(Y)),\qquad
 u^{1700}\,\norm{D_tf}\le1\quad(t\in T).
\]
Consequently, every prefix of every word with at most $2^u$ letters
from $H(Y)$ and at most $u^{100}$ letters from $T$ moves $v$ by at
most $1/3$.
\end{theorem}

The final assertion follows from the displayed bounds by the exact
telescoping $U_{\sigma_1\cdots\sigma_m}f-f
=\sum_jU_{\sigma_1\cdots\sigma_{j-1}}D_{\sigma_j}f$, which gives
$\norm{U_gf-f}\le2u^{-1600}$ for every such prefix $g$, whence
$\norm{U_gv-v}\le2\norm{f-v}+2u^{-1600}\le1/3$.

\subsection{Rotation and conjugation}
When the pairing $h$ is large, Proposition~\ref{prop:signal} does not apply, and we must instead pass to a subset of $X$ on whose ratios the reward read from $Q$ is small. The colouring below achieves this at a single speed.

Write $r=1/u$, $b=u^{1700}$ and $a=b2^i$ for some $0\le i\le u$, and
let $(f,Q,R,S)$ be a balanced fixed point on $(H(X),T)$ at precision
$\eps=r^{315}$ with $J\le8r^{10}$. Average the lower bound in
Lemma~\ref{lem:energy}\,\eqref{en:paid} over each inverse pair.
The displacement and commutator norms agree for a permutation and
its inverse by orthogonality, even though the rewards can differ.
The pair averages of the scores are bounded above by $J+\eps$
by balancing, nonnegativity and \eqref{en:mean}. Thus
\begin{equation}\label{eq:letters}
 a\norm{D_sf}\le1,\quad \tau a^2e_s^2\le32\quad(s\in H(X)),\qquad
 b\norm{D_tf}\le1,\quad \tau b^2e_t^2\le32\quad(t\in T).
\end{equation}

\begin{lemma}[Rotation]\label{lem:rotation}
Put $D=u^{325}$ and $W=u^{1230}$. In the situation above there is a
colouring of $X$ with at most $2^{u^{1320}}$ colours such that
whenever $x,y\in X$ have the same colour, $t\in T$, and
$g=t^{-1}(x^{-1}y)t\in H(X)$,
\[
 a^2\langle D_gf,QD_gf\rangle\le4/D .
\]
\end{lemma}
\begin{proof}
Since $\norm Q_{\Hs}\le E\le1$, Lemma~\ref{lem:gap} provides a
spectral projection $\Pi$ of rank at most $D^2$ with
$\norm{Q(1-\Pi)}\le2/D$, and by \eqref{eq:letters} together with
$\tau=r^{500}$,
\[
 \norm{[U_s,\Pi]}\le4D^3e_s\le W/a\quad(s\in H(X)),\qquad
 \norm{[U_t,\Pi]}\le W/b\quad(t\in T).
\]
Choose an anchor $x_0\in X$ and colour $x\in X$ by the compression of
$U_{x_0^{-1}x}$ to the span of $f$ and the range of $\Pi$, a space of
dimension at most $l=u^{651}$, with each matrix entry binned on a
grid of spacing $1/(ml)$, where $m=au^{330}$. This gives at most
$(2ml+1)^{l^2}\le2^{u^{1320}}$ colours.

Let $x,y$ have the same colour and put $s=x^{-1}y$,
$\delta=u^{-330}/a$ and $e=W/a$. The indices $x_0^{-1}x$,
$x_0^{-1}y$ and $s$ all lie in $H(X)$, so all three carry the
commutator bound $e$, and the binning makes the two compressions
differ by at most $\delta$ in operator norm. Splitting by $\Pi$,
one finds $\norm{D_sw}\le(\delta+2e)\norm w$ for $w$ in the range of
$\Pi$, and $\norm{\Pi D_sw}\le(\delta+3e)\norm w$ for arbitrary $w$.
For the conjugate $g=t^{-1}st$ we use the identity
$U_tD_gf=D_sf+D_sD_tf$ and commute $\Pi$ past $U_t$, obtaining
\[
 \norm{\Pi D_gf}\le\delta\norm f+e\norm{D_sf}
 +(\delta+3e)\norm{D_tf}+(W/b)\norm{D_gf},
\]
whence $a\norm{\Pi D_gf}\le3u^{-330}+5W/b\le1/D$. Since $\Pi$
commutes with $Q$ and $a\norm{D_gf}\le1$,
\[
 a^2\langle D_gf,QD_gf\rangle
 \le\bigl(a\norm{\Pi D_gf}\bigr)^2
 +\frac2D\bigl(a\norm{D_gf}\bigr)^2\le\frac1{D^2}+\frac2D\le\frac4D .
\]
Exchanging $x$ and $y$ gives the same bound for the inverse letter.
\end{proof}

\subsection{Iteration}
\begin{proof}[Proof of Theorem~\textup{\ref{thm:mixed}}]
We must double the active speed $u$ times. The difficulty is that
the averaging laws change whenever we pass to a smaller set, even
if the speeds stay the same. We therefore carry from one speed to
the next a bound that can be tested against \emph{any} laws.

Put $a_i=b2^i$ and $c_i=r^{10}+ir^{11}$ for $0\le i\le u$.
We construct nested nonempty sets $X_i\subseteq X$ and vectors
$m_i$ satisfying
\begin{equation}\label{eq:trial}
 \norm{m_i-v}^2+a_i^2\norm{D_sm_i}^2+b^2\norm{D_tm_i}^2
 \le c_i\qquad(s\in H(X_i),\ t\in T).
\end{equation}
At $i=0$ take $X_0=X$ and $m_0=v$. The left side is at most
$2u^{3400}u^{-3420}=2r^{20}\le c_0$.

Suppose $i<u$. Set $a=2a_i$ and take a balanced fixed point at the
new speeds $(a,b)$ on $H(X_i),T$ with $\eps=r^{315}$.
Testing Lemma~\ref{lem:energy}\,\eqref{en:young} with $p=1$ and
$m=m_i$, and averaging \eqref{eq:trial} against the new laws, gives
\[
                         J\le4c_i\le8r^{10}.
\]
This first estimate is deliberately coarse. It lets us use
\eqref{eq:letters} and Lemma~\ref{lem:rotation} at the new speed
before we know that its active energy is small.

As long as $h>r^{310}$, apply Lemma~\ref{lem:rotation} to the
current set and retain a largest colour class. On its ratio
alphabet the reward bound in Lemma~\ref{lem:energy}\,\eqref{en:restrict}
holds with $d=4/D$. A fresh balanced fixed point at the same
speeds therefore satisfies
\[
 J'\le J-h/8+2\eps+1/D\le J-r^{312},
\]
since $2\eps+1/D+r^{312}\le r^{310}/8$. Restricting the alphabet
can only reduce the set of reachable positions, so the original
net still works. Each restriction costs at most $u^{1320}$ bits.
As $J$ starts below one and remains nonnegative, there are at most
$u^{312}$ restrictions.

Call the remaining set $X_{i+1}$ and write $f,E,F,J$ for the
quantities at the \emph{last} fixed point. We have $h\le r^{310}$,
and \eqref{eq:letters} supplies the jump bounds since
$1/a\le1/b\le1/(2\theta)$. Thus Proposition~\ref{prop:signal}
gives $E\le r^{14}$. Now test \eqref{en:young} again with $m_i$,
this time with $p=4$. The factor $1/4$ restores the old squared
speed, and \eqref{eq:trial} still holds on the remaining letters.
Consequently
\[
                         J\le c_i+3E .
\]

To recover the pointwise assertion, fix $s\in H(X_{i+1})$ and
$t\in T$. For each of $s,s^{-1}$ the reward subtracted in the
score is at most $E A_s/2$ with the corresponding index, by
\eqref{en:matrix} and \eqref{en:paid}. The two displacements have
the same norm. Averaging the two inequalities gives
$a^2\norm{D_sf}^2\le(1+E/2)\bar A_s$, and similarly
$b^2\norm{D_tf}^2\le\bar B_t$. By balancing and \eqref{en:mean},
$\bar A_s+\bar B_t\le E+F+2\eps$, with both terms nonnegative
and $\bar A_s\le J+\eps\le1$. Hence
\[
 \norm{f-v}^2+a^2\norm{D_sf}^2+b^2\norm{D_tf}^2
 \le J+2\eps+E/2
 \le c_i+4r^{14}+2r^{315}\le c_{i+1}.
\]
This proves \eqref{eq:trial} with $m_{i+1}=f$.

Finally $c_u=2r^{10}\le1$. Taking $Y=X_u$ and $f=m_u$ in
\eqref{eq:trial} gives all three required norm estimates.
The total loss is at most $u\cdot u^{312}\cdot u^{1320}\le u^{1650}$
bits.
\end{proof}

\section{Sampling the vector and the net}\label{sec:sampling}
To apply Theorem~\ref{thm:mixed} we need both a nearly invariant
unit vector and a net. We construct both by sampling rows of the
same averaging table. The notation of this section is local to the
sampling problem. In particular $J$ denotes a population and $F$
its mean. Let
$J$ be a nonempty finite population of functions $f_j$ from $\Omega$
to $[0,1]$, each carrying a distinct \emph{label} in $\Omega$, and
let $F$ be the pointwise mean of the population. For the families of
permutations used below, the following compatibility suffices: if
the label of $j$ transported by $p$ equals the label of $j'$
transported by $q$, then $U_pf_j=U_qf_{j'}$ on all of $\Omega$.

Choose integers $B\ge2$ and $1\le y\le2^B$ with $|\Omega|\le2^B|J|$, and use
tuples of $n=16By^2$ independent uniform samples from $J$. Call a
tuple \emph{good} if its empirical mean differs from $F$ by more
than $1/y$ at no more than $|J|/y^2$ coordinates.

\begin{lemma}\label{lem:tuples}
At least half of all tuples are good.
\end{lemma}
\begin{proof}
Fix a coordinate $z\in\Omega$. The $n$ sampled values at $z$ are
independent variables in $[0,1]$ with mean $F(z)$. Each centred value
lies in $[-1,1]$, and its moment generating function is at
most $\exp(t^2)$ for $|t|\le1$. By independence the centred sum has
moment generating function at most $\exp(nt^2)$. Applying the Markov
inequality to the exponential with $t=\pm1/(2y)$ shows that the
empirical mean differs from $F(z)$ by more than $1/y$ with
probability at most $2\exp(-n/(4y^2))=2e^{-4B}$. Summing over the
coordinates, the expected number of exceptional
coordinates is at most $2|\Omega|e^{-4B}\le2^{B+1}|J|2^{-4B}\le
|J|/(2y^2)$, since $2y^2\le2^{2B+1}\le2^{3B-1}$. A second application of the
Markov inequality shows that a uniformly random tuple has more than
$|J|/y^2$ exceptional coordinates with probability at most $1/2$.
\end{proof}

The useful samples are those for which agreement on the sampled
labels controls the error on the whole population. We first bound
the number of exceptional points and then use the number of possible label
tuples to find a large class.

\begin{lemma}\label{lem:fibres}
Let $b=Bn+1$, and let $\mathcal P$ be a family of permutations
compatible with the labels. Say that $p,q\in\mathcal P$
\emph{collide} if some good tuple transported by $p$ has the same
label tuple as some good tuple transported by $q$. A collision
implies
\[
 |F(p^{-1}qz)-F(z)|\le2/y
 \quad\text{outside at most $2|J|/y^2$ points $z$,}
\]
and such errors add under composition, the exceptional sets pulling
back by the permutations. Moreover:
\begin{enumerate}
\item some label tuple is reached by good tuples of a subfamily of
size at least $2^{-b}|\mathcal P|$, and all pairs of that subfamily
collide;
\item there is a subfamily of at most $2^b$ \emph{centres} such that
every member of $\mathcal P$ collides with some centre.
\end{enumerate}
\end{lemma}
\begin{proof}
Suppose that a good tuple transported by $p$ and a good tuple
transported by $q$ have the same label tuple, and let $G$ and $G'$
be their empirical means. Compatibility matches the transported rows
one by one, so $U_pG=U_qG'$. Each of $G$ and $G'$ differs from $F$
by at most $1/y$ off at most $|J|/y^2$ points, and a permutation
moves such an exceptional set without changing its size. Comparing
$F$ first with $G$ and then with the corresponding transport of
$G'$, we find that $F$ and $U_{p^{-1}q}F$ differ by
at most $2/y$ off at most $2|J|/y^2$ points. The statement about
composition follows from the triangle inequality in the same way,
the exceptional set of each factor being carried along by a
permutation.

For fixed $p$ the map from tuples to transported label tuples is
injective, and the label tuples lie in $\Omega^n$, of size at most
$(2^B|J|)^n\le2^{b-1}|J|^n$. By Lemma~\ref{lem:tuples} the number
of good tuples is at least $|J|^n/2$, so the sets $G_p$ of label
tuples reached by good tuples under $p$ satisfy
$|\Omega^n|\le2^b|G_p|$, and all have equal size. Now count the pairs $(p,\tau)$ with $p\in\mathcal P$ and
$\tau\in G_p$. There are at least $2^{-b}|\mathcal P||\Omega^n|$ of
them, so some label tuple $\tau$ lies in $G_p$ for at least
$2^{-b}|\mathcal P|$ members $p$. Any two of these members collide
through $\tau$, which is
(1). For (2), take a maximal subfamily whose sets $G_p$ are pairwise
disjoint. Each of these sets occupies a proportion at least $2^{-b}$
of $\Omega^n$, so the subfamily has at most $2^b$ members. If
$p\in\mathcal P$ lies outside the subfamily, maximality says that
$G_p$ meets $G_c$ for some centre $c$, and a common label tuple is a
collision of $p$ with $c$.
\end{proof}

Near invariance of $F$ at most points does not yet give a unit vector with small displacement, because the norm of $F$ must first be compared with the size of its support. We therefore cut $F$ at a level where the superlevel sets at most double.

\begin{lemma}[Level ramp]\label{lem:ramp}
Suppose $F=1$ on the $|J|$ labels. Then some integer $0\le i<B$ has
$|\{BF\ge i\}|\le2|\{BF\ge i+1\}|$. Set $w=\min(1,\max(0,BF-i))$ and
$v=w/\norm w$. Then $\norm w^2\ge|J|$ and
$|\supp w|\le2\norm w^2$, and whenever $p,q$ collide,
\[
 \norm{U_{p^{-1}q}v-v}^2\le\frac2{y^2}+4\Bigl(\frac{2B}y\Bigr)^2 .
\]
\end{lemma}
\begin{proof}
The set $\{BF\ge0\}$ is all of $\Omega$, of size at most
$2^B|J|\le2^B|\{BF\ge B\}|$, so the $B$ successive ratios cannot all
exceed $2$. Fix such an $i$. Since $i+1\le B$ and $BF=B$ on the labels, the ramp
$w$ equals $1$ on the labels, which gives $\norm w^2\ge|J|$. It also
equals $1$ on $\{BF\ge i+1\}$ and is supported
in $\{BF>i\}$, so the choice of $i$ gives
$\norm w^2\ge|\{BF\ge i+1\}|\ge|\supp w|/2$.
Now let $p,q$ collide, so that $|U_{p^{-1}q}F-F|\le2/y$ off at most
$2|J|/y^2$ points. At an exceptional point the difference
$U_{p^{-1}q}w-w$ is at most $1$ in absolute value, because $w$ takes
values in $[0,1]$. At every other point it is at most $2B/y$,
because $w$ is a $B$-Lipschitz function of $F$. Finally the
difference vanishes outside the union of $\supp w$ and one
transported copy of it, a set of at most $2|\supp w|\le4\norm w^2$
points. Therefore
\[
 \norm{U_{p^{-1}q}w-w}^2\le\frac{2|J|}{y^2}
 +4\norm w^2\Bigl(\frac{2B}y\Bigr)^2,
\]
and dividing by $\norm w^2\ge|J|$ gives the claim.
\end{proof}

The three applications and their parameters are collected in
Table~\ref{tab:sampling}. The last two rows
use the same normalized vector.

\begin{table}[ht]
\caption{The three applications of the sampling lemmas.}
\label{tab:sampling}
\centering\small
\renewcommand{\arraystretch}{1.15}
\begin{tabular}{@{}lllll@{}}
\toprule
Use & $B$ & $y$ & Bit bound $b$ & Error\\
\midrule
Six products, unnormalized & $u^2$ & $100$ & $u^7$ &
 $1/50$ per factor outside $|J|/5000$ points\\
Orbit net & $u^8$ & $u^{30}$ & $u^{100}$ & $u^{-20}$ in length\\
Initial subset & $u^8$ & $u^{1720}$ & $u^{3500}$ &
 $u^{-1710}$ in length\\
\bottomrule
\end{tabular}
\end{table}

\section{Long roots in the fourth power}\label{sec:roots}
In this section we prove Theorem~\ref{thm:roots}. Let $A$ be a
$K$-approximate group in a $200$-local group, let $N\ge1$, and let
$u=\max(2^{32},\lceil\log_2k\rceil,\lceil\log_2N\rceil)$, so that
$k,N\le2^u$.

\subsection{Realizing the translations}
Let $\Omega=A^{72}$ and let $o\in\Omega$ denote the identity. By
Lemma~\ref{lem:blocks}, $|\Omega|\le k^{71}|A|\le2^{u^2}|A|$. For
$x\in A$ the map $z\mapsto xz$ is injective on $A^{60}$, and we fix
once and for all a permutation $\sigma_x$ of $\Omega$ agreeing with
it there. A permutation word is useful to us only while it still acts as left multiplication by a group element near the identity, and we record how far this holds. Write $[p]=p(o)$, and say that a permutation $p$ has
\emph{bounds} $(m,r)$ if $[p]\in A^m$ and $p(z)=[p]z$ for all
$z\in A^r$. Bounds compose and invert with an explicit loss of radius. If $q$
has bounds $(m',r)$ and $p$ acts as left multiplication by $[p]$ on
$A^{r+m'}$, then $pq$ acts as left multiplication by $[p][q]$ on
$A^r$. In the same way, if $p$ has bounds $(m,r)$ then $p^{-1}$ acts
as left multiplication by $[p]^{-1}$ on $A^{r-m}$. For instance
$\sigma_x^{-1}\sigma_y$ has bounds $(2,58)$. No injectivity on the
set of all permutation words is assumed. We count only
distinct images at $o$.

For a family of permutations $P_j$ with distinct images of $o$, take
as labels the points $P_j(o)$ and as rows
\[
 f_j=U_{P_j}\one_{\{(P_k^{-1}P_l)(o)\,:\,k,l\in J\}} .
\]
The population mean is $1$ on every label, and its support is
contained in the images of the words $P_jP_k^{-1}P_l$. When $P_j$,
$p$ and $q$ all have bounds $(4,16)$, the compositions $pP_j$ and
$qP_k$ have bounds $(8,8)$ and the indicator before transport is
supported in $A^8$. Equal transported labels say that $pP_j$
and $qP_k$ have the same value at $o$. Hence they coincide on
$A^8$, and in particular send the support of the indicator to
the same set. The transported rows are the indicators of this
common image, as required in
Section~\ref{sec:sampling}.

\subsection{The initial vector and subset}
First apply the sampling lemmas to the family $P_j=\sigma_j$,
$j\in A$, whose mean is supported in $A^3$, with the parameters of
the first line of Table~\ref{tab:sampling}. By
Lemma~\ref{lem:fibres}\,(1) there is a subset $A_1\subseteq A$ with
$|A|\le2^{u^7}|A_1|$ all of whose pairs collide. Let $S$ be the set
of permutation ratios $\sigma_x^{-1}\sigma_y$ with $x,y\in A_1$.
Each $p\in S^6$ is a product of six ratios with bounds $(2,58)$, and
composing them gives $p$ the bounds $(12,46)$. Each of the six
ratios comes from a collision, so by Lemma~\ref{lem:fibres} the
six collision errors total at most $6/50$ outside at most
$6|A|/5000$ points. There are $|A|$ labels, so some label $x\in A$
is not exceptional. Since $F(x)=1$, the value of $F$ at $p(x)$ is at
least $1-6/50$ and in particular positive, so that $p(x)\in A^3$.
Because $x\in A\subseteq A^{46}$ we also have $p(x)=[p]x$, and local
right division gives
\begin{equation}\label{eq:sixproducts}
 [p]\in A^4\qquad(p\in S^6).
\end{equation}

Now sample again, taking one representative permutation for each
distinct image of $S$ at $o$; fixing one endpoint of the ratio shows
that there are at least $|A_1|\ge|A|/2^{u^7}$ such labels, so the
last two lines of Table~\ref{tab:sampling} apply with $B=u^8$. The
level ramp of Lemma~\ref{lem:ramp} gives one normalized vector $v$,
supported on images of $S^3$. By \eqref{eq:sixproducts} and
$S^3(S^3)^{-1}\subseteq S^6$, for any two support points $x,y$ of
$v$ there is $z\in A^4$ with $zx=y$; we call this the
\emph{difference condition}. The second line, applied with
Lemma~\ref{lem:fibres}\,(2) to the family of all permutations with
bounds $(4,16)$, yields a net of at most $2^{u^{100}}$ centres with
error $u^{-20}$ in length. For the third line keep this same
population of rows but apply Lemma~\ref{lem:fibres}\,(1) to the
permutations $\sigma_x$ indexed by $x\in A$. They have bounds
$(4,16)$ and are distinct at $o$. This gives $X_1\subseteq A$ with
$|A|\le2^{u^{3500}}|X_1|$ such that
$\norm{D_{\sigma_x^{-1}\sigma_y}v}\le u^{-1710}$ for all
$x,y\in X_1$.

\subsection{The prefix induction}
Before invoking Theorem~\ref{thm:mixed}, we must show that the
net just constructed covers every reachable position. Here we
use only the displacement condition in the definition of
reachability, without any restriction on the length of the word.

\begin{lemma}\label{lem:prefix}
Every reachable product of ratios of elements of $X_1$ has
bounds $(4,46)$.
\end{lemma}
\begin{proof}
We track the inverse of the current prefix $g$, maintaining bounds
$(4,50)$. This holds for the empty word. If $s$ is the next ratio,
$s^{-1}$ has bounds $(2,58)$, hence also $(12,54)$.
Thus $(gs)^{-1}=s^{-1}g^{-1}$ has bounds $(16,50)$.
By reachability $gs$ moves $v$ by at most $1/3$, as does its inverse.
The two unit vectors $U_{(gs)^{-1}}v$ and $v$ cannot be orthogonal.
Consequently $(gs)^{-1}$ carries some support point $x$ of $v$
to another support point $y$. Both belong to $A^4$ by
\eqref{eq:sixproducts}. The difference condition supplies $z\in A^4$
with $zx=y$. Cancelling $x$ gives $[(gs)^{-1}]=z$, restoring
the bounds $(4,50)$. Inverting once at the end gives $(4,46)$.
\end{proof}

In particular every reachable position has bounds $(4,16)$.
Theorem~\ref{thm:mixed} now applies with index set $X_1$ and
$T=\{1\}$. It gives $X\subseteq X_1$ with
$|X_1|\le2^{u^{1650}}|X|$ such that every prefix of every word of
at most $2^u$ ratios of elements of $X$ moves $v$ by at most $1/3$.
All these prefixes are therefore reachable.

\begin{proof}[Proof of Theorem~\textup{\ref{thm:roots}}]
Combining the two density losses, $|A|\le2^{u^{3500}+u^{1650}}|X|
\le2^{u^{3501}}|X|$, where we now regard $X$ as a subset of $A$. All
differences $x^{-1}y$ with $x,y\in X$ exist and equal the values
$[\sigma_x^{-1}\sigma_y]$, and $B=X^{-1}X$ is symmetric with
$|X|\le|B|$, the differences from one fixed endpoint being distinct.
For $n\le N\le2^u$, Lemma~\ref{lem:prefix} places the value of every
prefix of every word of length $n$ in $B$ in $A^4$, acting by its
value on $A^{46}$. It remains to check that these products do not depend on the
placement of parentheses, which is not automatic in a local group. Choose a permutation ratio for each letter, and
associate to every interval the image of $o$ under the corresponding
permutation word. If an interval splits into two nonempty pieces
with permutation products $p$ and $q$, then $[q]\in A^4\subseteq
A^{46}$. Hence $[pq]=p([q])=[p][q]$, with the product on the right
defined. Induction on the interval length now shows that every split
gives the same value, independently of the choices made for the
letters. Thus $B^n$ is defined and contained
in $A^4$ for all $n\le N$.

For the global statement, a global group is in particular
$200$-local, and the argument uses the covering hypothesis only
through the window estimate of Lemma~\ref{lem:blocks}, which holds
verbatim for covering sets with arbitrary centres in $A^3$.
\end{proof}

\section{Dense differences and the regular chart}\label{sec:dense}
In this section we pass from the long root to a vector chart on a quotient of a window inside $A^4$. We fix a $K$-approximate group $A$ in a $200$-local group. As
before, $u=\max(2^{32},\lceil\log_2k\rceil)$, so that $k\le2^u$.
In this section we set
\[
 B=u^{3502},\quad k'=2^B,\quad L=u^{3503},\quad
 U=u^{7006},\quad \Delta=4U^{3420},
\]
and we use the elementary inequalities
\begin{equation}\label{eq:secondscales}
 2(1+3BL\Delta)\le u^{30\,000\,000}\le2^u,\qquad
 800(B+1)\le L,\qquad (k'^{2500}+1)^{B+1}\le2^U .
\end{equation}

\subsection{A second application of the mixed-word theorem}
We begin by producing a long root. Apply Theorem~\ref{thm:roots} with $N=u^{30\,000\,000}$, which is
permissible by \eqref{eq:secondscales}, and let $X\subseteq A$ be the
resulting set, realized as in Section~\ref{sec:roots} by
permutations of $\Omega=A^{72}$. Write $S$ for the set of
permutation ratios of $X$, which is a symmetric set containing the identity.
Then $|\Omega|\le2^{u^2+u^{3501}}|X|\le2^B|So|$, where
$So=\{p(o):p\in S\}$.

The second application needs a reference vector that is nearly invariant under all of $S^{3L}$, and not merely under single ratios. We find it as the indicator of an orbit at which the growth stalls. Write $O_t=S^{1+3Lt}o$ for $0\le t\le B\Delta$; these sets increase
with $t$, all the powers involved being controlled by the long root.
Divide the range of $t$ into $B$ consecutive blocks of $\Delta$ steps.
Since $|O_{B\Delta}|\le|\Omega|\le2^B|O_0|$, the growth factors of the blocks
multiply to at most $2^B$, so across some block the size at most doubles.
The $\Delta$ increments inside that block then sum to at most the size of
its first set, so one of them is at most a $1/\Delta$ fraction of that
size. Hence some $t$ in the block has $\Delta(|O_{t+1}|-|O_t|)\le2|O_t|$. Fix this $t$ and
let $v$ be the normalized indicator of $O_t$. For $p\in S^{3L}$,
both $p$ and $p^{-1}$ carry $O_t$ into $O_{t+1}$, so
\[
 \norm{U_pv-v}^2\le\frac{2\,|O_{t+1}\setminus O_t|}{|O_t|}
 \le\frac4\Delta=U^{-3420}.
\]
We check the net condition before making the second application.
The fixed letters are $S^L$ and the active letters are the ratios
from $X$ conjugated by $S^L$. Each letter and its inverse belong
to $S^{3L}$ and so satisfy the displacement bound just proved.
By the first prefix induction every product of at most $2^u$
letters of $S$ has bounds $(4,46)$. In particular each member
of $S^{3L}$ has bounds $(4,50)$ as well. Indeed it is a product
of at most $3L$ single ratios, each acting on $A^{58}$,
and each suffix carries $A^{50}$ into $A^{54}$ by induction
from the right, since its value belongs to $A^4$.

\begin{lemma}\label{lem:secondprefix}
Every reachable product in these two alphabets has bounds $(4,42)$.
\end{lemma}
\begin{proof}
Maintain bounds $(4,46)$ for the inverse prefix $g^{-1}$,
starting at the identity. On appending a letter $s$, the product
$s^{-1}g^{-1}$ has bounds $(8,46)$ since $46+4=50$.
Reachability implies that $U_{s^{-1}g^{-1}}v$ and $v$ are
nonorthogonal. Thus $s^{-1}g^{-1}$ takes some $x\in O_t$ to
$y\in O_t$. Both lie in $A^4$, and $yx^{-1}\in A^4$ by the
long root bound, since the two orbit words together use at most
$2(1+3Lt)\le2^u$ ratios. Cancellation identifies $[s^{-1}g^{-1}]$
with $yx^{-1}$, restoring the inverse bounds. Invert once to finish.
\end{proof}

Choose a maximal disjoint family of translates $qSo$ with $q$
reachable. There are at most $2^B$ of them. For any reachable $p$
we have $pso=qs'o$ for some selected $q$ and $s,s'\in S$.
Both $ps$ and $qs'$ act by their common value on $A^{38}$,
which contains $O_t$. Thus $U_{ps}v=U_{qs'}v$ and
$\norm{U_pv-U_qv}\le2U^{-1710}\le U^{-20}$. Since
$B\log 2\le U^{100}$, this is the required net.

Applying the theorem at $U$ gives
$Y\subseteq X$ at a further cost of $U^{1650}$ bits. Write $T$ for
the set of permutation ratios of $Y$ and
\[
 V_i=\{\,xtx^{-1}:\ x\in S^i,\ t\in T\,\} .
\]
Then
\begin{equation}\label{eq:secondroot}
 |\Omega|\le2^{B+U^{1650}}|To|,\qquad
 V_L^{\,2^U}S^Lo\subseteq A^4,
\end{equation}
and each word in the last product has bounds $(4,38)$.
Indeed it uses at most $2^U$ active letters and one fixed letter,
so it is reachable by Theorem~\ref{thm:mixed}. The density bound
uses $|To|\ge|Y|$ by fixing one endpoint of the ratios.

\subsection{Compression in the orbit}
Put $R=200$ and consider the orbits $V_{4Rd}^{\,n_d}S^Ro$ with
$n_d=(k'^{2500}+1)^d$ for $0\le d\le B+1$. The last two inequalities of
\eqref{eq:secondscales} bound the conjugation index $4Rd$ by $L$ and the
exponent $n_d$ by $2^U$, so all these products are within the range of
\eqref{eq:secondroot}. The orbits increase with $d$ and their sizes lie between $|So|$ and
$|\Omega|$, which differ by a factor of at most $2^B$. There are $B+1$
steps, so some $d<B+1$ gives growth strictly less than two to
the next value. Fix this $d$ and put $i=4Rd$, $n=n_d$ and
$l=nk'^{2500}$.

The point of this choice is that every sufficiently short product of
conjugated ratios can be rewritten, at the origin, in terms of the
smaller orbit. Let $a\in V_{i+4R}^{\,l}$. Since $l+n=n_{d+1}$, left multiplication by $a$ carries the
smaller orbit into the next one. The translate has the same size as the
smaller orbit, and both lie in a set of less than twice that size, so
they must meet. Thus $ayo=zo$ with $y,z$ products
in $V_i^{\,n}S^R$. The permutations $a,y,z$ all have bounds $(4,38)$ by
\eqref{eq:secondroot}. Thus $[a][y]=[z]$, so $[a]=[z][y]^{-1}$
by cancellation. In particular $axo=zy^{-1}xo$ for $x\in S^R$,
since $[x]\in A^4$ and $y^{-1}$ has bounds $(4,34)$.
The representative
$w=zy^{-1}x$ belongs to $V_i^{\,n}S^{2R}V_i^{\,n}S^R$, and
compressed conjugation gives
\[
 w^{-1}g^mw\in V_{i+3R}^{\,4n+m}\qquad(g\in T,\ m\ge0),
\]
these conjugates being evaluated at the origin after one further
right multiplication. The exponent $4n+m$ counts the $m$ conjugates of
$g$ together with $2n$ factors from each of the two blocks $V_i^{\,n}$
in $w$, and the index $i+3R$ absorbs the three blocks $S^R$. Indeed, moving
the three blocks of $S$ past the $V$ factors changes each conjugating
word by at most $3R$ letters of $S$, and the terminal $S$ blocks
cancel. Composing $z,y^{-1},x$ from the right gives radius at least
$\min(38-8,34-4,38)=30$ for $w$, with $[w]=[ax]\in A^4$.
In particular $w$ acts by its value on $A^{22}$ and $w^{-1}$
on $A^{18}$.

\subsection{The slab and its boundary}
We now seek a set $\mathcal D$ to play the role of $A$ in the spectral construction, with $\mathcal D^{200}$ not much larger than $\mathcal D$ and with a boundary that is negligible under the powers of the test ratios. The candidates are nested orbits, padded on both sides by conjugated ratios. Take $c=4n+k'^{1200}$ and, for $0\le a\le k'^{1201}$, the symmetric
slab orbit
\[
 \mathcal D_a=\bigl(V_{i+3R}^{\,(a+1)c}\,S\,V_{i+3R}^{\,(a+1)c}\bigr)o .
\]
Write $h=(a+1)c$. Moving all $S$ letters to the right
puts any product of $b\le200$ slab words in
$V_{i+3R+b}^{\,2bh} S^b$. Here $i+3R+b\le i+4R\le L$
and $2bh\le400h\le l$. Thus every interval acts on $A^{38}$
by its value in $A^4$ by \eqref{eq:secondroot}. Evaluating each
split at $o$ proves that these are the ambient products. Reversing
and inverting the slab words gives symmetry. Thus
$\mathcal D_a^{200}\subseteq A^4$, and, since
$So\subseteq\mathcal D_a$,
\[
 |\mathcal D_a^{200}|\le|\Omega|\le2^B|So|\le k'|\mathcal D_a| .
\]
The sets $\mathcal D_a$ increase with $a$, and by the last display their
sizes vary by a factor of at most $k'$ in total. If each of the
$k'^{1201}$ consecutive steps increased the size by a factor exceeding
$1+k'^{-1200}$, the total factor would exceed $2^{k'}$, which is larger
than $k'$. Telescoping the sizes over $0\le a\le k'^{1201}$ therefore gives one pair
$\mathcal D=\mathcal D_a$, $\mathcal Z=\mathcal D_{a+1}$ with
\begin{equation}\label{eq:boundary}
 k'^{1200}\,|\mathcal Z\setminus\mathcal D|\le|\mathcal D| .
\end{equation}
For $t\in To$ and $0\le m\le k'^{1200}$ the power $g=t^m$ is defined
and lies in $\mathcal D$, and for every $x\in\mathcal D^{72}$ and
$b\in\mathcal D$ both $x^{-1}((gx)b)$ and $x^{-1}((g^{-1}x)b)$ lie
in $\mathcal Z$. Indeed the preceding normal form with $b=72$
puts $x$ in $V_{i+4R}^{\,144h} S^R o$. Compress its first factor
to get $x=wo$ as above. Write $b=po$ for a slab word $p$
and $g=g_0^m o$ with $g_0\in T$. Then
\[
 x^{-1}((gx)b)=(w^{-1}g_0^mwp)o .
\]
To check this, apply $w$ to $b$, then $g_0^m$ to $xb\in A^8$,
then $w^{-1}$ to $g(xb)\in A^{12}$. The radii just proved
suffice, and reassociation uses only bounded products in $A$.
Since $4n+m\le c$, the conjugate contributes at most $c$
letters of $V_{i+3R}$ before the first block of $p$. Padding
both blocks to $h+c$ by identities gives membership in
$\mathcal D_{a+1}$. Replace $g_0$ by $g_0^{-1}$ for the other sign.

Consider now the averaging kernel of $\mathcal D$ on the window
$\mathcal D^{72}$, as in the spectral construction of the first
version. Comparing the kernel rows at $x$ and at $y=gx$, an edge
present at $y$ and missing at $x$ maps injectively into
$\mathcal Z\setminus\mathcal D$ by left division by $x$, and
symmetrically with $x$ and $y$ interchanged, using the test for the
inverse. The two rows thus differ in at most $2|\mathcal Z\setminus\mathcal D|$
entries, each of size $1/|\mathcal D|$. The squared row difference is therefore at most
$2|\mathcal Z\setminus\mathcal D|/|\mathcal D|^2$, including
when the rows are restricted to columns in $\mathcal D^{24}$.
Let $J$ denote this averaging operator and $\sigma$ a permutation
extending the local translation. For a vector $w$ supported on
$\mathcal D^{24}$, Cauchy--Schwarz in each row followed by summation
over the window gives
\[
 \norm{(U_\sigma-1)Jw}_2^2
 \le (k')^{71}\frac{2|\mathcal Z\setminus\mathcal D|}{|\mathcal D|}
        \norm w_2^2
 \le \frac{2(k')^{71}}{(k')^{1200}}\norm w_2^2 .
\]
In fact the window has at most $k'|\mathcal D|$ points by the slab bound.
Only rows meeting the support of $w$ matter, so an arbitrary
completion of the partial translation outside the relevant part
of the window has no effect.

\subsection{The regular chart}
We recall the abstraction extracted in the first version of this
paper, which packages the output of its spectral construction.

\begin{definition}\label{def:chart}
A \emph{vector chart} is a finite cancellative local group $G$
together with a map $v$ from $G$ into $\R^{\mathcal J}$ for some index
set $\mathcal J$, such that the length $d(x)=\norm{v(x)}_\infty$ is
finite, symmetric under inversion and vanishes exactly at $1$.
We require $xy$ to exist whenever $d(x)+d(y)\le5$. Every
word $x_1\cdots x_m$ whose cost $c=\sum_id(x_i)$ is at most $1$ is
required to be defined at every split, to obey the group laws
including reversal under inversion, and to satisfy
$d(x_1\cdots x_m)\le2c$ and
\[
 \Bigl\|v(x_1\cdots x_m)-\sum_{i=1}^mv(x_i)\Bigr\|_\infty\le10^{-3}c^2 .
\]
Finally we require $d([x,y])\le d(x)\,d(y)$ when $d(x)+d(y)\le0.1$.
We write $\Ball(\alpha)=\{x:d(x)\le\alpha\}$.
\end{definition}

\begin{proposition}[Regular chart]\label{prop:chart}
Put $E=u^{3502}+u^{11\,559\,900}$ and $F=To$. There are a window
$\mathcal W$ contained in $A^4$, a finite subgroup $I$ of
$\mathcal W$ normalized by it, and a vector chart structure on the
cancellative quotient $\mathcal W/I$, such that $F\subseteq\mathcal
W$, the image of $F$ lies in $\Ball(1/1000)$,
\[
 |\Omega|\le2^E|F|,
\]
and all products of at most $200$ window elements are defined, lie
in $A^4$, and the initial chart satisfies
$d(xy)\le d(x)+d(y)+10^{-6}d(x)d(y)$ for $d(x)+d(y)\le1/10$. Full preimages of
balls satisfy $|B(\alpha)|\le2^E|B(\alpha/2)|$ for
$0<\alpha\le1/10$, where $B(\alpha)$ denotes the preimage of
$\Ball(\alpha)$ in $\mathcal W$.
\end{proposition}
\begin{proof}
The entropy estimate is the first bound in \eqref{eq:secondroot}, since
$E=B+U^{1650}$. Apply Appendix~\ref{app:slab} with $D=\mathcal D$ and $Q=k'$.
The slab bound gives the required volume estimate for $D^{200}$,
and the two boundary tests above hold through $Q^{1200}$ for each
$t\in F$. The first spectral cut controls the cost of leaving $D^8$.
The second is chosen once for the whole slab. In its displacement
function $q$ every $t\in F$ satisfies $q(t)\le Q^{-260}$.
The last two subsections of the appendix turn this estimate into
a single quotient chart with $d(t)\le1/1000$ on $F$ and give
the stated product bound.
The halving estimate follows from Lemma~\ref{lem:entropy} below, whose proof
uses only the preceding assertions.
\end{proof}

\section{Entropy packing and the normal box}\label{sec:box}
In this section we prove Theorem~\ref{thm:main}\,\eqref{main:basic}
and Corollary~\ref{cor:global}\,\eqref{glob:basic}. Let $E$, $F$ and
the chart be as in Proposition~\ref{prop:chart}. Call a family of
points of the chart \emph{$\sigma$-separated} if $x^{-1}y$ exists
and has length at least $\sigma$ for any two distinct members.

\begin{lemma}[Entropy packing]\label{lem:entropy}
For every $0<\alpha\le1/10$, every $(\alpha/2)$-separated family in
$\Ball(\alpha)$ has at most $2^E$ members.
\end{lemma}
\begin{proof}
The ratio $|\Omega|/|F|$ gives a packing bound at a single
scale. We first bring every separated family to that scale by
raising all its elements to the same power. Put
$m=\lfloor(1/10)/\alpha\rfloor$, so $1/20\le m\alpha\le1/10$.
For distinct members $x,y$, apply the chart estimate first to the
word $x^{-1},y$ and then to the word $x^{-1},x$, each of cost at most
$2\alpha$. The first compares $v(x^{-1}y)$ with $v(x^{-1})+v(y)$, and
the second compares $v(x^{-1})$ with $-v(x)$, each within
$4\cdot10^{-3}\alpha^2$. Together they give
\[
 \norm{v(y)-v(x)}_\infty
 \ge d(x^{-1}y)-8\cdot10^{-3}\alpha^2
 \ge 0.49\alpha .
\]
The powers $x^m$ lie in $\Ball(1/5)$, and
\[
 \norm{v(y^m)-v(x^m)}_\infty
 \ge 0.49m\alpha-2\cdot10^{-3}(m\alpha)^2>1/200.
\]
Choose a representative of each power and translate $F$ on the
left by that representative. These translates lie in $\Omega$ and
have size $|F|$ by the domain and cancellation properties of the
window. If two meet, write $x^m a=y^m b$ in the quotient, where
$a,b$ are images of elements of $F$. Multiplication by $a$ changes
the coordinate vector of $x^m$ by at most
$10^{-3}+10^{-3}(1/5+10^{-3})^2<1/500$ in supremum norm.
The same holds for $y^m$ and $b$. Together these estimates
contradict the separation just proved. The translates of $F$ are
therefore pairwise disjoint subsets of $\Omega$, and the family has
at most $|\Omega|/|F|\le2^E$ members, uniformly in $\alpha$.
\end{proof}

The lemma yields the halving estimate of
Proposition~\ref{prop:chart}. Take a maximal $(\alpha/2)$-separated
family in $\Ball(\alpha)$. By maximality every point of $\Ball(\alpha)$
lies in the left translate of $\Ball(\alpha/2)$ by some member of the
family, so $\Ball(\alpha)$ is covered by at most $2^E$ such translates.
The same cover holds on full preimages, which keeps whole fibres
of $I$.

\begin{proposition}[Chart tower]\label{prop:tower}
Suppose that $E\ge2^{32}$ is an integer and that, for each
$0<a\le1/10$, every $(a/2)$-separated family in $\Ball(a)$
has at most $2^E$ points. Then the chart contains a nilprogression $Q$ in
$2^{4E}$-normal form of rank $r\le2E$, with all sides at least one,
such that $\Ball(\alpha_0)\subseteq Q$ for some
$\alpha_0\ge2^{-j}$, where $j=162(2E+1)$.
\end{proposition}

The proof occupies the next few subsections. Think first of a thin
rectangular grid. If we collapse the shortest direction, we can
recover a large separated set in the original grid by placing a
string of points above each point of a separated set in the quotient.
Doing this in several directions at once tests the dimension of the
grid against its packing bound. In a chart we have to answer two
questions. How much of a direction can we collapse when long powers
need not exist? And can we put the strings back without losing too
much separation?

We use the central segments of the first version of this paper.
We include the construction since we shall need to count all the
strings together, and to estimate the volume of the resulting box
more precisely than before.

We recall the features of a vector chart (Definition~\ref{def:chart})
that will be used. Each element $x$ carries a coordinate vector
$v(x)\in\R^{\mathcal J}$, and $d(x)=\norm{v(x)}_\infty$ is symmetric and vanishes
only at the identity. If a word $x_1,\ldots,x_n$ has cost
$c=\sum_j d(x_j)\le1$, then it has a value at every split, and
\begin{equation}\label{eq:wordest}
 \Big|v(x_1\cdots x_n)_i-\sum_{j=1}^n v(x_j)_i\Big|\le10^{-3}c^2
 \qquad(i\in\mathcal J).
\end{equation}
In particular the length of the value is at most
$c+10^{-3}c^2\le2c$. Applying \eqref{eq:wordest} to $x,x^{-1}$ when
$2d(x)\le1$ gives $|v(x^{-1})_i+v(x)_i|\le4\cdot10^{-3}d(x)^2$.
For an integer $k$, applying the word estimates to $|k|$ copies of
$x$ or $x^{-1}$ gives
\begin{equation}\label{eq:weak}
 0.99|k|d(x)\le d(x^k)\le2|k|d(x)\qquad(|k|d(x)\le1).
\end{equation}
If $(|k|+|l|)d(x)\le1/5$, cancellation in the concatenated word
gives $x^kx^l=x^{k+l}$. Recall also the separate bracket
hypothesis of Definition~\ref{def:chart},
\begin{equation}\label{eq:bracket}
 d([x,y])\le d(x)d(y)\qquad (d(x)+d(y)\le 1/10).
\end{equation}
\subsection{Removing a central segment}\label{sec:removal}
Fix $\rad=10^{-4}$. Suppose that a vector chart contains a nonidentity
element in $\Ball(\rad)$, and choose a shortest nonidentity element $u$,
of length $m=d(u)\le\rad$. For $d(x)\le10\rad=10^{-3}$, \eqref{eq:bracket}
gives $d([u^{\pm1},x])\le10^{-3}m<m$, so $u^{\pm1}$ commutes with
$x$. The extra room in the radius is needed for products of
representatives. For
$x,y\in\Ball(10\rad)$ put
\begin{equation}\label{eq:segment}
 x\sim y\quad\Longleftrightarrow\quad y=xu^k
 \text{ for some } k\in\Z,\quad |k|m\le1/100 .
\end{equation}

\begin{lemma}\label{lem:remove}
The relation \eqref{eq:segment} is an equivalence relation on
$\Ball(10\rad)$. The exponent is unique and satisfies
$|k|m\le3(d(x)+d(y))$. On the classes of the smaller ball
$\Ball(\rad)$, inversion and the rule
\[
 \bar x\bar y=\bar z\quad\Longleftrightarrow\quad xy\sim z
 \qquad(x,y,z\in\Ball(\rad))
\]
give a cancellative local group. Every word of cost at most $1/20000$
in the original chart projects to this quotient at every split.
\end{lemma}
\begin{proof}
Multiplying back gives $u^k=x^{-1}y$. Even for $|k|m\le1/10$,
the power and word bounds give
\[
 0.99|k|m\le d(x^{-1}y)\le2(d(x)+d(y)),
\]
which proves the asserted estimate. Two admissible exponents differ
by an exponent of cost at most $2/100$ giving the identity, so
\eqref{eq:weak} proves uniqueness. Reflexivity and symmetry follow by
taking $k=0$ and by multiplying back. For transitivity, adding two
exponents costs at most $2/100$. Applying the estimate to the endpoints
reduces this to at most $6\cdot10^{-3}<1/100$.

Inversion preserves the relation, since $u^k$ commutes with $x$.
Likewise $x'=xu^k$ implies $x'y=(xy)u^k$ and $yx'=(yx)u^k$
for $d(y)\le10\rad$. These identities hold in words of cost at most
$20\rad+1/100$, by moving the individual letters past $y$. Thus
multiplication preserves the relation on either side whenever the
resulting products are in the larger ball.

Products of two or three representatives from the smaller ball have
length at most $6\rad$. Consequently we can change representatives
one at a time in the displayed rule, and transitivity gives uniqueness
of the output class. If both associations of a triple are defined,
their representatives are each related to the same product $xyz$,
so they agree in the quotient. The identity and inverse laws descend,
and $xy\sim z$ gives $x^{-1}z\sim y$, $zy^{-1}\sim x$ and
$y^{-1}x^{-1}\sim z^{-1}$. This proves cancellation and reversal.

Finally, if the old cost is at most $\rad/2$, every interval product
has length at most $\rad$. Its class therefore gives the required
value at every split by the multiplication rule.
\end{proof}

\subsection{Linear projection and rescaling}\label{sec:project}
The quotient $\Ball(\rad)/{\sim}$ does not yet carry coordinates. To
supply them we discard, from the coordinate vector of a representative,
its component along $v(u)$. Since $d(u)=\norm{v(u)}_\infty>0$, there is a
\emph{pivot} coordinate $i_0\in\mathcal J$ with $|v(u)_{i_0}|>d(u)/2$. We fix one
and define a linear map $\pi_u\colon\R^{\mathcal J}\to\R^{\mathcal J}$ by
\[
 (\pi_u w)_i=w_i-\frac{v(u)_i}{v(u)_{i_0}}\,w_{i_0}.
\]
Then $\pi_u(v(u))=0$. Each of the ratios $v(u)_i/v(u)_{i_0}$ has modulus
at most $2$, and consequently
$\norm{\pi_u w}_\infty\le3\norm{w}_\infty$ for every bounded $w$.

For each class $\bar x\in\Ball(\rad)/{\sim}$ we choose, once and for
all, a representative $x$ of minimal length, and the identity class is
represented by the identity. Writing $x'$ for the chosen representative
of $\bar x^{-1}$, we define a coordinate vector indexed by
$\mathcal J\times\{+,-\}$ by
\[
 \tilde v(\bar x)=10^8\big(\pi_u v(x),\,\pi_u v(x')\big),\qquad
 \tilde d(\bar x)=\norm{\tilde v(\bar x)}_\infty .
\]
The second component is included so that $\tilde d$ is exactly
symmetric, since passing from $\bar x$ to $\bar x^{-1}$ merely interchanges
the two components. Note also that $d(x')=d(x)$, since $x^{-1}$
represents $\bar x^{-1}$ and conversely $(x')^{-1}$
represents $\bar x$, with inversion preserving lengths.

\begin{lemma}\label{lem:project}
Let $x$ be the chosen representative of a class $\bar x$. Then
\begin{equation}\label{eq:rescale}
 2.5\cdot10^7\,d(x)\le\tilde d(\bar x)\le3\cdot10^8\,d(x).
\end{equation}
Moreover $\Ball(\rad)/{\sim}$, equipped with $(\tilde v,\tilde d)$, is
again a vector chart: words of cost $c\le1$ have values at every split
and satisfy \eqref{eq:wordest}, and
$\tilde d([\bar x,\bar y])\le\tilde d(\bar x)\tilde d(\bar y)$
when $\tilde d(\bar x)+\tilde d(\bar y)\le1/10$.
\end{lemma}
\begin{proof}
The upper bound in \eqref{eq:rescale} follows from
$\norm{\pi_u w}_\infty\le3\norm{w}_\infty$ and $d(x')=d(x)$. For the
lower bound we may suppose that $x\ne1$, so that $m\le d(x)$. Put
$\lambda=v(x)_{i_0}/v(u)_{i_0}$, and let $k$ be an integer nearest to
$\lambda$. Since $|\lambda|\le2d(x)/m$ we have
$|k|m\le2d(x)+m/2\le3d(x)$, and by the definition of $\pi_u$
\[
 v(x)_i-k\,v(u)_i=(\pi_uv(x))_i+(\lambda-k)\,v(u)_i ,
\]
which has modulus at most $\norm{\pi_uv(x)}_\infty+m/2$. On the other
hand, the word consisting of $x$ followed by $|k|$ letters spelling $u^{-k}$
costs at most $4d(x)$, and so \eqref{eq:wordest}, together with the
comparison of $v(u^{-1})$ with $-v(u)$, gives
\[
 \big|v(xu^{-k})_i-v(x)_i+k\,v(u)_i\big|
 \le16\cdot10^{-3}d(x)^2+4\cdot10^{-3}|k|m^2\le0.03\,d(x)^2 .
\]
Hence
$d(xu^{-k})\le\norm{\pi_uv(x)}_\infty+d(x)/2+0.03\,\rad\,d(x)$. If we
had $\norm{\pi_uv(x)}_\infty<d(x)/4$, then $xu^{-k}$ would be an element
of $\Ball(\rad)$ equivalent to $x$ and strictly shorter than $x$,
contrary to the choice of $x$. This proves \eqref{eq:rescale}. In
particular $\tilde d$ vanishes only at the identity class.

If the sum of two new lengths is at most $5$, the chosen
representatives have total cost at most $5/(2.5\cdot10^7)<\rad/2$.
Their product therefore projects, giving the binary domain required
in Definition~\ref{def:chart}.

Now consider a word $\bar x_1,\ldots,\bar x_n$ of new cost $c\le1$, with
chosen representatives $x_1,\ldots,x_n$. By \eqref{eq:rescale} the
lifted word has old cost
\[
 c_0=\sum_j d(x_j)\le\frac{c}{2.5\cdot10^7}<\frac1{20000},
\]
and so by Lemma~\ref{lem:remove} it projects at every split. Thus the
word of classes has a value at every split, namely the class of
$y=x_1\cdots x_n$. Let $z$ be the chosen representative of this class.
Since $\pi_u$ is linear with norm at most $3$, the estimate
\eqref{eq:wordest} in the old chart gives
\[
 \Big|(\pi_uv(y))_i-\sum_j(\pi_uv(x_j))_i\Big|\le3\cdot10^{-3}c_0^2 .
\]
It remains to compare $y$ with $z$. We have $y=zu^k$ with
$|k|m\le3(d(z)+d(y))\le6d(y)$ by Lemma~\ref{lem:remove} and
minimality. As in the rounding argument, the word starting at $z$
costs at most $7d(y)$, and hence
\[
 |v(y)_i-v(z)_i-kv(u)_i|
 \le10^{-3}\big(49d(y)^2+4|k|m^2\big)\le d(y)^2 .
\]
Here $m\le d(y)$ if $k\ne0$, since $y=1$ would force $z=1$ and
$k=0$. The projection annihilates $v(u)$, so
$\norm{\pi_uv(y)-\pi_uv(z)}_\infty\le 10d(y)^2\le40c_0^2$.
Thus the first component of
$\tilde v(\bar z)-\sum_j\tilde v(\bar x_j)$ is bounded in each
coordinate by
\[
 10^8\cdot41\,c_0^2\le\frac{10^8\cdot41}{(2.5\cdot10^7)^2}c^2
 \le10^{-3}c^2 .
\]
For the second component we apply the same argument to the reversed word
$x_n',\ldots,x_1'$ of chosen representatives of the inverse classes. It
has the same old cost $c_0$, its value represents $\bar z^{-1}$, and the
sum of the projected coordinate vectors does not depend on the order of
the letters. This establishes \eqref{eq:wordest} for the new chart.

For the bracket, let $x$ and $y$ be the chosen representatives of two
classes with $\tilde d(\bar x)+\tilde d(\bar y)\le1/10$. The old bracket
word then costs less than $1/20000$ and projects, so that $[x,y]$
represents $[\bar x,\bar y]$. Its chosen representative is no longer
than $[x,y]$, and therefore \eqref{eq:bracket} and \eqref{eq:rescale}
give
\[
 \tilde d([\bar x,\bar y])\le3\cdot10^8\,d(x)d(y)
 \le\frac{3\cdot10^8}{(2.5\cdot10^7)^2}\,\tilde d(\bar x)\tilde d(\bar y)
 \le\tilde d(\bar x)\tilde d(\bar y).
\]
The new word estimate gives the length bound $c+10^{-3}c^2\le2c$.
The group laws follow from Lemma~\ref{lem:remove}.
\end{proof}

We record two consequences for later use. The projection from
$\Ball(\rad)$ to the new chart respects words of old cost at most
$1/20000$ at every split, and it multiplies lengths by at most
$3\cdot10^8$, because the chosen representative of the class of $x$ is no longer
than $x$, and \eqref{eq:rescale} applies. In the other direction, every
element of the new chart has a representative whose old length is
at most its new length.

\subsection{Counting the directions together}\label{sec:chain}
Write $\dist(x,y)=d(x^{-1}y)$ on the small balls under consideration.
By the hypothesis of Proposition~\ref{prop:tower}, a family in
$\Ball(a)$ separated at scale $a/2^n$ has cardinality at most
\begin{equation}\label{eq:manyscales}
                 2^{E+nE} \qquad(0<a\le1/10,\ n\ge0).
\end{equation}
Indeed for $n=0$ the half-scale bound suffices. For the induction
step take a maximal $a/2$-separated subfamily. By maximality every point of the family lies
at distance less than $a/2$ from some member of the subfamily, which
we call a centre. Assign each point to one such centre and translate
each resulting class on the left by the inverse of its centre. The
classes now lie in $\Ball(a/2)$ and the distances within each class
are unchanged by cancellation. Each class is therefore separated at
scale $(a/2)/2^{n-1}$ and has at most $2^{E+(n-1)E}$ members by
induction. There are at most $2^E$ centres, and the bound follows. All these
calculations involve words of cost at most $4a$.

Put $D=2E$, $l=D+1$ and
\[
       \delta=2^{-128l},\qquad C_0=4^D=2^{4E}.
\]
As long as there is a nonidentity point of length at most $\delta$,
remove a shortest one and pass to the next chart.
Suppose, for contradiction, that we could make $l$ removals. Working
backwards through the charts, we shall rebuild in the original chart
a separated family larger than \eqref{eq:manyscales} allows. This is
the grid picture described after Proposition~\ref{prop:tower}, with
one string of points placed back for each removed direction.

Here is one step of the construction. Suppose that in the quotient
we have points in a ball of radius $a\le1/10$ separated at scale
$a/2^k$. Write $t=a/(2.5\cdot10^7)$ and suppose that the removed
direction $u$ has length $m\le t/2^k$. The chosen representatives
$x$ lie in $\Ball(t)$ by \eqref{eq:rescale}. Put
$M=\lceil 2t/(2^km)\rceil$, so that
\[
             2t/2^k\le Mm\le3t/2^k .
\]
Over each $x$ take the $2^k$ points $xu^{jM}$, $0\le j<2^k$.
They lie in $\Ball(16t)$, since each word costs at most $4t$.
Within one string the distances are at least $0.99Mm$ by
\eqref{eq:weak}. Between different strings the difference is given
by a word of cost at most $8t<1/20000$, hence projects to the
difference of the original classes. Its length is at least
$a/(3\cdot10^8\,2^k)$ by \eqref{eq:rescale} and minimality of
the chosen representative. Since $0.99\cdot2\ge1/16$ and
$2.5\cdot10^7/(3\cdot10^8)\ge1/16$, in both cases the separation is
at least $16t/2^{k+8}$. The new family thus lies in a ball of radius
$16t$, is separated at scale $16t/2^{k+8}$, and has $2^k$ times as
many points as the old one.

Start with the identity in the last chart, at radius $1/10$ and
with $k=16l$. Each return to the preceding chart adds eight to $k$
and replaces $a$ by $16t$. After $b<l$ returns we have
$a\ge2^{-4-25b}$ and $k=16l+8b$. Consequently
$t/2^k\ge2^{-4-25(b+1)-16l-8b}\ge\delta$, as required at the
next return. Each string contributes at least $2^{16l}$ choices.
Back in the first chart, \eqref{eq:manyscales} now gives
\[
              2^{16l^2}\le 2^{E+24lE},
\]
which is impossible since $l=2E+1$. We have therefore stopped
after $r\le D$ removals. The terminal chart has no nonidentity
point of length at most $\delta$.

For later use we record three consequences of the choice of
$\delta$, all of which follow from $10^{10}\le2^{34}$ and
$D+1\le2^D$. They are
\begin{equation}\label{eq:budget}
 10^{10D}(D+1)\delta\le10^{-7},\quad DC_0\delta\le1,\quad
 4^{D+1}\delta\le1/10.
\end{equation}
We number the charts $1,\ldots,r+1$, and write $u_i$ for the element
removed from chart $i$ and $m_i\le\delta$ for its length there. Each
projection from chart $i$ to chart $i+1$ respects words of cost at most
$1/20000$ and increases lengths by a factor of at most
$3\cdot10^8<10^{10}$, so that $i$ successive projections increase them
by at most $(3\cdot10^8)^i\le10^{10i}$. Choosing successive
representatives of minimal length for each $u_i$ back to chart one, we
obtain an element $g_i$, and we fix this chain of lifts once and for
all. In each chart $h\le i$ the chosen lift costs at most $m_i$; it
projects to the next chosen lift when $h<i$, and it becomes trivial on
passing from chart $i$ to chart $i+1$. For $u_i^{-1}$ we use the inverses
of these same lifts at every stage, and in particular $g_i^{-1}$ in
chart one. Since inversion preserves lengths and commutes with
projection, no new choice is needed for a negative power. Put
\begin{equation}\label{eq:sides}
 N_i=\delta/m_i\ge1,\qquad m_iN_i=\delta ,
\end{equation}
so that the sides are real numbers, and a letter $g_i^{\pm1}$ may occur
at most $\lfloor N_i\rfloor$ times in a word of the corresponding box.
The final order of the letters will be $g_r,\ldots,g_1$, so that the
most central letter comes last.

\subsection{Backwards expansion}\label{sec:expansion}
When a word is lifted from one chart to the previous one, the
discrepancy between the prescribed point and the value of the lifted
word is a power of the direction just removed. The following lemma
controls the sum of the costs of these corrections.
\begin{lemma}\label{lem:expansion}
Let $x$ have length $h$ in the first chart, where
$10^{10r}h\le10^{-6}$. Then $x$ projects through the tower. If its image
in chart $a+1$ is the identity, $0\le a\le r$, then
\[
 x=g_a^{n_a}\cdots g_1^{n_1},\qquad
 \sum_{i=1}^a |n_i|m_i\le10^{10a}h .
\]
\end{lemma}
\begin{proof}
Write $x_i$ for the image of $x$ in chart $i$. By
Section~\ref{sec:chain} it is defined and has length at most
$(3\cdot10^8)^{i-1}h\le10^{-6}<\rad$.

We construct the expansion by descending induction, starting with the
empty word in chart $a+1$. Put $b_i=10^{10(a+1-i)}d(x_i)$ for
$1\le i\le a+1$. The projection bound gives
\begin{equation}\label{eq:recurrence}
 b_{i+1}\le\frac{3\cdot10^8}{10^{10}}b_i\le b_i/30,\qquad
 b_1=10^{10a}h\le10^{-6}.
\end{equation}
Suppose $x_{i+1}$ has an ordered expansion of weight
$\omega_{i+1}=\sum_{k=i+1}^a|n_k|m_k\le b_{i+1}$. Replace each
letter by its chosen lift in chart $i$, using the inverse of that
lift for a negative occurrence. The lifted word costs at most
$\omega_{i+1}$, so its value $y$ has length at most $2\omega_{i+1}$
and projects to $x_{i+1}$. By Lemma~\ref{lem:remove},
$x_i=yu_i^{n_i}$ for an integer $n_i$ satisfying
\[
 |n_i|m_i\le3(d(y)+d(x_i))\le6\omega_{i+1}+3d(x_i).
\]
Appending this power on the right gives weight
$\omega_i\le7\omega_{i+1}+3d(x_i)\le b_i$ by
\eqref{eq:recurrence} and $d(x_i)\le10^{-10}b_i$. In particular
the whole word is within budget, so its value is $x_i$ at every
split. This closes the induction, including the empty expansion
when $a=0$.
\end{proof}

\subsection{The word box, properness and ball containment}\label{sec:proper}
In the first chart we form the box
\[
 Q=P(g_r,\ldots,g_1;N_r,\ldots,N_1),\qquad
 V_N=\prod_i(2\lfloor N_i\rfloor+1).
\]
If $r=0$ the only word is empty, so $Q=\{1\}$ and $V_N=1$. By \eqref{eq:sides} every word of
the box costs at most $r\delta$, so it is defined at every split.
In each chart the surviving letters still cost at most their removal
lengths. Since $r\delta\le10^{-7}<1/20000$, the word projects
at every stage, and its terminal
image is the identity. Its value $x$ satisfies
\[
 d(x)\le2r\delta,\qquad 10^{10r}d(x)\le2\cdot10^{-7}<10^{-6}
\]
by \eqref{eq:budget}. Lemma~\ref{lem:expansion} supplies an ordered
expression $g_r^{n_r}\cdots g_1^{n_1}$ of weight at most
$2r10^{10r}\delta$. Counting all expressions up to this weight
would cost an exponential factor in $r$ for each of the $r$
coordinates. We shall instead show that $|n_i|\le2N_i$ for every $i$.

Let $s_i$ be the number of positive occurrences of $g_i$ in the
original word less the number of negative occurrences, and write
$w_i=|n_i-s_i|m_i$. In chart $i$ the original and ordered words
still agree. Both have cost at most $H=2(r+1)10^{10r}\delta$, since
the earlier letters have disappeared and the surviving lifts cost
at most their removal lengths. For a negative letter of length $d$
the error in replacing its vector by the negative of the positive
vector is at most $4\cdot10^{-3}d^2$. The sum of these squared
lengths in either word is at most $\delta H$. Thus \eqref{eq:wordest}
applied to the two words gives
\[
 \left\|\sum_{j\ge i}(n_j-s_j)v_i(g_j^{(i)})\right\|_\infty
 \le 2(H^2+4\delta H)=:\eta ,
\]
where $g_j^{(i)}$ is the lift in chart $i$ and $v_i$ is its
coordinate map. The term with $j=i$ has norm exactly $w_i$.
It follows that $w_i\le\eta+\sum_{j>i}w_j$, whence
$\sum_iw_i\le(2^r-1)\eta\le\delta$. For the last inequality use
$H\le2^{1+35D}\delta$ and $\delta=2^{-128(D+1)}$.
Since $|s_i|\le N_i$ and $w_i\le\delta=m_iN_i$, we get
$|n_i|\le|s_i|+w_i/m_i\le2N_i$, which is the claim. As $N_i\ge1$ we obtain
\[
 |Q|\le\prod_i(8\lfloor N_i\rfloor+1)\le4^r V_N\le C_0V_N.
\]

For the lower bound we show that the ordered words are distinct. Suppose
that two ordered words with $|n_i|,|n'_i|\le N_i$ agree. We descend from
$a=r$ to $a=1$, maintaining in chart one the equality
\[
 g_a^{n_a}\cdots g_1^{n_1}=g_a^{n'_a}\cdots g_1^{n'_1}.
\]
Project this to chart $a$, immediately before the removal of $u_a$. At
each intermediate stage the projected words cost at most $a\delta$. All
the letters of lower index have died, and so $u_a^{n_a}=u_a^{n'_a}$.
Multiplying by $u_a^{-n'_a}$ and cancelling costs at most
$2N_am_a=2\delta<0.1$, so that with $b=n_a-n'_a$ the estimate
\eqref{eq:weak} gives $0=d(u_a^b)\ge0.99|b|m_a$, whence $b=0$. Returning
to chart one, we multiply both words on the left by $g_a^{-n_a}$; each
calculation costs at most $(a+1)\delta$ and yields the equality for
$a-1$. All the exponents therefore agree. This proves that $Q$ is proper
on the whole ordered box, even before shrinking the sides by
$C_0$, and that $|Q|\ge V_N$.

Finally, put $a_{\rm box}=\delta/10^{10D}$ and let $x$ have length at
most $a_{\rm box}$ in the first chart. Its terminal image has length at
most $(3\cdot10^8)^ra_{\rm box}\le\delta$, and is therefore trivial by the
stopping rule. The expansion of Lemma~\ref{lem:expansion} has weight at
most $10^{10r}a_{\rm box}\le\delta$, so that $|n_i|m_i\le\delta$, that
is, $|n_i|\le N_i$ in each coordinate. Thus
\begin{equation}\label{eq:ballin}
 \Ball(a_{\rm box})\subseteq Q .
\end{equation}

\subsection{Signed triangularity}\label{sec:signs}
Let $i<j$ in the order of removal. By \eqref{eq:bracket}, the bracket of
$g_i^{\pm1}$ and $g_j^{\pm1}$, with any signs and in either order, has
length at most $m_im_j$. As a word it costs at most $4\delta$, and it
projects to the identity already in chart $i$, since $u_i$ commutes with
the lift of $u_j$ there. Since $10^{10r}m_im_j\le10^{10r}\delta
\le10^{-7}$, we may apply
Lemma~\ref{lem:expansion} to the first $i-1$ removals alone, that is,
with $a=i-1$. Only letters $g_k$ with $k<i$ occur in the resulting
expansion, and for every such $k$ we have
\begin{equation}\label{eq:tri}
 |n_k|\le10^{10D}\,\frac{m_im_j}{m_k}
 =10^{10D}\delta\,\frac{N_k}{N_iN_j}
 \le C_0\,\frac{N_k}{N_iN_j},
\end{equation}
by \eqref{eq:sides} and $10^{10D}\delta\le1\le C_0$. In the final order
the letters in \eqref{eq:tri} follow both inputs, as triangularity requires, and
whenever the permitted bound is below one integrality forces the
exponent to vanish. Moreover, every auxiliary word in \eqref{eq:upper}
at the constant $C_0$ costs at most
\[
 \sum_{k<i}\frac{C_0N_k}{N_iN_j}m_k\le rC_0\delta\le1,
\]
since $N_i,N_j\ge1$ and \eqref{eq:budget} holds. This verifies the full domain condition as well as
membership.

\subsection{Step and the Hall--Witt identity}\label{sec:hall}
As we remarked after the definition of normal form, in a global group
the triangular relations would yield a central series at once. In the
present setting even the existence of a nested commutator requires
proof, since its expanded word might extend beyond the box. We shall
prove that every bracket tree of degree $r+1$ on the generators is
defined and trivial, where inversion is permitted at any vertex.

A tree of degree $j$ expands into at most $4^j$ letters. This holds
for a leaf, and at a bracket of degrees $a,b\ge1$ it follows from
$2(4^a+4^b)\le4^{a+b}$. Thus the word of any tree under consideration
has cost at most
\begin{equation}\label{eq:hallbudget}
 4^{r+1}\delta\le1/10 .
\end{equation}
By \eqref{eq:hallbudget} it can be evaluated from the leaves upwards. Indeed, at
each bracket the two input words together cost at most $1/20$, so
their values have combined length at most $1/10$, and reversal and
\eqref{eq:bracket} apply. Inversion at an internal vertex can equally
be effected by interchanging the two inputs.

In fact every subtree value has length at most $\delta\le10^{-6}$,
by induction using \eqref{eq:bracket}. Hence each bracket of such
values costs at most $4\delta<1/20000$ and projects to the bracket of
their images. This argument applies afresh in every chart, since the
surviving letters still have length at most $\delta$. It also lets us
apply Hall--Witt directly to three subtree values. In these three
letters the identity has length $36$, so all its cancellations take
place within the word budget.

We argue by induction on the number of removals, the statement being
applied both to the tower and to each of its tails. When there are no
removals there are no letters, and nothing to prove. Suppose then that
$r>0$, and induct further on the smaller of the two root degrees.

Suppose first that this smaller degree is one, so that one root input is
a letter and the other has degree $r$. The image of the latter after the
first removal is trivial: either one of its leaves dies, and this
propagates through the tree, or else the induction hypothesis for $r-1$
directions applies, since the surviving letters in chart two are exactly
the chosen lifts for the corresponding tail of the tower, with the same
$\delta$. This includes the case $r=1$, in which both letters die. By
\eqref{eq:segment} and Lemma~\ref{lem:remove}, the input of degree $r$
therefore equals $u_1^k$ with $|k|m_1\le3\rad$. The remaining letter
lies in $\Ball(\rad)$ and so commutes with $u_1^{\pm1}$. Moving these
factors past it one at a time costs at most $3\rad+\delta$ per word, so
the root bracket vanishes and the tree is trivial.

Otherwise we write the smaller input, up to inversion, as $[x,y^{-1}]$,
and the other as $z$. This is legitimate, since inversion is allowed at
vertices, and whether two elements commute is unaffected by inverting
either or by interchanging them. In our conventions the Hall--Witt
identity reads
\begin{equation}\label{eq:hw}
 [[x,y^{-1}],z]^y\ [[y,z^{-1}],x]^z\ [[z,x^{-1}],y]^x=1 .
\end{equation}
Since sign conventions for this identity vary, we record the explicit
free reduction. Writing $X,Y,Z$ for the inverses of $x,y,z$, and
cancelling the first adjacent inverse pair in each expanded factor, we
obtain respectively
\[
 XYxZXyxYzy,\qquad YZyXYzyZxz,\qquad ZXzYZxzXyx .
\]
The product of the first two reduces to $XYxZXzyZxz$, which is the
inverse of the third. Now in each of the last two bracket trees of
\eqref{eq:hw} one root input is $x$ or $y$, of degree strictly smaller
than the original smaller degree, while the total degree is still $r+1$.
The secondary induction hypothesis therefore makes both trees trivial,
and hence their conjugates are trivial as well. By \eqref{eq:hw} the
first factor is then trivial, which is the required commutation. This
completes both inductions.

\begin{proof}[Conclusion of the proof of Proposition~\ref{prop:tower}]
We have proved the three normal form conditions and the step bound.
By \eqref{eq:ballin} we can take $\alpha_0=\delta/10^{10D}$.
Since $128(D+1)+34D\le162(D+1)=j$, this is at least $2^{-j}$,
which suffices.
\end{proof}

\begin{proof}[Proof of Theorem~\textup{\ref{thm:main}\,\eqref{main:basic}}]
Let $Q$ be the box of Proposition~\ref{prop:tower} in the chart of
Proposition~\ref{prop:chart}, and let $P$ be the full preimage of
$Q$ in the window. Thus $P$ is a coset nilprogression in
$2^{4E}$-normal form of rank and step at most $2E$, contained in
$A^4$, and nonempty. Since the image of $F$ lies in
$\Ball(1/1000)$, we have $|B(1/1000)|\ge|F|\ge2^{-E}|\Omega|$, and
$j$ halvings give
\[
 \bigl|B\bigl(2^{-j}/1000\bigr)\bigr|\ge2^{-E(j+1)}|\Omega|
 \ge2^{-E(j+1)}|A| .
\]
The radius $2^{-j}/1000$ is at most a quarter of $\alpha_0$, so all
right differences of the set $B(2^{-j}/1000)$ have length at most
$\alpha_0$ and lie in $P$. Translating the set on the left by the
inverse of one fixed element therefore embeds it in $P$, and so
$|P|\ge2^{-E(j+1)}|A|$. For the cover, take a maximal family of
pairwise disjoint translates $x\,B(2^{-j}/1000)$ with $x\in A$. All
of them lie in $A^5\subseteq\Omega$, so there are at most
$2^{E(j+1)}$ of them, and by maximality every $a\in A$ satisfies
$x^{-1}a\in P$ for some centre $x$, in the actual partial
multiplication. Finally, with $E\le2u^{11\,559\,900}$,
\[
 4E\le u^{11\,560\,000},\qquad
 E(j+1)\le487E^2\le u^{23\,120\,000},
\]
which gives all the bounds of
Theorem~\ref{thm:main}\,\eqref{main:basic}.
\end{proof}

\begin{proof}[Proof of Corollary~\textup{\ref{cor:global}\,\eqref{glob:basic}}]
Let the ambient group be global. All sides of the box are at least
one, so every letter occurs in $Q$, and the images of the letters
generate $G_0/I$ where $G_0=\langle P\rangle$ and $I$ is the finite
subgroup of the construction, normal in $G_0$ and contained in $P$.
The triangular relations \eqref{eq:upper} make the final segments of
the ordered letters a central series, so $G_0/I$ is nilpotent of
class at most $r$ and generated by at most $r$ elements. The
centralizer of the finite set $I$ has finite index in $G_0$ and is a
central extension of a subgroup of $G_0/I$, so $G_0$ has a nilpotent
subgroup of finite index. For the coset count, choose in $A$ one
representative of each left coset of $G_0$ met by $A$. Multiplying
the representatives by all points of $P$ is injective into
$A^5\subseteq\Omega$, so at most $|\Omega|/|P|\le2^{E(j+1)}$ cosets
are met. The remaining estimates are those of
Theorem~\ref{thm:main}\,\eqref{main:basic}, and the covering centres
in the hypothesis may be taken in $A^3$.
\end{proof}

\section{The logarithmic step}\label{sec:step}
In this section we prove Theorem~\ref{thm:main}\,\eqref{main:step}
and Corollary~\ref{cor:global}\,\eqref{glob:step}. The step bound
comes from counting noncentral directions, and this argument is independent
of the structure theorem itself. Each noncentral layer of a suitable
nilpotent model doubles a count of conjugation labels, and the
covering property caps that count at $k^7$.

\subsection{A weighted Kemperman inequality}
The doubling at each layer is an instance of the following sumset inequality, in which the absence of finite cyclic cosets replaces torsion-freeness. The weighted form is needed because the fibres over a layer have unequal sizes.

\begin{lemma}\label{lem:kemperman}
Let $U,V$ be nonempty finite subsets of an abelian group, written
multiplicatively, and suppose that $UV$ contains no coset of a
nontrivial finite cyclic subgroup. Then $|UV|\ge|U|+|V|-1$. If
moreover $D$ is a finite subset of the same group containing two distinct elements and $UDV$ contains no
such coset, then $|UDV|\ge|U|+|V|$.
\end{lemma}
\begin{proof}
We induct on $|V|$, the case $|V|=1$ being trivial. Suppose first
that some translate $Vt$ intersects $U$ partially, that is,
$\varnothing\ne U\cap Vt\ne Vt$. Replace the pair $(U,V t)$ by the
union $U'=U\cup Vt$ and the intersection $I=U\cap Vt$. This exchange keeps the total size, since
$|U'|+|I|=|U|+|V|$, and it does not enlarge the product, since $U'I\subseteq(UV)t$ by
commutativity. A translate of $UV$ contains no forbidden coset, so neither does $U'I$.
As $|I|<|V|$, the induction hypothesis applies to the pair $(U',I)$ and gives
$|UV|=|(UV)t|\ge|U'|+|I|-1=|U|+|V|-1$. If there is no partial
intersection, then for all $u\in U$ and $v,v'\in V$ the translate
$V(uv^{-1})$ contains $u$, hence lies in $U$, and therefore
$U(v'v^{-1})=U$. If $|V|\ge2$, choosing $v\ne v'$ makes
$d=v'v^{-1}$ a nontrivial element with $U\langle d\rangle=U$. As $U$
is finite, $\langle d\rangle$ is finite cyclic. The set $Uv\subseteq UV$ is then a union of cosets of $\langle d\rangle$
and so contains a full coset of it, a contradiction. Thus $|V|=1$ and we
are done.

For the second assertion, let $d_1\ne d_2$ lie in $D$. If
$UVd_1=UVd_2$ then $UV$ is stable under $d_2d_1^{-1}$ and, as
before, $UVd_1\subseteq UDV$ contains a full coset of a nontrivial
finite cyclic subgroup. Hence $UVd_1\ne UVd_2$, and their union,
contained in $UDV$, has at least $|UV|+1\ge|U|+|V|$ elements.
\end{proof}

\begin{lemma}[Weighted form]\label{lem:weighted}
In the situation of Lemma~\textup{\ref{lem:kemperman}}, let $f,g$ be
positive integer weights on $U,V$ with maxima $M,N$, let $c>0$, and let $w$
be a nonnegative weight on $UDV$, where $D$ is finite and nonempty and $UDV$ contains no coset of a nontrivial finite cyclic subgroup, with $w(udv)^2\ge c\,f(u)g(v)$ for all
$u\in U$, $d\in D$, $v\in V$. Then
\[
 \Bigl(\sum w\Bigr)^2\ge b^2c\Bigl(\sum f\Bigr)\Bigl(\sum g\Bigr),
\]
with $b=2$ if $D$ contains two distinct elements and $b=1$ in
general.
\end{lemma}
\begin{proof}
The idea is to cut both weights into level sets and to apply the unweighted inequality to each level.
First suppose $b=2$. For an integer $0\le i<MN$ put
$U_i=\{u:Nf(u)\ge i+1\}$ and $V_i=\{v:Mg(v)\ge i+1\}$, both
nonempty, and let $W(z)=\min\bigl(MN,\lfloor\sqrt{MNw(z)^2/c}\rfloor\bigr)$.
For $u\in U_i$ and $v\in V_i$ one has $w(udv)^2\ge
c(i+1)^2/(MN)$, so $U_iDV_i\subseteq\{W\ge i+1\}$, and
Lemma~\ref{lem:kemperman} gives $|\{W\ge i+1\}|\ge|U_i|+|V_i|$,
the hypothesis passing to subsets. Summing over $i$,
\[
 \sum_zW(z)\ge N\sum f+M\sum g
 \ge2\sqrt{MN\Bigl(\sum f\Bigr)\Bigl(\sum g\Bigr)},
\]
where the second step is the inequality of arithmetic and geometric means.
For $b=1$ the first part of the lemma costs one point at each level.
Thus $\sum W\ge N\sum f+M\sum g-MN$. Both terms before subtraction
are at least $MN$, so this bounds their maximum and hence their
geometric mean from above. Since $W(z)\le\sqrt{MN/c}\,w(z)$ for every $z$, the claim follows on dividing by $\sqrt{MN/c}$ and squaring.
The formal proofs keep the calculation in natural numbers and verify that the
rounding in the definition of $W$ loses nothing.
\end{proof}

\subsection{Lifting through noncommuting fibres}
We now iterate Lemma~\ref{lem:weighted} along a chain of subgroups, gaining a factor of two at each layer that the test set detects.
\begin{proposition}[Chain doubling]\label{prop:chain}
Let $W$ be a group with subgroups $F_0\le F_1\le\cdots\le F_r$, let
$\pi$ be a homomorphism on $W$ with kernel $F_0$. For $i<r$ let
$\chi_i$ be a homomorphism from $F_{i+1}$ into an abelian group
with kernel $F_i$. Let $S$ be finite and symmetric, $1\in T\subseteq S$
and $n\ge\max(1,r)$. Suppose that for each $i<r$ the set
$\chi_i(S^{4^rn}\cap F_{i+1})$ contains no coset of a nontrivial
finite cyclic subgroup. Then for every finite $X\subseteq S^n\cap F_r$,
\[
 2^s\,|\pi(X)|\le|\pi(XT^rX)|,
\]
where $s$ is the number of indices $i<r$ for which $T$ meets
$F_{i+1}\setminus F_i$.
\end{proposition}
\begin{proof}
Choose $D_i=\{1,e_i\}$ with $e_i\in T\cap(F_{i+1}\setminus F_i)$
whenever possible, and $D_i=\{1\}$ otherwise. Write $P_j=D_{j-1}\cdots D_0$
and $b_j=\prod_{i<j}|D_i|$. For nonempty $X,Y\subseteq F_j\cap S^{4^{r-j}n}$
we claim
\[
 |\pi(XP_jY)|^2\ge b_j^2|\pi(X)|\,|\pi(Y)|.
\]
At $j=0$ all labels are trivial. Suppose $j=i+1$ and split $X,Y$
into fibres $X_a,Y_b$ of $\chi_i$. Weight $a,b$ by the numbers
of labels in these fibres and each output coordinate by the number
of labels in its fibre in $XP_jY$. These counts add without repetition
because $F_0\le F_i$. For $x\in X_a$, $y\in Y_b$ and $d\in D_i$ apply
the induction hypothesis to
\[
 (xd)^{-1}X_a d,\qquad Y_b y^{-1}.
\]
Both sets lie in $F_i$ and have the same label counts as before.
Translating the resulting product on the left by $xd$ and on the right
by $y$ puts it in the output fibre over $a\chi_i(d)b$.
If $m=4^{r-j}n$, the new inputs have length at most $2m+2$
and the output at most $2m+j$, both at most $4m$. Thus the
no-coset test applies. Lemma~\ref{lem:weighted} with $c=b_i^2$
and direction set $\chi_i(D_i)$ proves the claim. Take $j=r$
and $Y=X$ and use $P_r\subseteq T^r$.
\end{proof}

\subsection{Central coordinates and distortion}
The chain of Proposition~\ref{prop:chain} will come from the upper central series. The next two lemmas supply its abelian coordinates and verify the no-coset hypothesis.
\begin{lemma}\label{lem:layers}
Let $W$ be generated by a set $S$, and let $T\subseteq S$ be stable
under taking commutators with $S$. Write $Z_i$ for the upper central
series of $W$ and put $F_i=\{x\in W:[x,T]\subseteq Z_i\}$. Then
$F_0$ is the kernel of the conjugation action on $\langle T\rangle$;
on $F_{i+1}$ the iterated commutators $x\mapsto[x,t,s_1,\ldots,s_i]$
with $t\in T$, $s_j\in S$, brackets nested on the left, take values
in the centre of $W$ and are multiplicative in $x$, with common
kernel $F_i$. A commutator with an element of $T$ carries
$T\cap F_{i+1}$ into $T\cap F_i$; consequently, if $Z_r=W$, the
subgroup $\langle T\rangle$ has class at most $1+s$, where $s$
counts the indices $i$ with $T\cap F_{i+1}\ne T\cap F_i$.
\end{lemma}
\begin{proof}
Membership of $[x,T]$ in $Z_0=\{1\}$ says exactly that $x$
centralizes $T$. For the coordinates, conjugation errors fall one
step in the upper central series and are killed by the subsequent
commutators, which gives multiplicativity in $x$. Vanishing of all
the coordinates says that $[x,t]$ already lies in $Z_i$, which is
the definition of $F_i$. Indeed $[T\cap F_{i+1},T]\subseteq T\cap Z_i\subseteq T\cap F_i$.
The last statements follow by filtering
$\langle T\rangle$ through the sets $T\cap F_i$ and the standard
commutator identities.
\end{proof}

\begin{lemma}[Distortion]\label{lem:distortion}
In a chart discretized at resolution $N$, with $S$ the ball of
radius $N$ and $T$ the unit ball, conjugating an element of
$Z_i\cap T$ by a word of length $m$ in $S$ costs at most $(2m+1)^i$
units, as long as this fits in the chart; a resolution of
$9(2m+1)^r$ accommodates the no-coset tests for all $i\le r$ and all
$m$-letter words.
\end{lemma}
\begin{proof}
For a letter $s$ and a prefix $a$, the identity
$(as)y(as)^{-1}=(aya^{-1})\,\bigl(a[y,s^{-1}]a^{-1}\bigr)$
expresses the next conjugate as the previous one times a conjugate
of a commutator, which is cheaper by one level of the central
series. In the application the ball of cost $j$ has radius $j\rho/N$.
The initial chart estimate gives cost at most $a+2b$ for a product
of costs $a,b$ when this fits, and inversion preserves cost.
The resulting recurrence for the cost is bounded by
$C(m,i+1)+2C(m,i)\le C(m+1,i+1)$ with $C(m,i)=(2m+1)^i$.
For the coordinate tests put $C=C(m,r)$. The first commutator
$[x,t]$ is a conjugate of $t^{-1}$ times $t$, of cost at most $C+2$.
Further brackets with letters do not increase this cost by the chart
commutator bound. A cyclic coset in the coordinate image would, on
division by its initial point, put every power of each component of its
direction in cost $3(C+2)\le9C$. The small ball contains no nontrivial
subgroup, so all components are trivial.
\end{proof}

\subsection{The patch quotient}
We now return to the chart of Proposition~\ref{prop:chart}, with
entropy budget $E$, and put
\[
 r=2E,\qquad D=128(r+1)+128(r+1)^3+34r+24,\qquad
 \rho=10^{-3}2^{-D} .
\]

\begin{proposition}[Patch]\label{prop:patch}
There is a group $H$ and an injection $\iota:B(20\rho)\to H$
preserving every product whose factors and value are in this ball.
Put
\[
 U=\langle\iota(B(\rho))\rangle,\quad I_0=\iota(B(0)),\quad
 W=U/I_0,\qquad q(x)=\iota(x)I_0\quad(x\in B(\rho)).
\]
Then $I_0$ is normal in $U$, and $q(x)=q(y)$ precisely when the
two lifts agree in the chart. The group $W$ is torsion-free and
nilpotent of class at most $r$. In particular no nonidentity element
has all its powers in the finite generating set
$\overline S=q(B(\rho))$.

If the ambient group is global, there is also a homomorphism from
$H$ to that group carrying $\iota(x)$ to $x$ on $B(20\rho)$.
\end{proposition}
\begin{proof}
There are two operations here, and their order matters. We first
extend a local multiplication table to a group, retaining the
finite kernel. We divide out the kernel only after the extension.
This allows us, in the global case, to send the original lifts
back to the ambient group.

\smallskip\noindent\emph{The local coordinates.}
Put $L=2^{128(r+1)}$, $a_n=L^{-1-n(r+1)}$ and
$\eta=a_{r+1}$. Repeat the tower construction of
Section~\ref{sec:chain} with cutoff $\eta$ in place of $\delta$.
The proof of termination uses only an upper bound on the cutoff,
so the number of directions is still at most $r$. We have
$2000\cdot10^{10r}\rho\le\eta$ by the choice of $D$.
The formal construction uses its own chart and a raw length
equal to one tenth of its normalized chart length. Here we work
throughout with the normalized length $d$ of Appendix~\ref{app:slab}.

Read the generators in reverse order of removal. The first integer
coordinate is obtained by projecting to the last chart in which
a direction was removed and reading the exponent of that direction.
On its kernel we read the next exponent one chart earlier, and so on.
More explicitly, the successive domains are the points projecting
to the identity after the last removal, after all but the last
removal, and so forth. On the first of two consecutive domains
$P,T$ write $\chi$ for the exponent and $u$ for the chosen lift of
the corresponding generator, of removal length $m\le\eta$.
As in Section~\ref{sec:chain}, at each projection we take a
representative of minimal length. By \eqref{eq:rescale} this never
increases length on lifting, so $d(u)\le m$.

We shall use short words in these lifts even when the number of
letters exceeds $200$. For clarity, every interval of a word of
chart cost at most one has a value in the chart. Lift its evaluation
one binary product at a time. Whenever the quotient product is
defined, the product of the chosen representatives belongs to
$\mathcal W$, since changing representatives changes the product
only by a factor in $I$ and $\mathcal W I=\mathcal W$.
Two parenthesizations differing by one reassociation give equal
values in the window by associativity on triples in $\mathcal W$.
Successive reassociations therefore give a well-defined lift for
the prescribed letters. This uses the local word hypothesis only
on bounded products of window elements.

On the ball of radius $a_0$ we have
\[
 \chi(u)=1,\quad T=\{x\in P:\chi(x)=0\},\qquad
 |\chi(x)|m\le C d(x),\qquad C=30\cdot10^{10r},
\]
where $d$ on lifts denotes the chart length. Indeed the projections
increase length by at most $10^{10r}$ in all, and
Lemma~\ref{lem:remove} bounds the final exponent. For a product
remaining in the ball the exponents add, by uniqueness of the
short power in that lemma. This proves local additivity on $P$.
The final kernel on the lifts is $B(0)$.

\smallskip\noindent\emph{Extending one coordinate.}
We explain why adjoining a cyclic group at each stage is legitimate.
After $n$ extensions we keep a group model of the current domain
which is faithful on the ball of radius $a_n$. Two homomorphisms
out of the model agreeing on the points of radius $\eta$ agree
everywhere. Moreover, writing $b=L^n$, a product-preserving map
into a group on the part of the domain of radius $t$,
$b\eta\le t\le a_n$, extends to a homomorphism agreeing with it on
radius $t/b$. At $n=0$ these assertions hold for the finite kernel
itself.

Suppose the model of $T$ is $H_n$, with map $f$. Put $a=a_n$,
$s=a_{n+1}$ and $b'=Lb$. The room for the next extension is
expressed by
\[
 b'\eta\le s,\qquad b's\le a,\qquad b'\ge10000Cb
 \qquad (n<r).
\]
Conjugation by $u$ and by $u^{-1}$ on the part of $T$ of radius
$a/16$, followed by $f$, gives two local maps into $H_n$.
Indeed conjugation preserves the zero coordinate by additivity,
and the word estimate keeps the conjugates in radius $a$.
Extend these maps by induction. They are inverse on the determining
set of radius $\eta$, since $16\eta\le a/(16b)$, so the extensions
are mutually inverse. Denote the first automorphism by $\sigma$.

For $x\in P$ of radius at most $s$ put $x_0=xu^{-\chi(x)}$.
The new embedding into $H_n\rtimes_\sigma\Z$ is
\[
                    x\longmapsto(f(x_0),\chi(x)).
\]
It is injective since $x=x_0u^{\chi(x)}$. For multiplication use
\[
 (xy)_0=x_0\bigl(u^{\chi(x)}y_0u^{-\chi(x)}\bigr).
\]
All intermediate conjugations agree with the indicated powers of
$\sigma$. Indeed the powers used have cost at most $Cs$, the
remainders have length at most $8Cs$, and the intermediate conjugates
have length at most $2(8Cs+2Cs)\le a/(16b)$. The identity thus
gives precisely the semidirect product law.

The old determining set together with $u$ still determines
homomorphisms. To check extension, restrict a given local map on
radius $t$, $b'\eta\le t\le s$, to $T$ and extend it by induction.
The extension intertwines $\sigma$ with conjugation by the prescribed
image of $u$, since the two homomorphisms agree on radius $\eta$
and $16\eta\le t/b$. It therefore extends over the semidirect
product. For $d(x)\le t/b'$ the remainder has length at most
$8Ct/b'\le t/b$, and the successive powers of $u$ needed to recover
$x$ stay in radius $t$. This proves the required agreement.
Finally a torsion element projects trivially to $\Z$ and so belongs
to the previous model. Inductively all torsion lies in the image
of $B(0)$.

\smallskip\noindent\emph{Passing to the quotient.}
The first domain contains $B(20\rho)$ by the projection bound and
the stopping rule. The construction therefore gives $\iota$.
In a global ambient group apply the extension property to the
identity map on the lifts, using $a_n/L^n\ge\eta$ at the last stage.
Conjugation by a lift in $B(\rho)$ preserves $B(0)$ by the bracket
estimate, so $I_0$ is normal in $U$. Local injectivity and
multiplication give the assertion about equality of cosets. If a
positive power of an element of $U$ belongs to $I_0$, the element
has finite order since $I_0$ is finite. The torsion assertion just
proved puts the element itself in $I_0$.

Finally, commuting a point of $P$ in $B(\rho)$ with an arbitrary
generator carries it into $T$. To see this, project to the chart
where the coordinate of $P$ is read. The first point is a short
power of the central direction there, so the commutator vanishes
in that chart. The bracket estimate keeps the commutator in
$B(\rho)$ and the entire calculation lies within the embedding
radius. Starting with the trivial image of $B(0)$ and working
backwards, each successive domain in $B(\rho)$ thus maps one
term higher in the upper central series of $W$. The first domain
supplies all generators, proving the class bound.
\end{proof}

With the patch in hand, fix the resolution and test scales
\[
 J=E(D+1)+3u+1,\qquad n_i=(r+2)8^i,\qquad M=n_J+1,\qquad
 N=2^{16(r+1)(r+J+1)} ,
\]
so that $N$ dominates both $1+2r$ and $9(2\cdot4^rM+1)^r$, as
required by Lemma~\ref{lem:distortion}. Let $\overline S$ be the
image of the radius-$\rho$ ball, let $T$ be the image of the ball of
radius $\rho/N$, and let $\pi$ be the label homomorphism killing the
normal subgroup given by level zero of the iterated commutator tests
of Lemma~\ref{lem:layers}.

\subsection{Conjugation measured in the original window}
The doubling argument counts labels in $W$, but the covering
hypothesis counts translates in the original group. To compare the
two counts we keep track of which labels can be realized by short
words in $A$.

We test each ambient word and its inverse on lifts of short conjugates.
For $a\in\overline S^{\,m}$, say that $x\in A^d$
\emph{realizes} $a$ if for every lift $z$ of a conjugate $vtv^{-1}$
with $v\in\overline S^{\,j}$, $t\in T$ and $j+m\le M$, there is a
lift $w$ with $xz=wx$ and $q(w)=a\,q(z)\,a^{-1}$, and the same holds
for the inverse. Thus $x$ conjugates the tested lifts as $a$ conjugates their images in $W$.
Lengths add under composition, and for $m\le M$
cancellation makes the label $\pi(a)$ of a realized element unique. Write $L(m,d)$ for the
number of labels $\pi(a)$ with $a\in\overline S^{\,m}$ realized by
some $x\in A^d$.

\begin{lemma}\label{lem:counting}
Let $\mathcal U=B(\rho)$ and let $\Omega$ be the original window.
For $1\le d\le8$, with $m+1\le M$ in the first estimate and $2m\le M$ in the second,
\[
 L(m,2)\,|\mathcal U|\le|\Omega|\,L(1,4),\qquad
 L(m,d)\le k^{d-1}L(2m,2),
\]
and consequently, since $|\Omega|\le2^{E(D+1)}|\mathcal U|$, some
$i<J$ satisfies $L(8n_i,2)\le2L(n_i,2)$.
\end{lemma}
\begin{proof}
First every $t\in B(\rho)$ realizes $q(t)$ at length one.
Indeed a tested conjugate and its further conjugate by $q(t)$
have lifts in $B(\rho)$ by the distortion estimate. For any prescribed
such lift $z$ of the first, the ambient product $tzt^{-1}$ lies in
$B(5\rho)$ by the product estimate. Choose a lift $w_0\in B(\rho)$ of the second conjugate.
In $H$ we have
\[
 \iota(w_0)^{-1}\iota(tzt^{-1})\in I_0,
\]
by multiplication in the embedding ball and equality in $U/I_0$.
Write this element as $\iota(b)$ with $b\in B(0)$. Then
$w_0b\in B(\rho)$ since the balls are full preimages.
Injectivity on $B(20\rho)$ now gives $tzt^{-1}=w_0b$.
Taking $w=tzt^{-1}$ gives $tz=wt$ and replacing
$t$ by $t^{-1}$ gives the inverse assertion.

For the first inequality, fix a realizer $x_l\in A^2$ of each
realized label $l$ and send $(l,t)$ with $t\in\mathcal U$ to
$(x_lt,\pi(q(t)))$. The
first component lies in $\Omega$, and the second is a label realized
in $A^4$. The first component realizes the product label at length $m+1$.
Dividing that label by the second component recovers $l$, and then
cancellation recovers $t$. Thus the map is injective, and comparing the sizes of its domain and its target gives the inequality. For the second inequality cover $A^d$ by at most
$k^{d-1}$ left translates of $A$. Choose one realizer for each
label and assign it to one translate containing it. Within each
nonempty class fix one realizer $x_0$ with label $l_0$.
For every other realizer $x$ in the class, $x_0^{-1}x$ belongs to
$A^2$ and realizes the quotient label $l_0^{-1}l$ at length $2m$.
This also holds for $x=x_0$. The quotient labels are distinct,
giving the second bound on summing over classes.

Starting with the factor $2^E$ for the volume of $F$ and halving
$D$ times from radius $1/1000$ gives
$|\Omega|\le2^{E(D+1)}|\mathcal U|$. The second inequality with
$m=1$, $d=4$ gives $L(1,4)\le k^3 L(2,2)\le k^3L(n_0,2)$
by padding with identities. Thus the
nondecreasing sequence $L(n_i,2)$, whose successive ratios
$L(8n_i,2)/L(n_i,2)$ multiply to at most
$2^{E(D+1)}k^3\le2^{J-1}$, since $k\le 2^u$, cannot double at every one of its $J$
steps.
\end{proof}

\begin{proposition}[Logarithmic class]\label{prop:logclass}
Let $t$ count the indices $i<r$ for which
$T\cap F_i\ne T\cap F_{i+1}$ in Lemma~\textup{\ref{lem:layers}}.
Then $2^t\le2k^7$. Consequently the subgroup $\langle T\rangle$
of $W$ has class at most $s=1+t$ with
\[
 2^s\le4k^7 .
\]
\end{proposition}
\begin{proof}
Take $i<J$ as in Lemma~\ref{lem:counting}. Apply the chain doubling
of Proposition~\ref{prop:chain} to the set of elements of $\overline S^{\,n_i}$ realized
in $A^2$ (its label image has size $L(n_i,2)$), with the flag $F_i$ of Lemma~\ref{lem:layers}, the
abelian coordinates supplied there, and the no-coset hypothesis
automatic since the coordinates take values in a product of
copies of the torsion-free centre of $W$. The distortion estimate
is still needed to lift the tested conjugates. To compare with the original window, observe that the
insertions together lie in $\overline S$, since $T^r$ costs
at most $1+2r\le N$. They therefore lift to realizers in $A^4$ and the outer factors to
realizers in $A^2$, so the labels produced by the chain inequality are realized in $A^8$. This gives
\[
 2^t\,L(n_i,2)\le L(2n_i+1,8)\le k^7L(8n_i,2)\le2k^7L(n_i,2),
\]
where the middle step is the second inequality of Lemma~\ref{lem:counting} and the last is the choice of $i$. Hence $2^t\le2k^7$, and
Lemma~\ref{lem:layers} bounds the class of $\langle T\rangle$ by
$1+t$. The covering parameter here is the original $k$.
\end{proof}

\subsection{Transfer to the progression}
It remains to transfer the class bound of Proposition~\ref{prop:logclass} from the patch to a progression inside $A^4$.
\begin{proof}[Proof of
Theorem~\textup{\ref{thm:main}\,\eqref{main:step}} and
Corollary~\textup{\ref{cor:global}\,\eqref{glob:step}}]
Retain the patch and the test set $T$ at the resolution above, and
set
\[
 d=2E,\qquad \beta=\log_2N,\qquad j'=D+\beta+2(d+1),\qquad
 \delta=10^{-3}2^{-j'} ,
\]
so that $\delta\le\rho/N$ and $4^{r'+1}\delta\le\rho$ for every
$r'\le d$. Build a new tower as in Proposition~\ref{prop:tower} at
the cutoff $\delta$, of rank $r'\le d$. The class bound and the vanishing of bracket trees can each be read off from the other. In one direction, a tree of
weight $n$ lies in the lower central term indexed by $n-1$, by
commutator rotation. In the other, one appends one inverse
generator at a time and uses the centralizer of the generating set. Every generator of the new box lifts into $T$,
and every bracket tree of weight at most $r'+1$ has total chart
weight at most $\rho$, so it can be tracked as a group word in the
patch. Write $s_0=1+t$ for the class bound of
Proposition~\ref{prop:logclass} and put $s=\min(s_0,r')$. Then all trees of
weight $s+1$ have product the identity, where we use the tower itself when
$r'\le s_0$. Thus the new box is a
nilprogression of rank $r'$ and step $s$ with $2^s\le4k^7$, in
exactly $4^{r'}$-normal form, inside $A^4$.

The size and covering accounting uses an additional $34d+2$ halvings
to cover by the new progression, at a total bit cost
$E(j'+34d+3)$. For $t_1=u^{11\,560\,000}\ge\max(u,2E)$ this is at
most $100000\,t_1^6\le u^{69\,360\,001}$, and the rank is still at
most $u^{11\,560\,000}$. In a global group, the
quotient generated by the lifts satisfies the same class bound,
because the tree relations and the full box use the same alphabet
and every side is at least one; the remaining
clauses of Corollary~\ref{cor:global}\,\eqref{glob:step} follow
exactly as in the proof of part \eqref{glob:basic}, with the losses
$2^{u^{69\,360\,001}}$.
\end{proof}

\section{Logarithmic subgroup rank}\label{sec:rank}
In this section we prove parts \eqref{glob:tf} and
\eqref{glob:central} of Corollary~\ref{cor:global}. Recall that the
covering sets are now allowed arbitrary centres. We may discard any centre
that covers nothing and intersect the covering set with $A^3$, and neither change affects
anything used below.

\subsection{Cyclic factors detected by a small alphabet}
The rank bound rests on a doubling estimate along a flag of cyclic factors, which plays the role that Proposition~\ref{prop:chain} played for the step.
\begin{proposition}\label{prop:cyclic}
Let $W$ be a torsion-free nilpotent group generated by a finite set
$S\ni1$ with $[S,S]\subseteq S$, and let $1\in T\subseteq S$ satisfy
$[S,T]\subseteq T$. Then there is an integer $h$ such that $\langle T\rangle\le Z_h(W)$ and every
subgroup of $\langle T\rangle$ is generated by at most $h$ elements
and
\[
 2^i\,|X|\le|XT^iX|\qquad(0\le i\le h)
\]
for every finite nonempty $X\subseteq W$. The estimate may be
applied to the image of the alphabet under a homomorphism with torsion-free image.
\end{proposition}
\begin{proof}
The proof builds a flag of cyclic factors of $W$ and extracts one generator and one doubling from each factor in which $T$ survives. Three preliminary facts are needed. First, the centralizer of any finite subset of $W$ is isolated, which means that if a
positive power of $x$ centralizes the set then so does $x$. One sees this
from the iterated commutator coordinates of
Lemma~\ref{lem:layers}, whose values lie in torsion-free central
quotients. Second, a surviving letter can always be pushed into the centre. In any nontrivial quotient of
$W$, start from a member of $T$ with nontrivial image and take commutators with $S$ repeatedly. Since $[S,T]\subseteq T$ and the quotient is nilpotent, the last nontrivial commutator is a surviving central member of $T$. Taking $T=S$ and
quotienting by the cyclic subgroup generated by such a letter, an
induction which tolerates torsion bounds the number of generators of
every subgroup by $|S|$. Third, for a central letter $z$ in a
torsion-free quotient, the subgroup of central elements having a
positive power in $\langle z\rangle$ is isolated and finitely
generated, and a common exponent maps it injectively into
$\langle z\rangle$, so it is itself cyclic. Dividing by this isolated
cyclic subgroup and repeating the construction produces a flag of cyclic factors. Choose letters from the image of $T$ until it is trivial, then
continue with $S$. Each step kills a surviving letter, so the flag
terminates. If the first phase takes $h$ steps, its kernel lies in
$Z_h(W)$ by centrality at each step and contains $\langle T\rangle$.
We now read the flag in
reverse order. Each factor in which $T$ survives costs at most one
generator for every subgroup, and it supplies one doubling through
Lemma~\ref{lem:weighted}, whose no-coset hypothesis is vacuous in a
torsion-free abelian quotient. In the middle product one may insert either the identity or
the corresponding letter, while an inactive factor
uses the identity alone. Because the estimate is available with only $i$ letters for each $i$,
no prior bound on the number of layers is needed.
\end{proof}

\subsection{The rank set and torsion}
We apply the proposition to a small ball of the chart, after locating the torsion of the subgroup which it generates.
\begin{proof}[Proof of Corollary~\textup{\ref{cor:global}\,\eqref{glob:tf}}]
Let $T$ be the full preimage of the ball of radius $10^{-3}2^{-u}$
of the chart of Proposition~\ref{prop:chart}. It is symmetric
and contains $1$. The bracket
estimate shows that it is closed under taking commutators, and $T^{7u+1}\subseteq A^4$ because the total word cost
of such a product stays below the chart budget. The covering estimate uses a smaller ball. Let $T_0$ be the preimage
of the ball of one quarter this radius. By $u+2$ halvings from
radius $1/1000$ and Proposition~\ref{prop:chart},
\[
 |\Omega|\le2^{E(u+3)}|T_0|\le2^{u^{11\,559\,902}}|T_0|.
\]
Both $T_0T_0^{-1}$ and $T_0^{-1}T_0$ lie in $T$ by the word
estimate. A maximal disjoint family of translates $xT_0$ with
$x\in A$ lies in $A^5\subseteq\Omega$, and the corresponding
translates $xT$ cover $A$. This proves the stated bounds on
the size of $T$, the covering number and the number of left
cosets of $V=\langle T\rangle$ met by $A$.

We next locate the torsion of $V$. The zero ball of the chart gives a finite subgroup $I\subseteq T$ that is
normal in $V$. Each commutator with $T$ at least halves the
radius, and the balls are finite, so the lower central series of
$V$ reaches $I$. Hence $V/I$ is nilpotent, and $V$ has a nilpotent
subgroup of finite index as before. Apply the alphabet argument in the proof of
Proposition~\ref{prop:cyclic} directly to $V/I$ with the image of $T$.
This alphabet is finite and closed under commutators, and the generator
bound in that argument allows torsion. In particular the union of
the finite normal subgroups of $V/I$ is finitely generated. Its
generators lie in a finite product of finite normal subgroups, so
the union is finite. In the quotient by this union the centre is torsion-free.
Applying the iterated commutator tests to an element of finite
order in that quotient shows that it descends one upper central term at a time and
therefore vanishes. Pulling back gives a finite normal subgroup $J$ of $V$
consisting exactly of the elements of finite order.

Now let $f$ be a quotient map of $V$ with torsion-free image: the
identity when the ambient group is torsion-free, and the quotient by
$J$ in general. Put $\bar B=f(T)$ and $\bar X=f(A^2\cap V)$. The
cyclic factor argument, applied to the image alphabet $\bar B$,
produces $r$ bounding simultaneously the class of $f(V)$ and the
number of generators of every subgroup of $f(V)$. For
$i=\min(r,7u+1)$, Proposition~\ref{prop:cyclic} and a covering of
$A^8$ by $k^7$ translates of $A$, inside each of which differences
lie in $A^2\cap V$, give
\[
 2^i\,|\bar X|\le|\bar X\bar B^i\bar X|\le|f(A^8\cap V)|\le
 k^7|\bar X| .
\]
If $r$ exceeded $7u+1$ this would read $2^{7u+1}\le k^7\le2^{7u}$,
which is absurd. Hence $i=r$ and $2^r\le k^7$. Note that the subgroup $J$ may extend beyond
the fourth power. No containment claim for it is used.
\end{proof}

\subsection{Central torsion}
For the last part we repeat the count in the patch group of Section~\ref{sec:step} and transfer the result to the quotient $V/I$.
\begin{proof}[Proof of Corollary~\textup{\ref{cor:global}\,\eqref{glob:central}}]
Take $V=\langle T\rangle$, $I$ and $J$ as above, but with the finer
patch resolution of Section~\ref{sec:step}, so that the volume,
translate and coset losses are at most $2^{u^{69\,360\,001}}$, and
put $Q=V/I$. The patch group $W$ of Proposition~\ref{prop:patch} is
torsion-free, and the quotient of $W$ by the centralizer of the test
set is torsion-free by isolation.
Apply the cyclic factor argument to the image of the test set in
this quotient, obtaining a flag of length $r$ bounding both the
generators of every subgroup and the central height. For
$i=\min(r,7u+2)$ the middle digits of the doubling estimate fit in
the unit ball, and the comparison of
realized label counts of Lemma~\ref{lem:counting} gives, exactly as
in Proposition~\ref{prop:logclass}, $2^i\le2k^7$; hence $i=r$ and
$2^r\le2k^7$.

The estimate is transferred to $Q$ as follows. On the subgroup
generated by the lifts of the tiny test ball there are two maps, one
into $W$ and one back into $V$, the latter from
Proposition~\ref{prop:patch}; the kernel of the first maps into $I$
under the second. If a lift acts trivially on the test set modulo
that kernel, it commutes modulo the kernel with every element
generated by the lifts, and its image in $Q$ is therefore central.
Consequently every subgroup of $Q/Z(Q)$ is generated by at most $r$
elements and $Q$ is nilpotent of class at most $r+1$. The argument never assumes that either map is
injective on the generated subgroup.

For $V/J$, the previous proof gives class and subgroup rank at most
$d$ with $2^d\le k^7$. Let $L$ be the preimage in $V$ of the torsion
subgroup of $Z(Q)$, a finite normal subgroup with $I\le L\le J$ by
construction. A subgroup of $V/L$ is
generated by lifting generators of its image in $Q/Z(Q)$ and
adjoining generators for the kernel projected into $V/J$, so it
needs at most $r+d$ generators, and $2^{r+d}\le2k^{14}$.
\end{proof}

\section{Sharp obstructions}\label{sec:obstructions}
We now prove Theorem~\ref{thm:obstruction}. The examples for parts
\eqref{obs:cover} and \eqref{obs:prog} live in the group
$G=\Z^n\rtimes S_n$, the symmetric group acting by permuting
coordinates; we write elements as pairs $(v,\sigma)$ with
multiplication $(v,\sigma)(w,\tau)=(v+\sigma w,\sigma\tau)$. For an
integer $R\ge n!$ let
\[
 A=\bigl([-R,R]^n\cap\Z^n\bigr)\times S_n,\qquad
 X=\{\,((\eps_iR)_{i\le n},1):\eps\in\{-1,1\}^n\,\},
\]
so that $A$ is the box crossed with all permutations and $X$ is its set of $2^n$ corner
translations. The set $X$ is symmetric and lies in $A$. Moreover $A^2\subseteq XA$,
since $[-2R,2R]$ is covered by $\pm R+[-R,R]$ in each coordinate.
Adjoining the identity to $X$ gives the $(2^n+1)$ centres
required by our convention. Note
$|A|=n!\,(2R+1)^n$.

\begin{lemma}\label{lem:fixing}
Let $H\le G$ be a subgroup with a finite normal subgroup $I$ such
that $H/I$ is nilpotent. Then for every $(a,\sigma)\in H$ and every
pure translation $(v,1)\in H$ one has $\sigma v=v$.
\end{lemma}
\begin{proof}
The commutator of $(a,\sigma)$ with $(v,1)$ is the pure translation
by $\Delta v=v-\sigma^{-1}v$. Iterated commutators of $(a,\sigma)$ with
$(v,1)$ are the translations by $\Delta^jv$, and in the nilpotent
quotient $H/I$ they eventually vanish, so the translation by $\Delta^jv$
lies in $I$ for some $j$. Since $I$ is finite and the translation lattice is
torsion-free, $\Delta^jv=0$. We now lower $j$ one step at a time. If $j\ge2$, put $w=\Delta^{j-2}v$, so that $\Delta^2w=0$ and hence
$\sigma^{-m}w=w-m\Delta w$ for all $m\ge0$. Taking $m$ to be the order
of $\sigma$ gives $m\Delta w=0$, and torsion-freeness gives $\Delta^{j-1}v=\Delta w=0$. Repeating this step yields
$\Delta v=0$.
\end{proof}

\begin{proof}[Proof of
Theorem~\textup{\ref{thm:obstruction}\,\eqref{obs:cover}}]
Let $H$ and $I$ be as in Lemma~\ref{lem:fixing}. Suppose first that
some $(a,\sigma)\in H$ moves a coordinate $j$. The $n!$ translations
$(me_j,1)$ with $0\le m<n!\le R$ all lie in $A$; if two of them were
in one left coset of $H$, their difference would be a pure
translation in $H$ along the axis $j$, not fixed by $\sigma$,
contradicting the lemma. If instead every element of $H$ is a pure
translation, the $n!$ pure permutations $(0,\pi)$, which lie in $A$,
represent distinct left cosets. In either case $A$ meets at least
$n!$ left cosets of $H$. The abelian subgroup $U=\Z^n\times\{1\}$
attains the bound: a left coset of $U$ is determined by the
permutation component, so $A$ meets exactly $n!$ of them. For the final assertion, given $c$
and $M$, choose $n$ with $2^n\ge M$ and $n!>(2^n+1)^c$, adjoin the
identity to the covering set, and note that
$\log_2n!\gg n\log n$, which is of the order
$\log K\cdot\log\log K$ at $K=2^n+1$.
\end{proof}

\begin{proof}[Proof of
Theorem~\textup{\ref{thm:obstruction}\,\eqref{obs:prog}}]
We first observe that in a global group every coset nilprogression
$P$ in normal form, of any rank, step and constant, is contained in
a subgroup $H$ with a finite normal subgroup $I$ such that $H/I$ is
nilpotent. To build $H$, lift all the letters of the quotient alphabet to the
window and take the subgroup they generate together with the finite kernel. The triangular
relations \eqref{eq:upper} provide a central series, and this remains true when a
short side excludes single occurrences of a letter from the
progression itself.

Now let $P\subseteq A^d$ with $A$ as above, and let $H\supseteq P$
be such a subgroup. All elements of $P$ lie in
$([-dR,dR]^n\cap\Z^n)\times S_n$. Within a fibre of fixed
permutation, the difference of two elements of $P$ is a pure
translation of $H$, fixed by every permutation appearing in $H$ by
Lemma~\ref{lem:fixing}. If some coordinate $j$ is moved by some
element of $H$, then along the orbit of $j$ the coordinates of such
differences agree. Within each fibre, therefore, one coordinate of the
translation vector is determined by another, and the fibre needs only $n-1$ free coordinates. The freed slot has
capacity $2dR+1\ge n!$, which is enough to record the permutation, and so $P$ embeds
in a box of volume $(2dR+1)^n$. If no coordinate is moved, $H$
consists of pure translations, $P$ lies in a single fibre, and the
same volume bound holds trivially. Since
$2dR+1\le d(2R+1)$ for $d\ge1$,
\[
 n!\,|P|\le n!\,(2dR+1)^n\le d^n\,n!\,(2R+1)^n=d^n|A| .
\]
For the final assertion, given $c$, $d$ and $M$, choose $n$ with
$2^n+1\ge M$ and $(2^n+1)^cd^n<n!$, and $R=n!$; then
$k^c|P|<|A|$ for $k=2^n+1$ and every normal-form $P\subseteq A^d$.
\end{proof}

\begin{proof}[Proof of
Theorem~\textup{\ref{thm:obstruction}\,\eqref{obs:box}}]
Work in $\Z^n$, written additively, with $A=[-N,N]^n\cap\Z^n$ and
the $2^n$ corner cover as before. If the $N$-fold sumset of a set
$D$ lies in $A^d=[-dN,dN]^n$, then for each $x\in D$ one has
$Nx\in[-dN,dN]^n$, so $D\subseteq[-d,d]^n$ and $|D|\le(2d+1)^n$. If
$D=X-X$, each coordinate of $X$ has diameter at most $d$, and
subtracting the coordinate minima gives $|X|\le(d+1)^n$. Both
bounds are attained by $X=[0,d]^n$ and $D=X-X$. For
the quadratic bit cost take $d=4$ and $N=2^{m+3}$: a set $D$ with
$D^{2^{m+3}}\subseteq A^4$ has $|D|\le9^n$, while
$|A|\ge2^{(m+4)n}$, whence $2^{mn}|D|\le2^{mn+4n}\le|A|$; the
covering parameter is $K=2^n+1$.
\end{proof}

\section{Growth at one scale}\label{sec:growth}
In this section we prove Corollary~\ref{cor:growth}. The following lemma converts a coset bound of the shape obtained above into a growth gap at one scale.
\begin{lemma}[Conversion]\label{lem:conversion}
Let $b\ge4$ and $D\ge2$, and suppose that for every integer
$u\ge b$, every approximate group with at most $2^u$ covering
centres meets at most $2^{u^D}$ left cosets of some subgroup having
a nilpotent subgroup of finite index. Let the finite set $S=S^{-1}\ni1$ generate a
group $G$, let $R\ge16$ be an integer, and suppose
$|S^R|\le R^d|S|$ with $16bd\le(\log R)^{1/D}$. Then $G$ is
virtually nilpotent.
\end{lemma}
\begin{proof}
If $d\le1/2$ and $G$ is infinite, take a geodesic of length $R-1$
from $1$ in the Cayley graph. Two vertices at distance at least $3$ have disjoint left translates of $S$, so the vertices at distances $0,3,6,\dots$
give more than $\sqrt R$ disjoint left translates of $S$ inside
$S^R$. This contradicts the hypothesis $|S^R|\le R^d|S|$. Finite groups are virtually
nilpotent, so this case is settled.

Suppose then $d>1/2$. Set $L=\log R$, $v=L^{1/D}$ and
$u=\lfloor v/4\rfloor$; the hypothesis $16bd\le v$ with $b\ge4$
gives $u\ge b$, $8d\le u-2$ and $16u^D\le L$. Put
$n_0=\lceil e^{L/4}\rceil$ and $q=\lceil L/4\rceil$, so that
$5^qn_0\le R$, $R^d\le(2^{u-2})^q$ and $2^{u^D}<n_0$. The product of the $q$ volume ratios $|S^{5^{i+1}n_0}|/|S^{5^in_0}|$ with $0\le i<q$ is at most $R^d\le(2^{u-2})^q$, so one of them is at most $2^{u-2}$. Thus some $t\ge n_0$ of the form $5^in_0$ has
$|S^{5t}|\le2^{u-2}|S^t|$. A maximal disjoint family of translates
$xS^t$ with $x\in S^{4t}$ has at most $2^{u-2}$ members, and its centres
cover $(S^{2t})^2$ by translates of $S^{2t}$. Adjoin the inverse centres and the identity, making
$A=S^{2t}$ an approximate group with at most $2^u$ centres. By
hypothesis $A$ meets at most $2^{u^D}<n_0\le t$ left cosets of a
virtually nilpotent subgroup $H$. The number of cosets of $H$ met by
$S^i$ increases strictly with $i$ until the coset space is
exhausted, since equality at one step means that the set of cosets
met is invariant under left multiplication by $S$. Were the index of
$H$ infinite, $S^{2t}$ would therefore meet at least $2t+1$ cosets, which exceeds the bound $t$ just obtained.
The index is thus finite, and $G$ is virtually nilpotent.
\end{proof}

\begin{proof}[Proof of Corollary~\textup{\ref{cor:growth}}]
Apply Lemma~\ref{lem:conversion} with $b=2^{32}$, so that
$16b=2^{36}$. For the exponent with $D=23\,120\,000$, the coset
hypothesis is Corollary~\ref{cor:global}\,\eqref{glob:basic}. Indeed an
approximate group with at most $2^u$ centres, $u\ge2^{32}$ an
integer, has $\lceil\log_2k\rceil\le u$, hence meets at most
$2^{u^{23\,120\,000}}$ cosets of a virtually nilpotent subgroup. For
the exponent with $D=11\,560\,000$ one stops at the rank set
instead. The proof of Corollary~\ref{cor:global}\,\eqref{glob:tf},
whose hypothesis allows arbitrary centres, bounds the number of
cosets of the virtually nilpotent subgroup $V=\langle T\rangle$ met
by $A$ by $2^{u^{11\,559\,902}}\le2^{u^{11\,560\,000}}$, before any
progression is extracted.
\end{proof}

\begin{remark}
The accompanying development also records one-scale gaps with
exponent proportional to $\log\log R$, inherited from the first
version of this paper. The comparison depends on the radius,
as discussed in the introduction. The companion random-walk development cited in
the introduction gives the stronger total-growth gap
$\exp(c(\log R)^2)$ by a direct argument.
\end{remark}

\appendix
\section{From the slab to a regular chart}\label{app:slab}

We give the spectral argument for the particular volume bound of
Section~\ref{sec:dense}. The first projection controls the cost of
leaving a neighbourhood. The second gives one set of coordinates
in which all the prescribed elements are small. The generous
powers below let us use the same gap estimate at both thresholds.
The formal proof uses a more general volume profile and different
cutoffs. The estimates in this appendix are proved here for this slab.
The Lean proof of the main results instead uses
\texttt{Scales.chart} in \texttt{ProjectedWindow}, with the
monitored projection of \texttt{model\_exists\_monitored} in
\texttt{Second}.

Write $D=\mathcal D$, $Q=k'\ge 2^{32}$ and $n=|D|$. Thus
$D=D^{-1}\ni1$, $D^{200}$ is defined, $D^{200}\subseteq A^4$ and
$|D^{200}|\le Qn$. The windows in this appendix are finite.
On $D^{72}$ let $J$ have entry $1/n$ at $(x,y)$ if $y\in xD$,
and zero otherwise. It is symmetric and contractive by the row
and column sums. For $g\in D^{12}$ extend left translation on
$D^{60}$ to a permutation and write $U_g$ for its action on
functions, $\partial_g=1-U_g$. Whenever we compose translations on functions supported in $D^{32}$
we keep track of their successive supports. Indeed for
a run of powers whose prefixes are in $D^4$, the successive images
of the support stay in $D^{36}$. For a bounded product one simply
adds the exponents, keeping each input inside $D^{60}$. We use
Lemma~\ref{lem:blocks} with $D$ for the short-block assertion,
which requires only the word domain.

\subsection{Two estimates for a weighted average}
Let $0\le u\le1$ be supported in $D^{32}$ and set $T=uJu$, with
functions acting by multiplication. Put
\[
 s(g)=n^{-1/2}\norm{\partial_g u}_2,\qquad
 e_b(g)=\norm{\partial_g J\one_{D^b}},
\]
where the indicator denotes a diagonal projection. For $b\le32$
$e_b(g)$ is independent of the extension, since $J$ enlarges
support by at most one power. For $g\in D^{12}$ we have
\begin{equation}\label{eq:slab-cut}
 \norm{\partial_gT}\le e_b(g)+s(g)\quad
 (\supp u\subseteq D^b),\qquad
 \norm{U_gT-TU_g}_{\Hs}\le2s(g).
\end{equation}
For the first estimate move the output multiplier past $U_g$.
The error has Hilbert--Schmidt norm at most $s(g)$ since each
row of $J$ has squared norm at most $1/n$. For the second compare
$U_gTU_g^{-1}$ with $T$. On the union of the two supports of the
weights the averaging kernel is invariant under simultaneous
translation of both arguments, by cancellation and reassociation.
Indeed the union lies in $D^{44}$, and inverse translation there
is genuine since its preimages lie in $D^{56}$. Change the two
multipliers in turn and use the row and column estimates.

For $a\ge1$ choose a spectral projection $P$ of $T$ cutting the
absolute eigenvalues between $1/a$ and $2/a$. Since
$\norm T_{\Hs}^2\le Q$, there are at most $Qa^2$ eigenvalues in
this range. The gap argument of Lemma~\ref{lem:gap} gives a cut
with gap at least $1/(2Qa^3)$, simultaneously for every $g$. Thus,
writing $q_P(g)=\norm{\partial_gP}$,
\begin{align}
 \norm{(1-P)U_gP}&\le4Qa^3s(g),\label{eq:slab-leak}\\
 q_P(g)&\le a\norm{\partial_gT},&
 \norm{\partial_gT}&\le q_P(g)+4/a.\label{eq:slab-test}
\end{align}
The last two estimates use the inverse of $T$ on $\ran P$ and
$\norm{T(1-P)}\le2/a$, respectively. Vectors in $\ran P$ are
supported on $\supp u$. Consequently $q_P$ is symmetric and
subadditive whenever the factors and product lie in $D^{12}$,
by inserting the intermediate translate. In fact $U_{gh}P=U_gU_hP$
on these products, and $U_{g^{-1}}P=U_g^{-1}P$. If $u=1$ on $D^2$ and
$\norm{\partial_g T}<Q^{-1}$, then $g\in D^4$. Indeed
$T\one_D$ is supported in $D^2$ and has sum $n$, hence norm at
least $\sqrt{n/Q}$. Outside $D^4$ its translate has disjoint support.

Suppose $g,\ldots,g^j$ lie in $D^4$ and $q_P(g^i)\le\delta<1$
for $1\le i\le j$. Averaging $U_g^i\partial_gP$ for $0\le i<j$
gives an operator of norm at most $\delta/j$ by telescoping.
On the $P$ component of $\partial_gP$ the change under $U_g^i$
costs at most $\delta q_P(g)$, and on the orthogonal component
it costs at most twice the leakage in \eqref{eq:slab-leak}. Hence
\begin{equation}\label{eq:slab-run}
 (1-\delta)q_P(g)\le\delta/j+8Qa^3s(g).
\end{equation}

\subsection{The cost of an exit}
Put $\eps=Q^{-20}$ and let $V$ consist of $g\in D^4$ for which
$e_{20}(g)$ and $e_{20}(g^{-1})$ are at most $\eps$.
Fix a positive integer cap. Give $v\in V$ price $w(v)=1/j$
where $j$ is the longest run $v,\ldots,v^j$ in $V$ up to the cap.
Reversing and inverting products gives the same price for $v^{-1}$.
Use these prices for the path distance on $D^{48}$ with edges
$x\mapsto vx$ whenever both endpoints lie there. Put
\[
 R=\min(1,\dist(1,D^{48}\setminus D^8)),\qquad
 f=(1-\dist(D^5,\cdot)/R)_+ .
\]
Distances between components are infinite, $R>0$, and we extend $f$
by zero. A path from $y\in D^5$ costing less than $R$ stays in
$D^8y$. Otherwise right multiplication by $y^{-1}$ up to the first
exit gives a path from $1$ in $D^{12}$ leaving $D^8$ at smaller
cost. Thus $f$ is supported in $D^{13}$ and
$\norm{\partial_v f}_\infty\le w(v)/R$, since all incident edges
are inside $D^{17}$.

Take $u=Jf$, equal to one on $D^4$ and supported in $D^{14}$.
For $h\in V$, $s(h)\le\sqrt Q\eps$. For $v$ with run length $j$
we have the stronger estimate
\[
 s(v)\le 2\sqrt Q\eps\, w(v)/R.
\]
Indeed $\partial_vu=J\partial_v f$ by commutation of left and right
translations on these supports. The average of $U_v^i\partial_vu$
over $0\le i<j$ is $\partial_{v^j}u/j$, and each summand differs
from $\partial_vu$ in norm by at most $\eps\norm{\partial_v f}_2$
by the definition of $V$. Both $f$ and $\partial_v f$ are supported in $D^{17}$, of size at most $Qn$.

Choose $a=Q^3$. Equations \eqref{eq:slab-cut} and
\eqref{eq:slab-test} give $q_P(h)\le Q^{-15}$ throughout $V$.
Using \eqref{eq:slab-run} with $\delta=Q^{-15}$ now gives
$q_P(v)\le Q^{-7}w(v)/R$. If $R<1$, the endpoint $g$ of a
least-cost first exit lies in $D^{12}$ and satisfies
$q_P(g)\le Q^{-7}$ by summation along the path. Thus
$\norm{\partial_gT}\le Q^{-7}+4Q^{-3}<Q^{-1}$, forcing $g\in D^4$.
This contradiction proves $R=1$. The same exit bound holds with
unlimited runs, priced at zero for infinite runs, by passing to the
limit on each finite path.

\subsection{A common projection}
Use the unlimited prices on the same graph and now take
$u=(1-\dist(D^{24},\cdot))_+$. Translating a path back to $1$
as above shows that $u$ is supported in $D^{32}$, since even the
first exit from $D^8y$ for $y\in D^{24}$ lies in $D^{36}$.
For a run of length $j$ in $V$ the price of $g$ is at most $1/j$.
All edges meeting the support lie in $D^{36}$, so
$\norm{\partial_g u}_\infty\le1/j$ and $s(g)\le\sqrt Q/j$. Fix the spectral cut for this $u$ with
\[
 a=Q^{24},\qquad \lambda=Q^{-28},\qquad
 q(g)=q_P(g)/\lambda,\qquad p=Q^{105}.
\]
If $g\in D^{12}$ and $q(g)\le200$, then $g\in V$.
Indeed $200\lambda+4/a<\eps$ gives first $g\in D^4$ by detection.
On inputs supported in $D^{20}$ we have $T=J$ since $u=1$ on
$D^{24}$. Applying the same argument to the inverse gives both
tests. For any run of length $j$ in $V$ with $q_P(g^i)\le1/2$
throughout, \eqref{eq:slab-run} yields
\begin{equation}\label{eq:slab-sharp}
 q(g)\le p/j,
\end{equation}
since $\lambda^{-1}(1+16Qa^3\sqrt Q)\le p$. In particular this
applies whenever all the powers lie in $D^4$ with $q\le100$.

Take $t\in F$ and $j=Q^{365}$. The boundary estimate of
Section~\ref{sec:dense} applies also with input support $D^{32}$.
Indeed the same squared row bound holds before restriction of the
columns. Rows meeting this input lie in $D^{33}$ and their translates
by $t^i\in D$ lie in $D^{34}$. For $0\le i\le Q^{28}j$
the boundary tests for both signs therefore give
$e_{32}(t^{\pm i})\le(2Q^{71-1200})^{1/2}\le Q^{-500}$.
This is a run in $V$ of length $Q^{28}j$. Hence for $1\le i\le j$,
telescoping the changes of $u$ gives
$s(t^i)\le i\sqrt Q/(Q^{28}j)$. It follows that
$q_P(t^i)\le Q^{24}(Q^{-500}+\sqrt Q/Q^{28})<1/2$.
We conclude from \eqref{eq:slab-sharp} that
$q(t)\le Q^{-260}$ simultaneously on $F$.

\subsection{Recovering linear coordinates}
Write $C_b=\{g\in D^4:q(g)\le b\}$. A product of two elements
of $C_4$ lies in $D^8$ and hence, by subadditivity and detection,
in $C_8$. We use this observation also with larger budgets up to
a total of $200$. For $g\in D^{12}$ form the vector $v_0(g)$
whose coordinates are
\[
 \langle z,U_y(1-U_g)z\rangle,\qquad
 \langle z,U_y(1-U_{g^{-1}})z\rangle
 \quad(y\in C_1,\ z\in\ran P,\ \norm z_2=1).
\]
Set $\ell(g)=\norm{v_0(g)}_\infty$. Then $\ell(g)=\ell(g^{-1})$
and $\ell(g)\le\lambda q(g)$. To get a converse, put
$L=32p/\lambda^2$. We claim that for $g\in C_4$ and $y\in C_1$,
\begin{equation}\label{eq:slab-linear}
 q(ygy^{-1})\le L\ell(g).
\end{equation}
If $2j\ell(g)\le\lambda^2$, every power through $g^j$ lies in
$C_1$. Indeed, once $g^i\in C_1$, the next product exists in
$D^8$, and
\[
 \norm{(1-U_{g^{i+1}})z}_2^2-\norm{(1-U_{g^i})z}_2^2
 =2\langle z,U_{g^i}(1-U_g)z\rangle\le2\ell(g).
\]
Summing and taking the supremum proves the induction step by
detection. All interval splits agree by the bounded products of
the preceding powers. Conjugating by $y$ gives powers in $C_3$,
since the intermediate factors are in $D^4$ and the conjugation
identities use bounded products. Thus \eqref{eq:slab-sharp} gives
$q(ygy^{-1})\le p/j$. For $\ell(g)=0$ take $j$ arbitrarily large.
For $0<\ell(g)\le\lambda^2/4$ take $j=\lfloor\lambda^2/(2\ell(g))\rfloor$.
Otherwise use $q(ygy^{-1})\le6$. This proves \eqref{eq:slab-linear},
including the case $y=1$.

For $g,h\in C_4$ the error in adding a first coordinate is
\[
 \langle (U_{ygy^{-1}}^{-1}-1)z,U_y(1-U_h)z\rangle .
\]
This follows by expanding $1-U_gU_h$ and moving the conjugate
across the inner product. All these translations agree on the
supports in question. The error is at most
$(\lambda L)^2\ell(g)\ell(h)$ by \eqref{eq:slab-linear}.
For the other coordinates use $h^{-1}g^{-1}$. Put
\[
 v=10Q^{280}v_0,\qquad d=\norm v_\infty .
\]
Since $L=32Q^{161}$, we have $q(g)\le d(g)/1000$ on $C_4$ and
\begin{equation}\label{eq:slab-error}
 \norm{v(gh)-v(g)-v(h)}_\infty\le10^{-6}d(g)d(h)
 \qquad(g,h\in C_4).
\end{equation}
Indeed $(\lambda L)^2/(10Q^{280})\le10^{-6}$.
On $F$ the upper bound gives $d\le10Q^{280}\lambda Q^{-260}
\le1/1000$.

\subsection{Passing to the chart}
Take $\mathcal W=\{g\in C_1:d(g)\le10\}$ and $I=C_0$.
Products of up to $200$ window elements have values in $D^4$,
by induction on intervals using subadditivity, detection and the
short-block argument. The set $I$ is a subgroup, and on $C_4$
it is exactly the zero set of $d$. By \eqref{eq:slab-linear}
conjugation by elements of $\mathcal W$ preserves $I$. Iterating this identity through six factors
shows that $G_0=\mathcal W^6$ normalizes $I$ as well, since all
intermediate conjugates lie in $I$ and the expanded words have
at most thirteen window letters.
Equation~\eqref{eq:slab-error} shows that multiplying on either side by $I$
preserves the coordinates on $\mathcal W$ and hence preserves
$\mathcal W$ itself. Thus the classes are $Ig=gI$. We may restrict the ambient group to $D^4$, which is cancellative
since $(D^4)^6$ is defined. The quotient described in Section~\ref{sec:pre}
therefore carries $v$ and $d$, and $d$ vanishes only at its identity.

Two representatives with sum of lengths at most five have product
in $C_2$, of length at most $5+25\cdot10^{-6}<10$ and hence in
$\mathcal W$ by the lower bound for $d$. For a word of cost $c\le1$,
induct on its length. At a split of costs $a,b$, the factors have
lengths at most $2a,2b$. Their product exists and the total vector
error is at most
\[
 10^{-3}(a^2+b^2)+4\cdot10^{-6}ab\le10^{-3}c^2.
\]
This gives length at most $2c$. Reassociation of three interval
values and inversion in the window give compatibility at all splits
and reversal. Finally for $d(x)+d(y)\le1/10$ the commutator word
has cost at most $1/5$. Compare $xy$ and $yx$ by
\eqref{eq:slab-error}, then use $(yx)[x,y]=xy$ to obtain
\[
 (1-10^{-6}d(yx))d([x,y])\le2\cdot10^{-6}d(x)d(y).
\]
This gives the required commutator inequality and completes the
construction.

\section{Guide to the formal proof}\label{app:guide}
For the statements of the main results see the table in the
introduction. The following index gives the corresponding Lean
modules and individual results for the intermediate arguments,
grouped by section. The names refer to the
development cited in the introduction.

\begingroup\small\raggedright
\par\vskip 1pt\noindent\textit{3. A two-speed variational argument.} \texttt{CubeFaces}, \texttt{CubeParity}, \texttt{CubeFixed}, \texttt{RootBox}, \texttt{RootFixed}, \texttt{RootEnergy}, \texttt{RootScore}, \texttt{RootSignal}, \texttt{RootVariation}, \texttt{RootExponential}, \texttt{RootEnvelope}, \texttt{RootPeak}.
\par\vskip 1pt\noindent\textit{4. The uniform mixed-word theorem.} \texttt{RootSpeeds}, \texttt{RootRoute}, \texttt{RootSlice}, \texttt{RootColor}, \texttt{RootBudget}, \texttt{RootRotation}, \texttt{RootProgress}, \texttt{RootDescent}.
\par\vskip 1pt\noindent\textit{5. Sampling the vector and the net.} \texttt{RootSampling}, \texttt{RootGood}, \texttt{RootExceptions}, \texttt{RootFibre}, \texttt{RootTuples}, \texttt{RootRamp}, \texttt{RootNorm}, \texttt{RootScales}, \texttt{RootReference}.
\par\vskip 1pt\noindent\textit{6. Long roots in the fourth power.} \texttt{RootPrefix}, \texttt{RootAction}, \texttt{RootRows}, \texttt{RootSix}, \texttt{RootStart}, \texttt{RootProducts}, \texttt{RootImages}, \texttt{GlobalLongRoot}, \texttt{Root.covered\_root}.
\par\vskip 1pt\noindent\textit{7. Dense differences and the regular chart.} \texttt{ProjectedWindow}, \texttt{SecondScales}, \texttt{SecondCover}, \texttt{SecondIncrement}, \texttt{SecondRoot}, \texttt{ProjectedPool}, \texttt{ProjectedMeet}, \texttt{ProjectedCompression}, \texttt{ProjectedSlab}, \texttt{ProjectedBoundary}, \texttt{ProjectedProbe}, \texttt{Probe}, \texttt{Runs}, \texttt{Second}, \texttt{RelativeWindow}, \texttt{FirstChart}. For the parallel construction in Appendix~\ref{app:slab} see also \texttt{Exit}, \texttt{Plateau}, \texttt{Operator}, \texttt{Telescope}, \texttt{Defect}, \texttt{Regular}, \texttt{Chain} and \texttt{Quotient}.
\par\vskip 1pt\noindent\textit{8. Entropy packing and the normal box.} \texttt{QuasipolyPacking}, \texttt{QuasipolyBox}, \texttt{Chart.amplify\_family}, \texttt{Regular.packing\_shift}, \texttt{QuasipolyCover}, \texttt{QuasipolyCost}, \texttt{Dyadic}, \texttt{Drop}, \texttt{Tower}, \texttt{Boxes}, \texttt{Linear}, \texttt{Volume}, \texttt{HallWitt}, \texttt{Radii}, \texttt{QuasipolyGlobalStatement}.
\par\vskip 1pt\noindent\textit{9. The logarithmic step.} \texttt{LayerKemperman}, \texttt{LayerWeights}, \texttt{LayerAverage}, \texttt{LayerProduct}, \texttt{LayerChain}, \texttt{LayerCentral}, \texttt{LayerAction}, \texttt{LayerClass}, \texttt{LayerDistortion}, \texttt{PatchQuotient--PatchTests}, \texttt{PatchStage}, \texttt{Within.compare}, \texttt{PatchDevelop}, \texttt{GateWords}, \texttt{GateMove}, \texttt{GateCompose}, \texttt{StepTrees}, \texttt{StepLink}, \texttt{StepBox}, \texttt{StepWide}, \texttt{PatchCoordinates--PatchFlag}, \texttt{Layers.build\_full}, \texttt{Root.Rich.logarithmic}.
\par\vskip 1pt\noindent\textit{10. Logarithmic subgroup rank.} \texttt{Layers.Alphabet.count}, \texttt{FlagFree}, \texttt{FlagRoots}, \texttt{Layers.line\_cyclic}, \texttt{FlagRise}, \texttt{FlagCount}, \texttt{Root.rank\_set}, \texttt{TorsionFinite}, \texttt{Layers.image\_rank}, \texttt{Layers.Aperiodic.isolated}, \texttt{Patch.bits\_room}, \texttt{GateRank}, \texttt{RankCentral}, \texttt{PatchTransfer}, \texttt{CentralTorsion}, \texttt{RankJoint}, \texttt{CentralRank}.
\par\vskip 1pt\noindent\textit{11. Sharp obstructions.} \texttt{LatticeFixed}, \texttt{LatticeObstruction}, \texttt{ProgressionSubgroup}, \texttt{LatticeVolume}, \texttt{ProgressionObstruction}, \texttt{BoxRoot}.
\par\vskip 1pt\noindent\textit{12. Growth at one scale.} \texttt{QuasipolyGrowth}, \texttt{QuasipolyScale}.
\par\endgroup

\bibliographystyle{amsplain}
{\emergencystretch=2em
\bibliography{refs}}

\providecommand{\bysame}{\leavevmode\hbox to3em{\hrulefill}\thinspace}
\providecommand{\MR}{\relax\ifhmode\unskip\space\fi MR }
\providecommand{\MRhref}[2]{%
  \href{http://www.ams.org/mathscinet-getitem?mr=#1}{#2}
}
\providecommand{\href}[2]{#2}
\begin{thebibliography}{10}

\bibitem{Breuillard}
Emmanuel Breuillard, \emph{Lectures on approximate groups and {Hilbert}'s 5th
  problem}, Recent Trends in Combinatorics, IMA Volumes in Mathematics and its
  Applications, vol. 159, Springer, Cham, 2016, pp.~369--404.

\bibitem{BGnil}
Emmanuel Breuillard and Ben Green, \emph{Approximate groups. {I}: {T}he
  torsion-free nilpotent case}, J. Inst. Math. Jussieu \textbf{10} (2011),
  no.~1, 37--57.

\bibitem{BG}
\bysame, \emph{Approximate groups {III}: the unitary case}, Turkish J. Math.
  \textbf{36} (2012), no.~2, 199--215.

\bibitem{BGT}
Emmanuel Breuillard, Ben Green, and Terence Tao, \emph{The structure of
  approximate groups}, Publ. Math. Inst. Hautes {\'E}tudes Sci. \textbf{116}
  (2012), 115--221.

\bibitem{CP}
Gabriel Conant and Anand Pillay, \emph{An analytic version of stable arithmetic
  regularity}, \href{https://arxiv.org/abs/2401.14363v2}{arXiv:2401.14363v2},
  2024.

\bibitem{CPT}
Gabriel Conant, Anand Pillay, and Caroline Terry, \emph{Structure and
  regularity for subsets of groups with finite {VC}-dimension}, J. Eur. Math.
  Soc. (JEMS) \textbf{24} (2022), no.~2, 583--621.

\bibitem{CS}
Ernie Croot and Olof Sisask, \emph{A probabilistic technique for finding
  almost-periods of convolutions}, Geom. Funct. Anal. \textbf{20} (2010),
  no.~6, 1367--1396.

\bibitem{Eberhard}
Sean Eberhard, \emph{A note on nonabelian {Freiman--Ruzsa}},
  \href{https://arxiv.org/abs/1511.06758v2}{arXiv:1511.06758v2}, 2015.

\bibitem{GGMT}
W.~T. Gowers, Ben Green, Freddie Manners, and Terence Tao, \emph{On a
  conjecture of {Marton}}, preprint,
  \href{https://arxiv.org/abs/2311.05762}{arXiv:2311.05762}, 2023.

\bibitem{GGMTtorsion}
\bysame, \emph{Marton's conjecture in abelian groups with bounded torsion},
  preprint, \href{https://arxiv.org/abs/2404.02244}{arXiv:2404.02244}, 2024.

\bibitem{GH}
W.~T. Gowers and O.~Hatami, \emph{Inverse and stability theorems for
  approximate representations of finite groups}, Sb. Math. \textbf{208} (2017),
  no.~12, 1784--1817.

\bibitem{GR}
Ben Green and Imre~Z. Ruzsa, \emph{Freiman's theorem in an arbitrary abelian
  group}, J. Lond. Math. Soc. (2) \textbf{75} (2007), no.~1, 163--175.

\bibitem{Hrushovski}
Ehud Hrushovski, \emph{Stable group theory and approximate subgroups}, J. Amer.
  Math. Soc. \textbf{25} (2012), no.~1, 189--243.

\bibitem{Ozawa}
Narutaka Ozawa, \emph{A functional analysis proof of {Gromov}'s polynomial
  growth theorem}, Ann. Sci. \'{E}c. Norm. Sup\'{e}r. (4) \textbf{51} (2018),
  no.~3, 549--556.

\bibitem{Sanders}
Tom Sanders, \emph{A quantitative version of the non-abelian idempotent
  theorem}, Geom. Funct. Anal. \textbf{21} (2011), no.~1, 141--221, Corrected
  version \href{https://arxiv.org/abs/0912.0308v3}{arXiv:0912.0308v3} (2026).

\bibitem{SandersBR}
\bysame, \emph{On the {Bogolyubov--Ruzsa} lemma}, Anal. PDE \textbf{5} (2012),
  no.~3, 627--655.

\bibitem{ST}
Yehuda Shalom and Terence Tao, \emph{A finitary version of {Gromov}'s
  polynomial growth theorem}, Geom. Funct. Anal. \textbf{20} (2010), no.~6,
  1502--1547.

\bibitem{TaoProduct}
Terence Tao, \emph{Product set estimates for non-commutative groups},
  Combinatorica \textbf{28} (2008), no.~5, 547--594.

\bibitem{TaoHilbert}
\bysame, \emph{{Hilbert}'s fifth problem and related topics}, Graduate Studies
  in Mathematics, vol. 153, American Mathematical Society, Providence, RI,
  2014.

\bibitem{TT}
Romain Tessera and Matthew C.~H. Tointon, \emph{Properness of nilprogressions
  and the persistence of polynomial growth of given degree}, Discrete Anal.
  (2018), Paper No.~17, 38 pp.

\bibitem{Tointon2014}
Matthew C.~H. Tointon, \emph{Freiman's theorem in an arbitrary nilpotent
  group}, Proc. Lond. Math. Soc. (3) \textbf{109} (2014), no.~2, 318--352.

\bibitem{Tointon}
\bysame, \emph{Introduction to approximate groups}, London Mathematical Society
  Student Texts, vol.~94, Cambridge University Press, Cambridge, 2020.

\end{thebibliography}
\end{document}